\IfFileExists{imsart.cls}
 {\documentclass[aos,preprint]{imsart}\def\paperbibstyle{imsart-nameyear}}
 {\documentclass[11pt]{article}\usepackage{imsart-fallback}\def\paperbibstyle{abbrvnat}}
\input{preamble}

\begin{document}

\begin{frontmatter}
\title{E-processes in a common filtration: a dependence structure for merging p-values}
\runtitle{E-processes in a common filtration}

\begin{aug}
\author[A]{\fnms{Yury}~\snm{Tavyrikov}\ead[label=e1]{y.tavyrikov@vu.nl}},
\author[B]{\fnms{Jelle J.}~\snm{Goeman}\ead[label=e2]{j.j.goeman@lumc.nl}}
\and
\author[C]{\fnms{Rianne}~\snm{de Heide}\ead[label=e3]{r.deheide@utwente.nl}}
\address[A]{Vrije Universiteit Amsterdam\printead[presep={,\ }]{e1}}
\address[B]{Leiden University Medical Center\printead[presep={,\ }]{e2}}
\address[C]{University of Twente and Centrum Wiskunde \& Informatica Amsterdam\printead[presep={,\ }]{e3}}
\runauthor{Y.\ Tavyrikov, J.J.\ Goeman and R.\ de Heide}
\end{aug}

\begin{abstract}
For $K$ p-values under arbitrary dependence, the sharp correction for Simes' test is the
harmonic number $H_K\sim\log K$. We consider anytime-valid p-values obtained from the
running maxima of e-processes. When the processes are
valid in a common filtration, the smallest correction is asymptotic to $\log\log K$, with
leading constant one. For two and three hypotheses it equals $4/3$ and $3/2$, respectively.
The upper bound follows from a potential inequality in which the stopping weight assigned to
each process may depend on the past of all the others. A construction with test martingales
gives the matching first-order lower bound. The same correction is the sharp constant in a
weak-type inequality for the coordinatewise Doob maximal operator. Restricting Simes' test to
the first $m$ ranks gives exactly the correction for $m$ hypotheses. We apply these results to
closed testing and to the probability that the false discovery proportion of a step-up
procedure ever exceeds a given threshold.
\end{abstract}

\begin{keyword}[class=MSC]
\kwd[Primary ]{62J15}
\kwd{60G42}
\kwd[; secondary ]{62L10}
\kwd{60E15}
\kwd{60G40}
\kwd{42B25}
\end{keyword}

\begin{keyword}
\kwd{e-process}
\kwd{anytime-valid p-value}
\kwd{dependence structure}
\kwd{merging p-values}
\kwd{Simes' test}
\kwd{Hommel's inequality}
\kwd{optional stopping}
\kwd{false discovery proportion}
\end{keyword}

\end{frontmatter}

\section{Introduction}\label{sec:intro}

When several hypotheses are tested simultaneously, a natural
question is how to combine their p-values into a test of the
global null hypothesis. One widely used method is Simes' test
\citep{Simes1986}, which rejects at level $\alpha$ if
$p_{(r)}\le r\alpha/K$ for some $r$, where
$p_{(1)}\le\dots\le p_{(K)}$ are the ordered p-values.
The test can reject on the basis of a single small p-value
or a collection of moderately small p-values.
Its validity, however, depends on the dependence structure
of the p-values. The critical values are valid under
independence and under positive regression dependence
\citep{Sarkar1998,BenjaminiYekutieli2001}.
Under arbitrary dependence they must be divided by the
harmonic number $H_K=\sum_{r\le K}1/r\sim\log K$, and no
smaller factor suffices \citep{Hommel1983}.
Other calibrations use negative dependence
\citep{ChiRamdasWang2024} or assumptions on the distribution
of the test statistics \citep{Wilson2019,LiuXie2020}.
Such assumptions can be difficult to verify.
In sequential experiments, however, the way in which the
data become available can restrict the joint distribution
of the p-values even when the dependence between the
measurements is unknown.

We study anytime-valid p-values obtained from e-processes.
An e-process for a null hypothesis is a nonnegative adapted
process whose expectation at every stopping time is at
most one under the hypothesis
\citep{ShaferEtAl2011,RamdasEtAl2023,GrunwaldEtAl2024,RamdasWang2025}.
By Ville's inequality \citep{Ville1939,RamdasEtAl2020}, the
probability that an e-process ever reaches $1/\alpha$ is
at most $\alpha$. The reciprocal of its running maximum,
cut off at one, is therefore a p-value that remains valid
under continuous monitoring and optional stopping
\citep{JohariEtAl2022,TavyrikovGoemanDeHeide2026}.
The stopping times in the definition of an e-process are
those of a filtration. When several hypotheses are tested,
each e-process may be valid only in the filtration generated
by its own path, or all e-processes may be valid in the
filtration of the whole experiment.
We call these two notions \emph{separate validity} and
\emph{joint validity} (Definition~\ref{def:validity}).

As an example, consider a clinical trial in which each patient contributes
several endpoints. Suppose that patients are independent
under the null model and that their endpoint vectors are
revealed one at a time. For each endpoint, we construct an
e-process by betting on its observations, using data from
previous patients to choose each bet. Provided that the bets
have conditional expectation at most one under the corresponding
null hypotheses, the e-processes are jointly valid at the
times when complete endpoint vectors have been observed,
regardless of the dependence between endpoints within a
patient \citep[Theorem~3.3]{WangDandapanthulaRamdas2025}.
The same setting arises in online experiments that monitor
several metrics on the same users \citep{JohariEtAl2022}.
In these examples, joint validity can be established from
the protocol and the null model without specifying the
joint distribution of the resulting p-values
(Section~\ref{sec:design}).

The distinction between separate and joint validity has
consequences for p-value merging, even in the situation that we only have access to the final p-values and not to the process that generated them. Under separate validity,
every joint distribution of p-variables can be obtained,
up to arbitrarily small rounding errors.
Joint validity can be viewed as a restriction on the possible joint distributions.
The resulting class contains independent and comonotone
p-values and is distinct from positive regression
dependence (Section~\ref{sec:structure}).
For a given filtration we characterise the p-values of e-processes
by their canonical processes (Theorem~\ref{thm:criterion}), and every
jointly valid vector satisfies a joint form of Ville's inequality
(Proposition~\ref{prop:joint-ville}).
We investigate how this restriction affects the calibration
of Simes' test and other tests that combine p-values.

In a common filtration, the average of the e-processes is
itself an e-process, so the test that rejects when this
average reaches $1/\alpha$ needs no correction.
The same holds for the global-null test based on e-BH applied
to the current values of the e-processes
\citep{WangRamdas2022}.
Both tests combine the evidence available at a common time.
However, evidence against different hypotheses may be
strongest at different times. A signal may have subsided
by the time evidence against another hypothesis accumulates,
or monitoring of an endpoint may already have ended.

Stopping individual e-processes is one way to retain earlier
evidence. Running maxima retain the largest value attained
by each process without requiring the analyst to select
a stopping rule for each hypothesis.
The corresponding anytime-valid p-values can subsequently
be used in different multiple-testing procedures.
A step-up procedure applied to these p-values can accumulate
discoveries over time, and closed testing can provide
simultaneous lower bounds on the number of true discoveries
in sets chosen after inspecting the data.
In some experiments, the anytime-valid p-values are themselves
the reported data \citep{JohariEtAl2022}.

There is a cost to combining evidence attained at different
times. Even when all e-processes are valid in a common
filtration, Simes' test applied to the corresponding
anytime-valid p-values can exceed its nominal level
\citep[Proposition~3.2]{TavyrikovGoemanDeHeide2026}.
How large a correction is needed, and how does it depend
on the number of hypotheses?

We will now introduce our main result. Write $V_k(n)$ for the running maximum of the $k$th e-process
up to time $n$, $V_k$ for its supremum over time, and
$v^*_1\ge\dots\ge v^*_K$ for the coordinates of a vector $v$
in decreasing order.
Simes' test with critical values $r\alpha/(cK)$ rejects
at the first time $n$ at which
\[
T(V(n))\ge\frac{cK}{\alpha},
\qquad
T(v)=\max_{1\le r\le K}rv^*_r.
\]
Since $T(V(n))$ increases to $T(V)$, rejection at some time
implies $T(V)\ge cK/\alpha$ and is implied by $T(V)>cK/\alpha$.
The calibration of the test is thus determined by the tail
of $T(V)$.
Let $\kappa_K$ be the smallest correction $c$ for which
Simes' test is anytime valid at every level $\alpha$ for
all jointly valid e-processes
(Definition~\ref{def:constants}).
No smaller correction is valid at any level
(Lemma~\ref{lem:scaling}).

Our main result is that a common filtration changes the
order in $K$ of the correction required by Simes' test.
Under arbitrary dependence, the correction grows as $\log K$;
under joint validity, it grows only as $\log\log K$.
The following theorem determines the first-order asymptotics
of the correction, bounds its second-order term, and gives
exact values for two and three hypotheses.

\begin{theorem}\label{thm:main}
	Let $\psi=\log\log K$.
	\begin{enumerate}[label=\textup{(\alph*)},leftmargin=2em]
		\item As $K\to\infty$,
		\[
		\psi+\log\psi-\log\log\psi-\log2+o(1)
		\le\kappa_K
		\le\psi+2\log\psi+1+o(1).
		\]
		In particular $\kappa_K\sim\log\log K$ and
		$\kappa_K-\log\log K\asymp\log\log\log K$.
		\item For every $K\ge3$,
		$\kappa_K\le\psi+2\log(1+\psi)+9/4$.
		\item $\kappa_K$ is nondecreasing in $K$, and $\kappa_K<H_K$
		for every $K\ge2$. Moreover $\kappa_2=4/3$ and $\kappa_3=3/2$.
		\item For separately valid e-processes the smallest correction
		is $H_K$, for every $K$.
	\end{enumerate}
\end{theorem}

\paragraph{The Simes correction.}
Theorem~\ref{thm:main} quantifies how much can be gained from
joint validity without knowing the dependence between the
individual data streams.
The critical values of Simes' test can be larger than
those under arbitrary dependence by a factor asymptotic
to $\log K/\log\log K$.
The matching upper and lower bounds determine the leading
term of the smallest correction, so that the order
$\log\log K$ cannot be improved.

The improvement is also relevant for finite $K$.
For $K=200$, for example, we obtain a valid correction
of $4.14$, compared with Hommel's correction of $5.88$,
giving critical values that are about $42\%$ larger.
The optimal correction for this number of hypotheses
is not known, but our lower bound rules out any
correction below $2.1$
(Section~\ref{sec:practice-corr}).

The assumption of joint validity does not necessarily improve other tests than Simes in the same way.
For example, for a test that rejects when a predetermined number of
p-values falls below a given threshold, the sharp calibration
is the same under joint and separate validity
(Section~\ref{sec:constants}).
The gain for Simes' test arises because the number of
small p-values needed for rejection is selected from the data.

\paragraph{Maximal inequalities.}
Theorem~\ref{thm:main} is also relevant for a problem of combining running maxima that arises in
the study of martingales:
given several nonnegative martingales, how large can
their individual maxima be relative to their total
expected initial value?
Doob's maximal inequality applied to the sum of the
martingales bounds the probability that their combined
value becomes large at some time.
However, it does not directly give a bound of the same form for
the individual maxima, which may be attained at
different times.

For nonnegative integrable random variables
$Z_1,\dots,Z_K$ and a joint filtration $(\F_n)$, consider the
martingales $\EE[Z_k\mid\F_n]$ and write
\[
\Dop Z =
\bigl(\sup_n \EE[Z_k\mid\F_n]\bigr)_{k\le K}
\]
for the vector of their maxima, known as the coordinatewise
Doob maximal function.
The Simes statistic $T(\Dop Z)$ is large when one or a few
martingales attain large values, or when many of them
attain moderately large values.
Theorem~\ref{thm:doob} shows that the ``best'' constant
in the inequality
\[
\lambda\,\PP\{T(\Dop Z)\ge\lambda\}
\le c\,\EE\left[\sum_{k=1}^K Z_k\right],
\qquad \lambda>0,
\]
is precisely $\kappa_K$ when the martingales share
a filtration and $H_K$ when each martingale has its
own filtration.
In the terminology of harmonic analysis, $T$ is the
weak $\ell^1$ quasinorm, and the bound above is a
weak-type inequality for the coordinatewise Doob
maximal operator.
Theorem~\ref{thm:main} determines how the optimal constant
in this inequality grows with the dimension.
Even in a common filtration, no constant independent
of the number of coordinates is possible, but the
growth is only of order $\log\log K$.

\paragraph{Stopping rules and potentials.}
The improvement of the Simes test under joint validity comes from the
information available when an e-process reaches a
given level.
Under separate validity, a stopping rule for one
process can use only the history of that process.
Under joint validity, it can also use information
about the other processes.

Our upper bounds use rules that stop each e-process
at several alternative times, collecting a weighted sum of its
values at those times.
The weights are nonnegative and add up to at most
one per process.
By optional stopping, the expected total value collected
from all $K$ processes is at most $K$
(Lemma~\ref{lem:budget}).
If a stopping rule collects a sufficiently large value
whenever a particular event occurs, Markov's inequality
gives an upper bound on the probability of that event.
The choice of stopping rule determines the quality of
this bound.

For two processes, Simes' event $\{T(V)\ge\lambda\}$
occurs when one maximum is at least $\lambda$ or both
are at least $\lambda/2$.
To see what a common filtration changes, consider the
order in which the processes reach $\lambda/2$.
The first process to reach this level can be stopped
there with weight $1/2$, reserving the other half
for the level $\lambda$.
If the second process also reaches $\lambda/2$, it
can be stopped there with its full weight, because
Simes' event has then occurred.
Under separate validity, the stopping rule cannot
distinguish these two arrivals.

For general $K$, Simes' event occurs if, for some $j$,
at least $j$ maxima are at least $\lambda/j$.
We construct a stopping rule using a potential $\Phi$, a
function of the numbers of processes that have reached
each level. The potential increases as further processes
reach the levels and is constructed to be at least one
whenever Simes' event occurs.

The potential inequality (Theorem~\ref{thm:potential})
bounds the probability that the potential reaches one
in terms of its initial value and the permitted increase
at each threshold crossing.
The same bound then applies to the probability of
Simes' event.
The construction of a suitable stopping rule is thus
reduced to that of finding a suitable potential.
For Simes' test, we construct potentials that give
a correction of order $\log\log K$
(Section~\ref{sec:upper}).

The lower bounds come from a different construction.
We use test martingales whose values are proportional
to the conditional probabilities of winning in a lottery,
with tickets examined successively.
By combining such lotteries, we construct collections of
martingales for which Simes' event is sufficiently likely
to establish the matching first-order lower bound
(Section~\ref{sec:lower}).

The potential inequality is not restricted to Simes'
statistic.
We also use it to bound the tails of other statistics
of the maxima and to calibrate step-up tests with
rank-dependent critical values
(Section~\ref{sec:merging}, Table~\ref{tab:orders}).

\paragraph{When no correction is needed.}
Joint validity is sufficient for the improved correction
in Theorem~\ref{thm:main}, but some experimental designs
impose further restrictions on the processes.
In such cases even the correction $\kappa_K$ may be
unnecessary.

If test supermartingales move one at a time, as in
adaptive sampling, or if their moves are conditionally
independent given the past, then every monotone test
that is valid for independent p-values remains anytime
valid (Proposition~\ref{prop:one-at-a-time}).
In particular, Simes' test needs no correction.
The processes themselves need not be independent:
each bet may depend on the history of all processes.

For two processes, conditional positive quadrant
dependence of their moves also suffices for the validity
of Simes' test.
For three processes, however, Simes' test can exceed its
nominal level even when the moves are conditionally
comonotone (Section~\ref{sec:no-correction}).
Thus positive dependence between the moves of the
processes does not in general justify applying
uncorrected Simes' tests to their running maxima.

\paragraph{Multiple testing.}
In multiple testing, an analyst may wish
to report discoveries while the experiment is still
running, without having to withdraw earlier discoveries
as more data become available.
The p-values obtained from running maxima are
nonincreasing over time, so a step-up procedure applied
to them produces an increasing sequence of rejection
sets.
We study two ways of providing error guarantees
that hold throughout the experiment.

The first is closed testing, which uses tests of
intersection hypotheses to obtain lower bounds on
the number of true discoveries in any set of hypotheses.
When the local tests are anytime valid, these bounds
hold simultaneously for all sets and all monitoring
times.
The analyst may therefore choose both the set of
hypotheses and the time of reporting after inspecting
the data.
Using Simes' local tests with the smaller correction
under joint validity can increase the lower bounds
on the number of true discoveries
(Section~\ref{sec:closed}).

The second is to control the probability that the
false discovery proportion (FDP), the proportion
of rejected hypotheses that are true, ever reaches
a given threshold $x$.
Such a guarantee limits the probability of reporting
a set with an FDP of at least $x$ at any point during
the experiment.

For this purpose, we do not need to consider all
ranks of Simes' statistic among the true hypotheses.
A large FDP implies that sufficiently many true
hypotheses have small p-values, and the number needed
to establish this is at most $\lceil xK\rceil$.
We show that restricting Simes' statistic to the
first $m$ ranks gives exactly the correction $\kappa_m$,
independently of the total number of hypotheses
(Proposition~\ref{prop:firstranks}).

Consequently, to bound the probability that the FDP
of a step-up procedure ever reaches $x$ by $\alpha$,
we can run the procedure at level
$x\alpha/\kappa_{\lceil xK\rceil}$, or use a valid upper
bound on this correction (Theorem~\ref{thm:fdp}).
For example, when testing $200$ hypotheses and seeking
to control the probability that the FDP ever reaches
$0.05$, we can use the correction for ten hypotheses
instead of that for two hundred.

The expectation of the maximum FDP over time behaves
differently.
Although joint validity restricts the dependence
between the p-values of the true hypotheses, the
p-values of the false hypotheses can affect which
true hypotheses are rejected.
When sufficiently many hypotheses are false, a
correction of logarithmic order may still be necessary.

\subsection{Related work}\label{sec:related}

\citet{WangDandapanthulaRamdas2025} distinguish local and
global e-processes and give conditions for validity in
a larger filtration.
In earlier work \citep{TavyrikovGoemanDeHeide2026},
we assumed a common filtration and showed that applying
e-BH to running maxima can exceed its nominal level.
Here we study what joint validity implies for the
dependence between the resulting p-values and determine
the order of the required correction.
\citet{ChoeRamdas2026} obtain validity in a larger
filtration by applying an adjuster to each e-process.

A special case of joint validity arises in bandit sampling
with independent arms, where the anytime-valid p-values
lie above independent p-variables
\citep{JamiesonJain2018,XuWangRamdas2021}.
Proposition~\ref{prop:one-at-a-time} also covers the
sequential e-values of \citet[Section~4]{VovkWang2021}.
The reverse martingale model for p-values of
\citet{HeesenJanssen2015} is another special case
of joint validity (Section~\ref{sec:thresholds}).

Under arbitrary dependence, sharp step-up corrections
are given by \citet{Hommel1983},
\citet{LehmannRomano2005} and
\citet{BlanchardRoquain2008}.
More generally, \citet{VovkWang2020} and
\citet{VovkWangWang2022} study merging functions
for arbitrarily dependent p-values.
Exchangeable and randomised versions of Markov's
inequality give further merging rules
\citep{GasparinWangRamdas2025,RamdasManole2026,XuRamdas2026}.
The improvements obtained here come from the use of
stopping rules in a common filtration
(Section~\ref{sec:dictionary}).

For a fixed sample size, \citet{Su2018} bounds the
FDP of a step-up procedure by Simes' statistic of
the true hypotheses.
We use this relation for anytime-valid p-values in
Section~\ref{sec:fdr}.
\citet{Preusse2025} obtains anytime-valid true-discovery
bounds by closed testing.
\citet{BartroffSong2020} and \citet{HankinBartroff2024}
control the false discovery rate in sequential tests
with arbitrary dependence between data streams.
Multiple testing based directly on e-values is studied by
\citet{WangRamdas2022,VovkWang2023,HartogLei2026,XuEtAl2026,deHeide2026}.

Section~\ref{sec:setting} introduces joint validity,
and Section~\ref{sec:structure} studies the resulting
dependence structure for p-values.
Section~\ref{sec:tools} develops the potential inequality,
which is used in Section~\ref{sec:simes} to prove
Theorem~\ref{thm:main}.
Sections~\ref{sec:merging}--\ref{sec:simulation} consider
the maximal operator and other tests, multiple testing and simulations.
Further results and proofs are given in the appendix.

\section{E-processes in a common filtration}\label{sec:setting}

\subsection{E-processes and their maxima}\label{sec:eprocesses}

Throughout, $[K]=\{1,\dots,K\}$, logarithms are natural, and time is discrete,
$n\in\{0,1,2,\dots\}$; a process that is observed only up to a finite time is kept constant
afterwards. For $v\in[0,\infty)^K$ we write $v^*_1\ge\dots\ge v^*_K$ for its coordinates in
decreasing order and $N_v(y)=\#\{k:v_k\ge y\}$ for the number of coordinates that are at least
$y$. For vectors, $x\le y$ means $x_k\le y_k$ for every $k$. Section~\ref{app:notation} lists the notation.

Let $(\F_n)$ be a filtration on a probability space with measure $\PP$. A nonnegative adapted
process $E=(E_n)$ is an \emph{e-process} for $\PP$ in $(\F_n)$ if
\begin{equation}\label{eq:eprocess}
 \EE\big[E_\tau\one\{\tau<\infty\}\big]\le1\qquad\text{for every stopping time $\tau$ of $(\F_n)$.}
\end{equation}
By Fatou's lemma it is enough to check this for bounded stopping times. Test supermartingales,
that is, nonnegative supermartingales with $E_0\le1$ almost surely, are e-processes. For a nonnegative supermartingale,
$\EE E_0\le1$ already suffices for \eqref{eq:eprocess}.
We allow such random initial values in the tail bounds.
The constructions in Section~\ref{sec:lower} use
deterministic initial values $E^k_0=1$. For a composite null
hypothesis, \eqref{eq:eprocess} is required under each of its members; this matters only in
Section~\ref{sec:testing}, and until then we work with a single $\PP$. Ville's inequality holds for
e-processes \citep{Ville1939,RamdasEtAl2020}: the supremum $V=\sup_nE_n$, which we call the
\emph{maximum} of the process although it need not be attained, satisfies
\begin{equation}\label{eq:ville}
 \PP(V\ge\lambda)\le1/\lambda\qquad(\lambda>0),
\end{equation}
as one sees by stopping $E$ when it first reaches a level slightly below $\lambda$. Hence
$1\wedge(\max_{m\le n}E_m)^{-1}$ is an anytime-valid p-value, and its limit $p=1\wedge V^{-1}$ is
a \emph{p-variable}, which means that $\PP(p\le u)\le u$ for all $u\in[0,1]$.

\begin{definition}\label{def:validity}
Nonnegative processes $E^1,\dots,E^K$ on one probability space are \emph{jointly valid} if they
are adapted to a common filtration in which each of them is an e-process. They are
\emph{separately valid} if each $E^k$ is an e-process in its own natural filtration
$\G^k_n=\sigma(E^k_m:m\le n)$.
\end{definition}

A stopping time of $(\G^k_n)$ is a stopping time of every filtration to which $E^k$ is adapted, so
jointly valid processes are separately valid. Joint validity adds a bound on the expectation of
$E^k$ at stopping times that use all $K$ processes. We write
$V_k(n)=\max_{m\le n}E^k_m$ for the running maxima and $V_k=\sup_nE^k_n$ for the maxima, $V(n)$
and $V$ for the corresponding vectors, and $N(y)=N_V(y)$. The \emph{running} and the
\emph{final p-value} of $E^k$ are $p_k(n)=1\wedge V_k(n)^{-1}$ and $p_k=1\wedge V_k^{-1}$, and
$p_{(1)}\le\dots\le p_{(K)}$ are the ordered p-values, so that $p_{(r)}$ belongs to $V^*_r$.

For a single distribution every e-process in
$(\F_n)$ lies below a nonnegative martingale $M$ in $(\F_n)$ with $\EE M_0\le1$, for instance
the martingale part of the Doob decomposition of its Snell envelope
\citep[Lemma~6]{RamdasEtAl2020}. All statistics in this paper are nondecreasing in the maxima,
and nonnegative martingales $M^k$ with $\EE M^k_0\le1$ in a common filtration are themselves
jointly valid. For the tail bounds of Sections~\ref{sec:tools}--\ref{sec:merging} it therefore
makes no difference whether we work with jointly valid e-processes or with such martingales. The
martingales are used only in proofs, and the procedures of Section~\ref{sec:testing} use the
e-processes.

\subsection{Designs with jointly valid e-processes}\label{sec:design}

Whether e-processes are jointly valid depends on the order in which the data are revealed and
on how the bets are formed. The following design is our main example.

\begin{example}\label{ex:units}
Independent units $i=1,2,\dots$ each reveal a vector $X_i\in\R^K$ of measurements, whose
coordinates may be dependent in any way, and $\F_n=\sigma(X_1,\dots,X_n)$. The null hypothesis
$\cH_k$ of the $k$th coordinate is a set of distributions of the data. Let
$E^k_n=\prod_{i\le n}f^k_i$, where the bet $f^k_i\ge0$ depends on $X_i$ only through its $k$th
coordinate, may depend on $X_1,\dots,X_{i-1}$ in any way, and satisfies
$\EE_P[f^k_i\mid\F_{i-1}]\le1$ for every $P\in\cH_k$. For a simple null, a likelihood ratio for the $k$th coordinate with a predictive alternative fitted to earlier units is of this kind. For a composite null, the conditional expectation bound must hold uniformly over $\cH_k$. Under every $P\in\cH_k$ the
process $E^k$ is then a test supermartingale in $(\F_n)$. This is the setting of
\citet[Theorem~3.3]{WangDandapanthulaRamdas2025} without covariates. As they remark, it covers
every e-process that is computed from the $k$th coordinates: if the units are independent
under $P$, an e-process for $P$ in the filtration of the $k$th coordinates is also an e-process in
$(\F_n)$ (Section~\ref{app:further-setting}).
\end{example}

The measurements of a unit may be positively or negatively dependent, and their joint law need
not be known. The sufficient conditions in this example concern
both the protocol and the null model: the units are
independent under the null hypothesis of each coordinate; the bets are fixed by the past before a
unit is revealed; a bet uses the current unit only through its own coordinate and has a
conditional expectation of at most one under the null hypothesis of this coordinate; and the
decision to stop is based on complete units only (Remark~\ref{rem:design}).

\begin{remark}\label{rem:design}
Joint validity can fail although each process is valid in its own filtration, namely when one
data stream carries information about the future of another
\citep[Example~1]{ChoeRamdas2026}. An example is a unit whose coordinates are dependent and are
revealed one at a time, so that an early coordinate predicts the later ones
\citep[Supplement, Section~5.5]{WangDandapanthulaRamdas2025}. It is not enough to update all
processes only when a unit is complete, if the experiment can be stopped in between. For
example, let a unit have two equal coordinates $B\in\{0,1\}$ with $\PP(B=1)=1/2$, and let a
process stay at one until the unit is complete and then move to $2B$. If it is stopped after the
first coordinate when $B=0$ and at the end when $B=1$, its expectation is $3/2$. Joint validity
holds in the filtration of Example~\ref{ex:units}, in which time is counted in complete units.
The condition of Example~\ref{ex:units} is
also violated by a bet that uses the current unit through other coordinates, for instance through
a nuisance parameter estimated from the whole current vector, and by dependence between units.
\end{remark}

\subsection{When Simes' test needs a correction}\label{sec:no-correction}

Joint validity does not make Simes' test valid without correction. In earlier work we gave two
test martingales in a common filtration for which the e-BH procedure, applied to their running
maxima, rejects with probability about $1.08\alpha$
\citep[Proposition~3.2]{TavyrikovGoemanDeHeide2026}; under the global null hypothesis this
procedure rejects exactly when Simes' test does. The next example shows that the test can fail
even if the data are not dependent in an unusual way and the bets do not use the past.

\begin{example}\label{ex:design-games}
In the design of Example~\ref{ex:units}, let $\cH_k$ state that the units are independent and that
their $k$th coordinates are uniform on $(0,1)$, and let all coordinates of a unit be equal,
$X_{i,k}=U_i$ with independent uniform $U_i$. This distribution lies in every $\cH_k$, and the
measurements are as positively dependent as they can be. Let $K=2$ and $0<\alpha\le3/4$, and let
$E^1$ and $E^2$ be likelihood ratio processes for the first three units, with the factors
\begin{align*}
 f^1_1=f^2_1&=\tfrac3{4\alpha}\one\{U_1<\tfrac43\alpha\}, &
 f^1_2&=\tfrac43\one\{U_2<\tfrac12\}+\tfrac23\one\{U_2\ge\tfrac12\}, &
 f^1_3&=2\cdot\one\{U_3<\tfrac12\},\\
 && f^2_2&=\tfrac23\one\{U_2<\tfrac12\}+\tfrac43\one\{U_2\ge\tfrac12\}, &
 f^2_3&=2\cdot\one\{U_3\ge\tfrac12\}.
\end{align*}
Each factor is a density on $(0,1)$, evaluated at the coordinate of its process. On the event
$\{U_1<4\alpha/3\}$ both processes are at $3/(4\alpha)$ after the first unit, and after the
second unit one of them is at $1/\alpha$ and the other at $1/(2\alpha)$. The third unit either doubles the larger one, and then one maximum reaches $2/\alpha$, or doubles the smaller
one, and then both maxima have reached $1/\alpha$. In both cases $T(V)\ge2/\alpha$, and Simes' test
without correction rejects with probability $4\alpha/3$.
\end{example}

Each bet in this example is a fixed function of its own coordinate, but the coordinates are
equal, so the two processes can bet on the same event, as they do on the first unit, and on
opposite events, as they do on the other two. With bets that depend on the past, the test
martingales of Section~\ref{sec:lower} can also be realised with these data, because each of
their steps is a function of one uniform variable. For $K=200$ Simes' test without correction
then rejects with probability at least $\min\{1,2.1\,\alpha\}$. The test fails because bets that
are placed at the same time are dependent, and for test supermartingales without such dependence
no correction is needed.

\begin{proposition}\label{prop:one-at-a-time}
Let $U$ be a vector of $K$ independent uniform variables, and let $\cA\subseteq[0,1]^K$ be a
Borel set such that $p'\in\cA$ whenever $p\in\cA$ and $p'\le p$. Let $E^1,\dots,E^K$ be test
supermartingales in a common filtration $(\F_n)$ such that, for every $n\ge1$, either at most one
of them changes at time $n$, or $E^1_n,\dots,E^K_n$ are conditionally independent given
$\F_{n-1}$. Then, with $p(n)=(p_k(n))_{k\le K}$,
\[
 \PP\{p(n)\in\cA\text{ for some }n\}\le\PP\{U\in\cA\}.
\]
\end{proposition}

It follows that every test of the global null hypothesis that is monotone in the p-values and
valid for independent p-values is anytime valid for such processes; examples are Simes' test
without correction and Fisher's combination. The first case covers adaptive sampling as in bandit
problems, where each process changes only when its own stream is sampled, and it extends the
observation of \citet{JamiesonJain2018} and \citet[Section~3.1]{XuWangRamdas2021} for independent
arms to dependent data streams. The second case covers the design of Example~\ref{ex:units} when
the measurements within each unit are independent: the bets may then use the past of all
coordinates, which makes the processes dependent, and still no correction is needed. The proof
(Section~\ref{app:one-at-a-time}) considers the probability of rejection if every process
continued independently of the others from its current value, and shows that this probability
is a supermartingale. The argument uses the conditional mean inequality for each next value and the almost-sure bound on the initial values. Domination by martingales with
expected initial value at most one need not preserve the assumptions on the moves.

For two processes more can be said. A pair $(X_1,X_2)$ is \emph{positively
quadrant dependent} if $\PP(X_1>s,X_2>t)\ge\PP(X_1>s)\PP(X_2>t)$ for all $s$ and $t$
\citep{Lehmann1966}.

\begin{proposition}\label{prop:two}
Let $E^1,E^2$ be test supermartingales in a common filtration $(\F_n)$ such that, for every
$n\ge1$, the conditional law of $(E^1_n,E^2_n)$ given $\F_{n-1}$ is positively quadrant dependent.
Then $\PP\{T(V)\ge2/\alpha\}\le\alpha$ for every $\alpha\in(0,1)$: Simes' test needs no
correction.
\end{proposition}

In the design of Example~\ref{ex:units} the condition holds when the two measurements of a unit
are positively quadrant dependent and both bets are nondecreasing functions of their own
coordinates, as for one-sided tests on two positively dependent endpoints.
The bets may still depend on the past in any way. For two test supermartingales in a common filtration, Simes' test can exceed its nominal level only if conditional positive quadrant dependence fails at some time. In Example~\ref{ex:design-games} the bets on the second and third units are oppositely ordered functions of the same observation. The proof (Section~\ref{app:two}) is special to two
processes, and so is the result. Section~\ref{app:three-pos} describes three test martingales in
a common filtration whose moves at every step are comonotone given the past. For these processes Simes' test without correction rejects
with probability $49\alpha/48$ at every level $\alpha\le3/8$.

\section{P-values in a common filtration}\label{sec:structure}

Joint validity is a property of the e-processes, and this section describes what it means for p-values: which vectors of p-variables, depending on their joint distribution, can be written as the p-values of jointly valid e-processes, or
lie above such p-values up to arbitrarily small errors.

\subsection{Jointly valid p-variables}\label{sec:consequences}

P-values that are exactly running maxima of e-processes are rare, because an e-process in discrete time
usually jumps over the levels that it crosses. A uniformly distributed p-variable, for instance, is
not the p-value of any such process (Section~\ref{app:pvalues}). The question therefore has
to allow for small errors.

\begin{definition}\label{def:joint-p}
A vector $p=(p_1,\dots,p_K)$ of p-variables is \emph{jointly valid} if, for every $\varepsilon>0$,
there are, on some probability space, a random vector $p'$ with the law of $p$ and jointly valid
e-processes $E^1,\dots,E^K$ whose p-values $\hat p_k=1\wedge V_k^{-1}$ satisfy
$\hat p_k\le p'_k+\varepsilon$ almost surely, for every $k$.
\end{definition}

The approximation allows for the jumps of discrete-time
processes. The one-sided inequality also includes
conservative p-values obtained by increasing a coordinate: if
$p$ is jointly valid and $p''\ge p$, then $p''$ is jointly valid, as one sees by adding to the
probability space of the definition a vector whose conditional law given $p'$ is that of $p''$
given $p$. The tail bounds of Section~\ref{sec:tools} hold for all jointly
valid vectors (Lemma~\ref{lem:joint-p}).

\begin{proposition}\label{cor:pvalues}
\begin{enumerate}[label=\textup{(\alph*)},leftmargin=2em]
\item Let $p=(p_1,\dots,p_K)$ be a vector of p-variables, with arbitrary dependence, and let
$\varepsilon>0$. There are separately valid e-processes whose p-values $\hat p_k$ satisfy
$p_k\le\hat p_k<p_k+\varepsilon$ for every $k$, and $\hat p_k=p_k$ for every $k$ for which $p_k$
takes finitely many values.
\item Independent p-variables are jointly valid, and so are comonotone ones, that is,
$p_k=g_k(U)$ for a uniformly distributed $U$ and nondecreasing functions $g_k$ with
$g_k(u)\ge u$.
\end{enumerate}
\end{proposition}

In (a) each e-process is a function of its own p-variable. If $p_k$ takes the values
$u_0=1>u_1>\dots>u_m$, the process is $E_n=u_n^{-1}\one\{p_k\le u_n\}$, $n\le m$, which climbs along the values of $p_k$ and drops to zero when the next value lies below $p_k$. For the values
$2^{-n}$ this is the example of \citet[Section~5]{ShaferEtAl2011}, in which the capital is
doubled or lost at every step. The proofs are in Section~\ref{app:pvalues}. Conversely,
the p-values of e-processes are p-variables by Ville's inequality, so separate validity
does not restrict the joint law of the p-values: up to an arbitrarily small rounding
it is the same as arbitrary dependence. Joint validity does restrict it, as the next example shows.

\begin{example}\label{ex:two-pvalues}
Let $(p_1,p_2)$ be $(1/3,1)$, $(1,1/3)$ or $(2/3,2/3)$, each with probability $1/3$. Both are
p-variables, and Simes' combination $\min\{2p_{(1)},p_{(2)}\}$ equals $2/3$ on every outcome, so
these p-values need the correction $H_2=3/2$; this is the extremal law of
Proposition~\ref{prop:flat} for $K=2$. Separately valid e-processes $E^1,E^2$ with these p-values
take the values $1,3/2,3$ at the times $0,1,2$ and drop to zero once the value exceeds $1/p_k$.
In the filtration generated by both processes, however, the outcome is known at time one: $E^2$
drops on $(1/3,1)$, $E^1$ drops on $(1,1/3)$, and both stay at $3/2$ on $(2/3,2/3)$. Stopping
$E^1$ at time two if $E^2$ has dropped at time one, and at time one otherwise, gives
$\EE E^1_\tau=(3+3/2)/3=3/2$, so the processes are not jointly valid in this filtration. In
fact the vector $(p_1,p_2)$ is not jointly valid at all (Section~\ref{sec:obstruction}).
\end{example}

\subsection{Canonical processes in a given filtration}\label{sec:criterion}

Let a filtration $(\F_n)_{n\ge0}$ and random variables $p_1,\dots,p_K$ with values in $(0,1]$ be
given. We ask whether the $p_k$ are the reciprocals of the suprema of e-processes in this filtration.
The answer depends only on what is known about each $p_k$ at each time, and if there are such
e-processes, one can write them down.

\begin{definition}\label{def:canonical}
Let $D=\mathbb Q\cap(0,1]$. For $a\in D$ the \emph{certification time} of the bound $p_k\le a$ is
\[
 \tau^k_a=\inf\{n\ge0:\PP(p_k\le a\mid\F_n)=1\},
\]
the first time at which this bound is known for certain, and $\tau^k_a=\infty$ if there is no
such time. The \emph{canonical process} of $p_k$ in $(\F_n)$ is
\begin{equation}\label{eq:canonical}
 R^k_n=\sup_{a\in D}\frac{\one\{\tau^k_a=n\}}a ,\qquad n\ge0 .
\end{equation}
\end{definition}

The canonical process pays $1/a$ at the time at which the bound $a$ becomes certain. If several
bounds become certain at the same time, it pays for the best of them, and at a time at which no
bound becomes certain it is zero. In terms of the best bound that is known at time $n$,
\[
 \rho^k_n=\inf\{a\in D:\tau^k_a\le n\},
\]
it equals $1/\rho^k_n$ at time zero and at every time at which $\rho^k$ decreases, and it is zero
at all other times (Section~\ref{app:criterion}). The bound $\rho^k_n$ is the smallest
$\F_n$-measurable random variable that is at least $p_k$ almost surely, that is, the conditional
supremum of $p_k$ given $\F_n$ in the sense of \citet{BarronEtAl2003} and \citet{Larsson2018}. We say that
$p_k$ is \emph{revealed} in $(\F_n)$ if $\rho^k_n\to p_k$ almost surely, that is, if every bound
that holds strictly is certified at a finite time. This is the case when $p_k$ is known at a stopping time that is finite almost
surely, but it is not enough that $p_k$ is a function of the whole history \citep[Example~5]{RamdasEtAl2020}.

\begin{theorem}\label{thm:criterion}
The following are equivalent:
\begin{enumerate}[label=\textup{(\roman*)},leftmargin=2em]
\item there are e-processes $E^1,\dots,E^K$ in $(\F_n)$ with $p_k=(\sup_nE^k_n)^{-1}$ for every
$k\in[K]$;
\item every $p_k$ is revealed in $(\F_n)$, and every canonical process $R^k$ is an e-process in
$(\F_n)$.
\end{enumerate}
If they hold, then $R^k_0=1$ and $p_k=(\sup_nR^k_n)^{-1}$ for every $k$.
\end{theorem}

Thus, if there are e-processes with the suprema $1/p_k$ at all, the canonical processes are such
e-processes. Note that (i) uses the reciprocal of the supremum without the truncation at one,
so the supremum has to be at least one; for processes that start at one this is the
p-value of Section~\ref{sec:eprocesses}. If the $E^k$ in (i) are test supermartingales with
$E^k_0=1$, the best known bound
is the running p-value, and the canonical process equals $E^k$ at the times at which $E^k$ sets
a new record and is zero otherwise (Section~\ref{app:criterion}).

Condition (ii) says that a player who is paid $1/a$ as soon as the bound $p_k\le a$ is certain
cannot expect more than one, whatever stopping rule in $(\F_n)$ the player uses. The information
in $(\F_n)$ includes what is known about the other p-values, and this can make a bound on $p_k$
certain early; condition (ii) limits how often this can happen. In
Example~\ref{ex:two-pvalues} it fails: when it becomes known at time one that $p_2=1$, the bound
on $p_1$ drops to $1/3$ immediately, and the canonical process of $p_1$ then pays $3$ with probability
$1/3$ and $3/2$ with probability $1/3$, which is $3/2$ on average.

The filtration in Theorem~\ref{thm:criterion} is
specified in advance. The theorem does not
characterise the joint laws for which a suitable
filtration exists. In Section~\ref{sec:thresholds}
we construct filtrations that disclose the p-values
in stages and give sufficient conditions for joint
validity. These conditions connect joint validity
to the reverse martingale model for p-values and
also cover the Marshall--Olkin common-shock model.
They are, however, not necessary for joint validity.

\subsection{Properties of joint validity}\label{sec:obstruction}

By Lemma~\ref{lem:joint-p}(b) a jointly valid vector satisfies
$\PP\{T(1/p)\ge\lambda\}\le\kappa_KK/\lambda$ for all $\lambda>0$, and $\kappa_K<H_K$ by
Theorem~\ref{thm:main}(c); the proofs of these two results do not use this section. The laws at
which Hommel's correction is attained, that is, those with
$\PP\{T(1/p)\ge\lambda\}=H_KK/\lambda$ for some $\lambda>0$, are therefore not jointly valid. The
vector of Example~\ref{ex:two-pvalues} is one of them, because $T(1/p)=3$ on every outcome and
$H_2\cdot2/3=1$. Under separate validity these laws are attained (Proposition~\ref{prop:flat}), so joint
validity is a dependence structure strictly between independence and arbitrary dependence
(Table~\ref{tab:structures}).

\begin{table}[t]
\centering\small
\caption{Corrections of Simes' test under four dependence structures: the smallest $c$ such that
the test that rejects when $p_{(r)}\le r\alpha/(cK)$ for some $r$ has level $\alpha$ for every
$\alpha$. The values are due to \citet{Simes1986}, to \citet{Sarkar1998} and
\citet{BenjaminiYekutieli2001}, to Theorem~\ref{thm:main}, and to
\citet{Hommel1983}. The positive regression dependence condition here
concerns all coordinates, since we consider a test
of the global null hypothesis.}\label{tab:structures}
\begin{tabular}{@{}lll@{}}
\toprule
dependence structure & checked on & correction\\
\midrule
independence & design and null model & $1$\\
positive regression dependence & the joint law of the p-values & $1$\\
joint validity & protocol and null model (Section~\ref{sec:design}) & $\kappa_K\sim\log\log K$\\
arbitrary dependence & nothing to check & $H_K\sim\log K$\\
\bottomrule
\end{tabular}
\end{table}

\paragraph{Positive regression dependence}\label{sec:prds}
Independent and comonotone p-variables are both jointly valid and positively regression dependent. Neither of the two dependence structures, however, implies the other. First, a common filtration
limits positive dependence, by a joint form of Ville's inequality.

\begin{proposition}\label{prop:joint-ville}
Let $p$ be a jointly valid vector of p-variables, $u\in(0,1)^K$ and $0<t\le1$. Then
\[
 \PP(p\le tu)\le t\,\Big\{\PP(p\le u)+\sum_{k=1}^K\big(u_k-\PP(p_k\le u_k)\big)\Big\}.
\]
In particular, if the $p_k$ are uniformly distributed, their joint distribution function $C$
satisfies $C(tu)\le t\,C(u)$.
\end{proposition}

For one process the bound is Ville's inequality at the level $1/(tu_1)$. The proof
(Section~\ref{app:joint-ville}) stops each process when it first comes close to its level
$1/u_k$, except the last process to get there, which is stopped when it comes close to
$1/(tu_k)$. Thus if all thresholds are lowered by a common factor, the probability that all
p-values lie below them decreases by at least this factor, up to the slack of the marginals.
Equal uniform p-values attain the bound, and positive regression dependence does not imply it.

\begin{example}\label{ex:mtp2}
Let $(p_1,p_2)=(1/3,1/3)$ with probability $1/3$, and otherwise let $p_1$ and $p_2$ be independent
and uniform on $\{2/3,1\}$. Both are p-variables, and the matrix $3\,\PP(p_1=x,p_2=y)$,
$x,y\in\{1/3,2/3,1\}$, is
$\bigl(\begin{smallmatrix}1&0&0\\0&1/2&1/2\\0&1/2&1/2\end{smallmatrix}\bigr)$, whose $2\times2$
minors are nonnegative. The law is therefore totally positive of order two, hence positively
regression dependent \citep{BenjaminiYekutieli2001}, and Simes' test is valid for it. Both
p-values are at most $2/3$ with probability $1/2$, and both are at most $1/3$ with probability
$1/3$. Proposition~\ref{prop:joint-ville} with $u=(2/3,2/3)$ and $t=1/2$ allows at most $1/4$ for the second probability, so $p$ is not jointly valid.
\end{example}

The inequality of Proposition~\ref{prop:joint-ville} is necessary for joint validity, but not sufficient, even for two uniform p-values. The distribution function $C(u)=(u_1+u_2-1)_+$ of $p=(U,1-U)$ with a uniform $U$ satisfies
$C(tu)\le t\,C(u)$. But on every outcome one of the two p-values is at most $1/3$ or both are
at most $2/3$, so that $T(1/p)\ge3$ with probability one; this is Hommel's bound
$H_2\cdot2/3$, and $p$ is not jointly valid. Thus equal uniform p-values are jointly valid, and countermonotone ones are not.

Second, the processes of Example~\ref{ex:design-games}, embedded into $K$
processes as in Section~\ref{sec:constants}, are jointly valid, and Simes' test without
correction rejects for them with probability $4\alpha/3$ for $0<\alpha\le3/4$. Their p-values cannot be positively
regression dependent, because Simes' test is valid under positive regression dependence
\citep[Theorem~1.2]{BenjaminiYekutieli2001}, also for p-values with atoms
\citep[Theorem~4.1]{BlanchardRoquain2008}. Positive regression dependence of the final p-values,
when it can be established, is therefore enough for Simes' test without correction, even in the
anytime sense, because $T(V(n))$ increases to $T(V)$. Joint validity is not enough, but it can be checked from the
protocol and the null model (Table~\ref{tab:structures}).

\section{Tail constants, stopping rules and potentials}\label{sec:tools}

\subsection{Tail constants}\label{sec:constants}

A test of the global null hypothesis that is monotone in the p-values rejects when some statistic
of the maxima is large. How large the statistic has to be depends on its tail, which we measure
by a single number.

\begin{definition}\label{def:constants}
Let $F:[0,\infty)^K\to[0,\infty)$ be continuous, nondecreasing in each coordinate, positively
homogeneous and not identically zero. Its \emph{joint} and its \emph{separate tail constant} are
\begin{equation}\label{eq:constants}
\begin{aligned}
 \cjoint(F)&=\sup_{\lambda>0}\ \sup_{E^1,\dots,E^K\text{ jointly valid}}\ \frac\lambda K\,\PP\{F(V)\ge\lambda\},\\
 \csep(F)&=\sup_{\lambda>0}\ \sup_{E^1,\dots,E^K\text{ separately valid}}\ \frac\lambda K\,\PP\{F(V)\ge\lambda\},
\end{aligned}
\end{equation}
where the inner suprema are over all probability spaces and all $K$-tuples of e-processes that
are jointly valid in the first case and separately valid in the second. For Simes'
statistic $T(v)=\max_rrv^*_r$ we write $\kappa_K=\cjoint(T)$. The normalisation by $K$ is the sum of the $K$ unit stopping budgets. We extend $F$ to $[0,\infty]^K$ by $F(v)=\lim_{b\to\infty}F(v\wedge b)$, with coordinatewise truncation.
\end{definition}

Since jointly valid e-processes are separately valid, $\cjoint(F)\le\csep(F)$. If
$c\ge\cjoint(F)$, the test that rejects the global null hypothesis as soon as
$F(V(n))\ge cK/\alpha$ is anytime valid at every level $\alpha\in(0,1)$ for all jointly valid
e-processes, because $F(V(n))$ increases to $F(V)$. By
Lemma~\ref{lem:scaling} a smaller $c$ is not valid at any level, and
$\cjoint(F)$ is therefore the smallest valid correction. For Simes' test with the correction $c$, which rejects at time $n$
when $p_{(r)}(n)\le r\alpha/(cK)$ for some $r$, the statistic is $T$.

For a rank $r$ that is fixed in advance no correction is needed, and a common filtration gives
no gain. In particular, $\kappa_1=1$. By Markov's inequality and \eqref{eq:ville},
\begin{equation}\label{eq:one-rank}
 \PP\{rV^*_r\ge\lambda\}=\PP\{N(\lambda/r)\ge r\}\le\frac{\EE N(\lambda/r)}r\le\frac K\lambda ,
\end{equation}
and for $\lambda\ge K$ there is equality in the following example. Let $B$ be an event of
probability $K/\lambda$ and $I$ a uniformly random set of $r$ indices, independent of $B$, and
let $E^k_0=1$ and $E^k_n=(\lambda/r)\one_B\one\{k\in I\}$ for $n\ge1$. These are test martingales
in one filtration, so joint validity does not help tests of a fixed rank, such as Bonferroni's test.

The separate constants are the constants of merging functions under arbitrary dependence. A
\emph{p-merging function} \citep{VovkWang2020} is a Borel function $\phi:[0,1]^K\to[0,\infty)$,
nondecreasing in each argument, such that $\PP\{\phi(p_1,\dots,p_K)\le\alpha\}\le\alpha$ for all
vectors of p-variables and all $\alpha\in(0,1)$. In the next lemma $1/p=(1/p_1,\dots,1/p_K)$,
with $1/0=\infty$; the lemma is proved in Sections~\ref{app:pvalues} and~\ref{app:joint-p}.

\begin{lemma}\label{lem:sep-merging}\label{lem:joint-p}
Let $F$ be as in Definition~\ref{def:constants}.
\begin{enumerate}[label=\textup{(\alph*)},leftmargin=2em]
\item $\csep(F)$ is the smallest $c$ for which $p\mapsto cK/F(1/p)$ is a p-merging function.
\item $\cjoint(F)$ is the smallest $c$ such that $\PP\{F(1/p)\ge\lambda\}\le cK/\lambda$ for all
$\lambda>0$ and all jointly valid vectors $p$ of p-variables (Definition~\ref{def:joint-p}).
\end{enumerate}
\end{lemma}

We shall often pass from $m$ processes to $K\ge m$ processes. Let $E^1,\dots,E^m$ be jointly
valid, and let $I=\{k_1<\dots<k_m\}$ be a uniformly random set of $m$ indices in $[K]$ that is
independent of their filtration and known at time zero. Put $\tilde E^{k_i}_n=(K/m)E^i_n$ for $i\le m$ and
$\tilde E^k_n=0$ for $k\notin I$. These $K$ processes are jointly valid, because a given index
lies in $I$ with probability $m/K$; they start at a random value with
expectation at most one. We call this the \emph{embedding} of $m$ processes into $K$.
For Simes' statistic it gives $T(\tilde V)\ge(K/m)T(V)$, so that $\kappa_K$ is nondecreasing
in $K$.

The supremum in \eqref{eq:constants} is taken over $\lambda$ and over the processes, but it is
enough to consider processes for which the event has probability one.

\begin{lemma}[Worst cases]\label{lem:scaling}
Let $F$ be as in Definition~\ref{def:constants}, and let $z<\cjoint(F)$. Then there are jointly
valid e-processes with $F(V)\ge zK$ almost surely. Hence, for every $c<\cjoint(F)$ and every
$\alpha\in(0,1)$, there are jointly valid e-processes with
$\PP\{F(V(n))\ge cK/\alpha\text{ for some }n\}>\alpha$. The same is true for $\csep(F)$ and
separately valid e-processes.
\end{lemma}

The proof (Section~\ref{app:scaling}) conditions on the event $\{F(V)\ge\lambda\}$ and multiplies
the processes by its probability.

\subsection{Stopping with weights}\label{sec:budget}

The upper bounds of Sections~\ref{sec:tools}--\ref{sec:merging} in a common filtration,
including the potential inequality of Section~\ref{sec:potential}, are proved by stopping each
process at several times, and the following lemma is the only probabilistic fact that these
proofs use.

\begin{lemma}[Stopping budgets]\label{lem:budget}
Let $E$ be an e-process in a filtration $(\G_n)$, and let the weights $\omega_n\ge0$ be
$\G_n$-measurable with $\sum_n\omega_n\le\cB$ for a constant $\cB$. Then
$\EE\sum_n\omega_nE_n\le\cB$. Consequently, if $E^1,\dots,E^K$ are e-processes in filtrations
$(\G^k_n)$ and the weights $\omega^k_n\ge0$ are $\G^k_n$-measurable with
$\sum_n\omega^k_n\le\cB_k$ for every $k$, then the collected value
$C=\sum_{k,n}\omega^k_nE^k_n$ satisfies $\EE C\le\sum_k\cB_k$.
\end{lemma}

\begin{proof}
For $0<u\le\cB$ let $\tau_u=\inf\{n:\sum_{m\le n}\omega_m\ge u\}$, a stopping time of
$(\G_n)$. It equals $n$ for $u$ in an interval of length $\omega_n$ and is infinite for
$u>\sum_n\omega_n$, so that $\sum_n\omega_nE_n=\int_0^\cB E_{\tau_u}\one\{\tau_u<\infty\}\,du$ on
every outcome. Tonelli's theorem and \eqref{eq:eprocess} give the first claim, and summing over
$k$ gives the second.
\end{proof}

We call the weights a \emph{stopping rule} and the $\cB_k$ its \emph{budgets}. For $\cB=1$ the
weights define a randomised stopping time, and the lemma says that e-processes remain valid at
randomised stopping times \citep{BaxterChacon1977}; see also
\citet[Section~2.1]{KoolenGrunwald2022}. If every process has the budget one and the collected
value is at least $g\lambda$ on an event, then the event has probability at most $K/(g\lambda)$
by Markov's inequality. Under separate validity the weights of $E^k$ must be measurable with
respect to its own past. Under joint validity every $(\G^k_n)$ may be the filtration of the
experiment, so that the weights of one process may depend on all processes. This is the only place where these upper bounds use the common filtration.

\subsection{Separate validity: calibration and Hommel's inequality}\label{sec:hommel}

Under separate validity the natural rules stop each process when it first reaches a level $y$,
with a weight that is fixed in advance, which is the same as applying a fixed function to each
maximum.

\begin{lemma}\label{lem:calibration}
Let $E^1,\dots,E^K$ be separately valid, and let $h:[0,\infty)\to[0,\infty)$ be nondecreasing and
right-continuous with $h(0)=0$. Then
$\EE\sum_{k}h(V_k)\le K\int_{(0,\infty)}y^{-1}\,dh(y)$.
\end{lemma}

Indeed, $\EE h(V_k)=\int\PP(V_k\ge y)\,dh(y)\le\int y^{-1}dh(y)$ by Tonelli's theorem and
\eqref{eq:ville}. In terms of p-values, $h(1/p)$ with $\int y^{-1}dh(y)\le1$ is an e-value, and
the lemma is the calibration of p-values into e-values \citep{ShaferEtAl2011,VovkWang2021}.
Hommel's inequality is a special case: let $h$ equal $1/r$ on $[\lambda/r,\lambda/(r-1))$ for
$2\le r\le K$, one on $[\lambda,\infty)$ and zero below $\lambda/K$. On Simes' event some $r$
maxima are at least $\lambda/r$, so that $\sum_kh(V_k)\ge1$, while
$\int y^{-1}dh(y)=H_K/\lambda$. Therefore, for separately valid e-processes,
\begin{equation}\label{eq:hommel}
 \PP\{T(V)\ge\lambda\}\le H_K\,\frac K\lambda .
\end{equation}
The test that rejects when $\sum_kh(V_k(n))\ge1$, with $\lambda=KH_K/\alpha$, is the grid
harmonic merger of \citet[Theorem~7.1]{VovkWangWang2022}, which rejects whenever Simes' test with
Hommel's correction does. \citet{Hommel1983} showed that \eqref{eq:hommel} cannot be improved for
arbitrarily dependent p-values, and \citet[Lemma~3.1]{LehmannRomano2005} extended the inequality
and its sharpness to arbitrary nondecreasing critical values. In their extremal laws a random set of
coordinates shares a common value, and for e-processes this takes the following form
(Section~\ref{app:flat}).

\begin{proposition}[Flat profiles]\label{prop:flat}
Let $j_1<\dots<j_L$ be ranks in $[K]$ and $x_1\ge\dots\ge x_L\ge1$ levels, and put
$\pi_l=(K/j_l)(1/x_l-1/x_{l-1})$, with $1/x_0=0$. If $\sum_l\pi_l\le1$, there are separately
valid e-processes and disjoint events $B_1,\dots,B_L$ with $\PP(B_l)=\pi_l$ such that on $B_l$ at
least $j_l$ of the maxima are at least $x_l$. In particular, for $\lambda\ge KH_K$ the ranks
$1,\dots,K$ with the levels $\lambda/r$ give $\PP\{T(V)\ge\lambda\}\ge H_KK/\lambda$, so that
$\csep(T)=H_K$.
\end{proposition}

\subsection{Joint validity: the potential inequality}\label{sec:potential}

To bound the tail of a statistic of the maxima, we can
construct a potential that reaches one on the event of
interest. The potential records the number of arrivals
at each threshold.
When a process crosses a threshold, the increase in the
potential determines the weight assigned to that process.
This increase depends on the earlier arrivals of other
processes, which are observed in the common filtration.
A rate condition on these increases ensures that each
process stays within its stopping budget.

\begin{definition}[Potential]\label{def:potential}
Let finitely many positive numbers be given, the \emph{levels}, and for each level $y$ numbers
$0\le\varphi_y(0)\le\varphi_y(1)\le\dots\le\varphi_y(K)$. The function
\[
 \Phi(v)=\sum_y\varphi_y\big(N_v(y)\big),\qquad v\in[0,\infty)^K,
\]
where the sum is over the levels, is a \emph{potential}. It has \emph{rate} $a>0$ if
\begin{equation}\label{eq:growth}
 \varphi_y(i)-\varphi_y(i-1)\le ay\,\varphi_y(i)\qquad\text{for every level $y$ and $1\le i\le K$.}
\end{equation}
\end{definition}

A potential depends on the maxima only through the numbers $N_v(y)$ of maxima that have reached
the levels. It starts at $\Phi(0)=\sum_y\varphi_y(0)$, and each time one more maximum reaches a
level $y$, the term of this level grows. The rate limits this growth: the increase is at most the
fraction $ay$ of the new value of the term. At a level $y<1/a$ this means
$\varphi_y(i)\le\varphi_y(i-1)/(1-ay)$, so that the term grows at most geometrically, with
$\varphi_y(i)=\mu(1-ay)^{-i}$ as the extreme case; at a level $y\ge1/a$ the condition always holds.

\begin{theorem}[Potential inequality]\label{thm:potential}
Let $\Phi$ be a potential of rate $a$ with $\Phi(0)<1$. Then, for all jointly valid e-processes
$E^1,\dots,E^K$,
\begin{equation}\label{eq:potential}
 \PP\{\Phi(V)\ge1\}\le\frac{aK}{1-\Phi(0)} .
\end{equation}
\end{theorem}

The bound is the number $K$ of processes times the rate $a$ at which the potential may grow,
divided by the distance $1-\Phi(0)$ that the potential has to cover.

\begin{proof}
We buy each increase of the potential with a stopping
weight. If a process arrives at level $y$ with value
$x\ge y$, a weight $\Delta/(ax)$ collects $\Delta/a$,
where $\Delta$ is the increase bought. The growth
condition makes it possible to do this within a
budget of one per process.

A process arrives at $y$ the first time its value is
at least $y$. Order arrivals by time, then by process
label, then by increasing level within each process.
This orders crossings of several levels in one jump
and fixes ties using only information available at the
time of the jump. The $i$th arrival at $y$ increases
its term from $u=\varphi_y(i-1)$ to
$u+\Delta=\varphi_y(i)$.
We buy the full increase until the first arrival
that would bring the potential to one or above.
At that arrival, buy only the part $\delta\le\Delta$
needed to reach one and stop assigning weights.
In either case the weight is $\delta/(ax)$ and is
at most $u+\delta$.
Indeed, for $ay<1$, \eqref{eq:growth} gives
$(1-ay)\delta\le(1-ay)\Delta\le ayu$, and for
$ay\ge1$ the bound is immediate.

Each process arrives at any given level at most once.
Its weight there is at most the value of that level's
term after the increase bought. These terms never
decrease before the rule ends, and their sum is at
most one. Consequently each process has total weight
at most one. The weights assigned at a given time
are measurable in the common filtration, so
Lemma~\ref{lem:budget} bounds the expected value
collected by $K$.
The value collected by time $n$ is exactly
$\{\min(\Phi(V(n)),1)-\Phi(0)\}/a$.

A supremum may equal a level that was never reached.
To account for this, shift every level $y$ to
$(1-\varepsilon)y$, keeping its term unchanged.
The resulting potential $\Phi_\varepsilon$ has rate
$a/(1-\varepsilon)$ and the same initial value.
Every crossing counted by $\Phi(V)$ is then counted
by $\Phi_\varepsilon(V(n))$ for all sufficiently
large $n$, because there are finitely many levels
and processes.
Thus monotone convergence in $n$ gives
\[
 \EE\min\{\Phi(V),1\}\le
 \Phi(0)+\frac{aK}{1-\varepsilon}.
\]
Letting $\varepsilon\downarrow0$ gives the expectation
bound and hence \eqref{eq:potential}.
\end{proof}

The proof specifies the weights path by path and uses the randomised stopping argument of Lemma~\ref{lem:budget} to bound the expected payoff. Given the arrival-count terms $\varphi_y(i)$, the weights are explicit. For comparison, \citet[Proposition~2.1]{AcciaioEtAl2013} derive pathwise trading inequalities for the running maximum of a single process. \citet{Burkholder1984,Osekowski2012} obtain sharp martingale inequalities from special functions, and \citet[Lemma~3.1 and Remark~3.8]{BeiglbockNutz2014} obtain finite-horizon extremal values and hedges by iterating concave envelopes. Related hedges for lookback payoffs are given by \citet{Hobson1998,HenryLabordereEtAl2016}. The rate condition here gives a direct way to construct feasible stopping weights for several maxima. We use it for Simes' statistic, rank-dependent critical values (Section~\ref{sec:stepup}), and intersection tests (Proposition~\ref{prop:pottest}).

\begin{remark}[Potentials as integrals]\label{rem:integral}
The sum over the levels may be replaced by an integral,
$\Phi(v)=\int_0^\infty\varphi_y(N_v(y))\,\nu(dy)$, for a measure $\nu$ on $(0,\infty)$ and
numbers $\varphi_y(i)$ that satisfy \eqref{eq:growth} for every $y$. Inequality
\eqref{eq:potential} and Corollary~\ref{cor:potential} below also hold for such potentials
(Theorem~\ref{thm:potential-gen}). The proof groups intermediate levels on a geometric grid and treats the two tails separately, yielding a potential with finitely many levels.
\end{remark}

For the tail constants we use the theorem in the following form.

\begin{corollary}\label{cor:potential}
Let $F$ be as in Definition~\ref{def:constants}, and let $\Phi$ be a potential of rate $a$ with
$\Phi(0)<1$ such that $\Phi(v)\ge1$ whenever $F(v)\ge1$. Then
\[
 \cjoint(F)\le\frac a{1-\Phi(0)} .
\]
\end{corollary}

\begin{proof}
Let $\lambda>0$. The function $v\mapsto\Phi(v/\lambda)$ is a potential whose levels are those of $\Phi$ multiplied by $\lambda$; it has the rate $a/\lambda$, and it is at least one when
$F(v)\ge\lambda$, because $F$ is homogeneous. By Theorem~\ref{thm:potential},
$\PP\{F(V)\ge\lambda\}\le aK/\{\lambda(1-\Phi(0))\}$.
\end{proof}

Multiplying a potential by a positive number does not change its rate. Hence, if $\Phi$ has rate
$a$ and $\Phi(v)-\Phi(0)\ge\delta>0$ whenever $F(v)\ge1$, the corollary, applied to
$\Phi/\{\Phi(0)+\delta\}$, gives $\cjoint(F)\le a\{1+\Phi(0)/\delta\}$.

We illustrate the inequality by three examples, in which the levels are measured in units of
$\lambda$, as in the corollary.

\emph{One arrival.} The potential with the single level $1$ and $\varphi_1(0)=0$,
$\varphi_1(i)=1$ for $i\ge1$ has rate one, and it equals one as soon as one maximum reaches the
level. The corollary gives $\PP\{V^*_1\ge\lambda\}\le K/\lambda$, which is Ville's inequality with the union bound.

\emph{All arrivals.} Let $0<\theta<1$. The potential with the single level $1$ and
$\varphi_1(i)=(1-\theta)^{K-i}$ has rate $\theta$, and it equals one only when all $K$ maxima
have reached the level. The corollary gives
$\PP\{V^*_K\ge\lambda\}\le(K/\lambda)\,\theta/\{1-(1-\theta)^K\}$, and the right side decreases to $1/\lambda$ as $\theta\downarrow0$; for every
$\lambda\ge1$ this bound is attained by $K$ equal processes. As $\theta\downarrow0$ every arriving process is stopped with almost its whole weight, while for $\theta$ close to one only the last arrival is, which gives the union bound $K/\lambda$.

\emph{Simes' event for two processes.} Let $K=2$ and
\[
 \Phi(v)=\tfrac14\,2^{N_v(1/2)}+\tfrac12\,\one\{N_v(1)\ge1\}.
\]
This is a potential of rate one: each arrival at the level $1/2$ doubles the first term, and at
the level $1$ condition \eqref{eq:growth} always holds. It starts at $\Phi(0)=1/4$. If both
maxima reach $1/2$, the first term is one, and if one maximum reaches $1$, the first term is at
least $1/2$ and the second is $1/2$. Hence $\Phi\ge1$ on Simes' event $\{T(v)\ge1\}$, and the corollary
gives
\begin{equation}\label{eq:kappa2}
 \kappa_2\le\frac1{1-1/4}=\frac43 .
\end{equation}
With no overshoots, the rule in the proof assigns weight $1/2$ at the first arrival at $1/2$. The next arrival at $1/2$ receives weight one if it completes the event. An overshoot can supply the same collected value with less weight.

\section{Simes' statistic}\label{sec:simes}

This section proves Theorem~\ref{thm:main}. Simes' event $\{T(v)\ge1\}$ is the union of the events $\{N_v(1/r)\ge r\}$, $1\le r\le K$, where here and below $v$ stands for the vector of maxima
divided by $\lambda$, so that the level $1/j$ corresponds to $\lambda/j$. Three integers have
different roles: the rank $r$ of an event, the index $j$ of a level $1/j$, and the number $i$ of
processes that have arrived at a level. We also need Simes' statistic of the first $m$ ranks,
$T_m(v)=\max_{r\le\min\{m,K\}}rv^*_r$ for $v\in[0,\infty)^K$, so that $T=T_K$.

\subsection{Rules that stop each process on its own can be improved}\label{sec:improve}

In the language of Section~\ref{sec:budget}, the calibration of Lemma~\ref{lem:calibration} is a
stopping rule. Let $h$ be a step function that vanishes on $[0,y_1)$ and has the jumps
$a_1,\dots,a_L>0$ at the points $y_1<\dots<y_L$, and let
$c_h=\int y^{-1}dh(y)=\sum_la_l/y_l$. The rule stops every process when it first reaches the
level $y_l\lambda$, with the weight $\omega_l=a_l/(c_hy_l)$; these weights add up to one. A process collects at least $\lambda h(V_k(n)/\lambda)/c_h$ by time $n$.
Thus on first rejection the collected value is at least $\lambda/c_h$. Lemma~\ref{lem:budget} gives the bound $c_hK/\lambda$ for rejection at any finite time. Lowering $\lambda$ slightly and taking a limit gives the same bound for the event defined by the suprema. For Hommel's inequality \eqref{eq:hommel} the levels
are $\lambda/j$, $j\le K$: the lowest level $\lambda/K$ has the weight $1/H_K$, the level
$\lambda/j$ with $j<K$ has the weight $1/\{(j+1)H_K\}$, and $c_h=H_K$. A rule of this kind uses
only the path of the process that it stops, and in a common filtration it does not use its
budget well, because there one sees when the event is completed.
At first rejection one newly arriving process can spend its remaining budget. This extra payment offsets the loss from moving some weight from the lowest level to a higher one. If a process has reached that higher level, the move already increases its payment.

\begin{proposition}\label{prop:hommel-compare}
Let $K\ge2$, and let $h$ be a step function as above with $L\ge2$ levels and $h(y_L)\ge1$. There
is a number $g'>1/c_h$, which depends only on $h$ and $K$, such that for all jointly valid
e-processes and every $\lambda>0$
\[
 \PP\Big\{\sum_{k=1}^Kh(V_k/\lambda)\ge1\Big\}\le\frac K{g'\lambda} .
\]
In particular $\kappa_K<H_K$ for every $K\ge2$.
\end{proposition}

\begin{proof}
Let $0<\varepsilon<\min\{\omega_1,\omega_L/K\}$, and put $\omega'_1=\omega_1-\varepsilon$,
$\omega'_2=\omega_2+\varepsilon$ and $\omega'_l=\omega_l$ for $l>2$. Every process is stopped with
the weight $\omega'_l$ when it first reaches $y_l\lambda$, up to the first time $\tau$ at which
$\sum_kh(V_k(\tau)/\lambda)\ge1$. At the time $\tau$ at least one process reaches a level that it
has not reached before. Among these processes let $k^*$ be one whose highest level at the time
$\tau$ is lowest, with the smallest label in the case of a tie. It is stopped at the time $\tau$ with all the weight that it has left, and the rule ends. The weights of every process add
up to at most one.

A process whose largest value up to the time $\tau$ lies in $[y_l\lambda,y_{l+1}\lambda)$ has
collected at least $\lambda\sum_{i\le l}\omega'_iy_i$, which is
$\lambda\{h(y_l)/c_h-\varepsilon y_1\}$ for $l=1$ and
$\lambda\{h(y_l)/c_h+\varepsilon(y_2-y_1)\}$ for $l\ge2$. If $k^*$ has reached the highest level
$y_L\lambda$, it has therefore collected at least
$\lambda\{1/c_h+\varepsilon(y_2-y_1)\}$ by itself, because $h(y_L)\ge1$. Otherwise let
$y_l\lambda$ be its highest level. At the time $\tau$ it collects, in addition to the amount
above, at least $y_l\lambda\sum_{i>l}\omega'_i\ge y_1\lambda\,\omega_L$, and all processes
together have collected at least
\[
 \lambda\Big\{\frac1{c_h}\sum_kh\big(V_k(\tau)/\lambda\big)-K\varepsilon y_1+y_1\omega_L\Big\}
 \ge\lambda\Big\{\frac1{c_h}+y_1(\omega_L-K\varepsilon)\Big\}.
\]
In both cases the collected value is at least $g'\lambda$ with
$g'=1/c_h+\min\{\varepsilon(y_2-y_1),\,y_1(\omega_L-K\varepsilon)\}$. By Lemma~\ref{lem:budget}
the probability that $\sum_kh(V_k(n)/\lambda)\ge1$ for some $n$ is at most $K/(g'\lambda)$. If
$\sum_kh(V_k/\lambda)\ge1$, then for every $\lambda'<\lambda$ there is an $n$ with
$\sum_kh(V_k(n)/\lambda')\ge1$, and the first claim follows. For Hommel's function the event
contains Simes' event $\{T(V)\ge\lambda\}$ (Section~\ref{sec:hommel}), and $c_h=H_K$, so that
$\kappa_K\le1/g'<H_K$.
\end{proof}

For $K=2$ and Hommel's function, taking $\varepsilon=1/6$ in the same rule yields
the weights in the introduction. The first crossing of $\lambda/2$ collects at least
$\lambda/4$. Either this process crosses $\lambda$ and collects another $\lambda/2$,
or the second process crosses $\lambda/2$ and collects at least $\lambda/2$. In both cases at least $3\lambda/4$ is collected, which gives $\kappa_2\le4/3$. For larger $K$ the gain of
this simple change is small: to gain more, the weights have to depend on the numbers of arrivals
at all levels, and this is what a potential does. For Hommel's function the event of the
proposition is the rejection event of the grid harmonic merger.

\subsection{The upper bound}\label{sec:upper}

By Corollary~\ref{cor:potential} we need a potential on the levels $1/j$ that is at least one on
Simes' event, is small at the origin and has a moderate rate $a$. At $1/j$ we put a \emph{mass} $\mu_j$, which grows by the largest factor allowed by
\eqref{eq:growth} at each arrival. A single crossing of $1/a$ can supply the full increase
at rate $a$. The masses are therefore needed only at levels below $1/a$.

\begin{proposition}\label{prop:masses}
Let $m\ge1$ and $0<a<m$, and let $\mu_j\ge0$ be masses on the integers $j$ with $a<j\le m$ such
that $\sum_j\mu_j<1$ and
\begin{equation}\label{eq:mass-gain}
 \sum_{j=r}^m\mu_j\Big\{\Big(1-\frac aj\Big)^{-r}-1\Big\}\ge1-\sum_{a<j\le m}\mu_j
 \qquad\text{for every integer $r$ with }a<r\le m .
\end{equation}
Then, for every number $K$ of jointly valid e-processes and every $\lambda>0$,
\[
 \PP\{T_m(V)\ge\lambda\}\le\frac a{1-\sum_j\mu_j}\cdot\frac K\lambda .
\]
In particular $\kappa_K\le a/(1-\sum_j\mu_j)$ for masses on the integers in $(a,K]$.
\end{proposition}

\begin{proof}
Let $\Phi$ be the potential with the levels $1/j$, $a<j\le m$, and $1/a$, and with
\[
 \varphi_{1/j}(i)=\mu_j\Big(1-\frac aj\Big)^{-i},\qquad
 \varphi_{1/a}(0)=0,\quad\varphi_{1/a}(i)=1\ \ (i\ge1).
\]
It has rate $a$: at the levels $1/j$ there is equality in \eqref{eq:growth}, and at the level
$1/a$ the condition always holds. Also $\Phi(0)=\sum_j\mu_j$. Let $T_m(v)\ge1$, so that
$N_v(1/r)\ge r$ for some $r\le\min\{m,K\}$. If $r\le a$, a maximum has reached the level
$1/a\le1/r$, and $\Phi(v)\ge1$. If $r>a$, every level $1/j$ with $r\le j\le m$ has at least $r$ arrivals, hence
$\Phi(v)-\Phi(0)$ is at least the left side of \eqref{eq:mass-gain}, and again
$\Phi(v)\ge1$. The claim follows from Corollary~\ref{cor:potential}.
\end{proof}

At the $i$th arrival at $\lambda/j$, let $x$ be the observed process value divided by
$\lambda$. The rule assigns weight $\delta/(ax)$, where $\delta$ is the part of the increment
purchased. The upper bound $\mu_j(1-a/j)^{-i}$ grows geometrically with $i$. For a positive
increment, the weight equals this bound if the full increment is purchased and $x=1/j$.
An overshoot or truncation at the final arrival reduces the weight.

\paragraph{Why the constant is of order $\log\log K$}\label{sec:heuristic}
On the logarithmic scale the levels $1/j$, $j\le K$, fill an interval of length about $\log K$.
Masses $\mu_j\approx\mu/j$ put the mass $\mu$ on each unit of this length, and their sum is about
$\mu\log K$. Under separate validity the masses stay as they are, and this gives Hommel's constant
$H_K\approx\log K$. In a common filtration the mass at the level $1/j$ is
multiplied by $(1-a/j)^{-1}\approx e^{a/j}$ at every arrival. When the event $\{N(1/r)\ge r\}$
occurs, every level $1/j$ with $j\ge r$ has seen at least $r$ arrivals, and the levels between
$1/K$ and $1/r$ have grown by about
\begin{equation}\label{eq:Lambda}
 \mu\int_{1/K}^{1/r}\big(e^{ary}-1\big)\frac{dy}y=\mu\Big\{\Lambda(a)-\Lambda\Big(\frac{ar}K\Big)\Big\},
 \qquad\text{where}\quad\Lambda(a)=\int_0^a\frac{e^x-1}x\,dx .
\end{equation}
This vanishes at $r=K$, and an extra mass $\mu$ at the lowest level makes up the difference. The
growth is then at least $\mu\Lambda(a)$ for every $r$, and $\Lambda(a)$ is about $e^a/a$ for
large $a$. Condition \eqref{eq:mass-gain} asks for $\mu\{\Lambda(a)+\log K\}\approx1$, and the
constant $a/(1-\sum_j\mu_j)$ is then about $a+a\log K/\Lambda(a)\approx a+a^2e^{-a}\log K$. The
second term is small as soon as $e^a$ exceeds $a^2\log K$, that is, for $a=\log\log K+2\log\log\log K+O(1)$; the next proposition makes this precise.

\begin{proposition}\label{prop:expmasses}
For every $K\ge2$ and every $0<a<K$,
\[
 \kappa_K\le a+\frac a{\Lambda(a)}\Big(1+\log\frac K{\lfloor a\rfloor+1}\Big).
\]
\end{proposition}

\begin{proof}
We discretise $dy/y$ on the scale of the crossing levels. An extra mass at $1/K$
compensates for the part of the integral below the lowest level, which is most relevant
for ranks near $K$.
Let $j_0=\lfloor a\rfloor+1$ be the smallest integer above $a$, and let
$\mu=1/\{\Lambda(a)+1+\log(K/j_0)\}$. Put $\mu_j=\mu\log(1+1/j)$ for $j_0\le j<K$ and $\mu_K=\mu$; these masses add up to $\mu\{1+\log(K/j_0)\}=1-\mu\Lambda(a)$. Let $r$ be an integer
with $a<r\le K$. For $r\le j<K$, $\log(1+1/j)$ is the integral of $dy/y$ over $(1/(j+1),1/j]$,
and $(1-a/j)^{-r}\ge e^{ar/j}\ge e^{ary}$ on this interval. Hence
\[
 \sum_{j=r}^{K-1}\mu_j\Big\{\Big(1-\frac aj\Big)^{-r}-1\Big\}
 \ge\mu\int_{1/K}^{1/r}\big(e^{ary}-1\big)\frac{dy}y=\mu\Big\{\Lambda(a)-\Lambda\Big(\frac{ar}K\Big)\Big\}.
\]
The level $1/K$ adds $\mu\{(1-a/K)^{-r}-1\}\ge\mu(e^{ar/K}-1)\ge\mu\Lambda(ar/K)$, because
$(e^x-1)/x\le e^x$. The left side of \eqref{eq:mass-gain} is therefore at least
$\mu\Lambda(a)=1-\sum_j\mu_j$, and Proposition~\ref{prop:masses} gives
$\kappa_K\le a/\{\mu\Lambda(a)\}$, which is the claim.
\end{proof}

\begin{lemma}\label{lem:Lambda}
For every $a>0$, $(e^a-1-a)/a\le\Lambda(a)\le e^a-1$. For $a\ge3$, $\Lambda(a)\ge e^a/a$.
\end{lemma}

\begin{proof}
The first two inequalities follow from $1/x\ge1/a$ and from $(e^x-1)/x\le e^x$ on $(0,a]$. For
the last one, the series of the exponential function gives
$\Lambda(a)=\sum_{i\ge1}a^i/(i\cdot i!)$, so that
\[
 a\Lambda(a)=\sum_{i\ge2}\frac{a^i}{i!}\cdot\frac i{i-1}
 \ge\sum_{i\ge2}\frac{a^i}{i!}+\frac{a^2}2=e^a+\frac{a^2}2-1-a ,
\]
and $a^2/2\ge1+a$ for $a\ge3$.
\end{proof}

\begin{theorem}\label{thm:upper}
Let $\psi=\log\log K$.
\begin{enumerate}[label=\textup{(\alph*)},leftmargin=2em]
\item For every $K\ge3$, $\kappa_K\le\psi+2\log(1+\psi)+9/4$.
\item As $K\to\infty$, $\kappa_K\le\psi+2\log\psi+1+O(\log\psi/\psi)$.
\end{enumerate}
\end{theorem}

\begin{proof}
We have $\log K=e^\psi$, and $\psi>0$ because $K\ge3$.

(a) Suppose first that $\psi\le1$. Proposition~\ref{prop:expmasses} with $a=1$ gives
$\kappa_K\le1+\{1+\log(K/2)\}/\Lambda(1)$, and $\Lambda(1)=\sum_{i\ge1}1/(i\cdot i!)\ge5/4$.
Since $1-\log2\le5/16$, it follows that $\kappa_K\le5/4+(4/5)e^\psi$. The function
$(4/5)e^\psi-\psi-2\log(1+\psi)$ is convex, and it equals $4/5$ at $\psi=0$ and is negative at
$\psi=1$; it is therefore at most $4/5$ on $[0,1]$, and $\kappa_K\le\psi+2\log(1+\psi)+41/20$.

Now let $\psi\ge1$, and put $x=1+\psi\ge2$ and $a=x+2\log x$. Then $a\ge2+2\log2>3$, and $a<K$,
because $a\le3x-2=1+3\psi\le3\log K-2<K$. Since $\lfloor a\rfloor+1\ge4>e$,
Proposition~\ref{prop:expmasses} and Lemma~\ref{lem:Lambda} give
\[
 \kappa_K\le a+\frac{a\log K}{\Lambda(a)}\le a+a^2e^{-a}\log K .
\]
Here $e^{-a}\log K=e^{-x}x^{-2}e^{x-1}=1/(ex^2)$, and $a/x=1+2\log x/x\le1+2/e$, because
$\log x\le x/e$. Hence
\[
 \kappa_K\le x+2\log x+\frac{(1+2/e)^2}e<1+\psi+2\log(1+\psi)+\frac54 .
\]

(b) Let $a=\psi+2\log\psi$, and let $K$ be so large that $3\le a<K$. As in (a), but with the
first inequality of Lemma~\ref{lem:Lambda},
\[
 \kappa_K\le a+\frac{a\log K}{\Lambda(a)}\le a+\frac{a^2\log K}{e^a-1-a} .
\]
Since $e^a=\psi^2\log K$, the last term equals $(a/\psi)^2\{1-(1+a)/(\psi^2\log K)\}^{-1}$, and
$a/\psi=1+2\log\psi/\psi$, so that this term is $1+O(\log\psi/\psi)$.
\end{proof}

\subsection{Lower bounds}\label{sec:lower}

By Lemma~\ref{lem:scaling} the constant $\kappa_K$ is approached by jointly valid processes for
which Simes' event occurs almost surely, and we now construct such processes. All of them have
the same form: a random outcome is revealed step by step, and each process is the conditional
expectation of its final value. The first construction shows that it is not enough to let all
processes climb together; we use it again in Section~\ref{sec:merging}.

\begin{proposition}[Ladder]\label{prop:ladder}
Let $\sigma$ be a uniformly random permutation of $[K]$, let $\F_n$ be generated by
$\sigma(1),\dots,\sigma(n)$, and let
\[
 E^k_n=K\,\PP\{\sigma(K)=k\mid\F_n\},\qquad k\in[K],\ 0\le n\le K-1 .
\]
These are test martingales with $E^k_0=1$, and their ordered maxima are $V^*_r=K/r$,
$1\le r\le K$, on every outcome.
\end{proposition}

\begin{proof}
Given $\sigma(1),\dots,\sigma(n)$, $\sigma(K)$ is uniform on the other $K-n$
indices, so $E^k_n=K/(K-n)$ as long as $k$ is not among $\sigma(1),\dots,\sigma(n)$, and
$E^k_n=0$ afterwards. Thus $\sigma(i)$, $i<K$, has the maximum $K/(K-i+1)$, and
$\sigma(K)$ has the maximum $K$.
\end{proof}

On the ladder Simes' statistic is only $T(V)=K$. More generally, if the ordered maxima are
the same on every outcome, Ville's inequality gives $yN(y)=\EE\{yN(y)\}\le K$ for every $y>0$,
and hence $T(V)=\sup_yyN(y)\le K$. To get more, the rank at which Simes' event occurs has to be
random.

\begin{definition}\label{def:game}
Test martingales $E^1,\dots,E^m$ in one filtration with $E^k_0=1$ have the \emph{factor} $z$ if
$T(V)\ge zm$ almost surely.
\end{definition}

If there are such martingales, then $\PP\{T(V)\ge zm\}=1$, hence $\kappa_m\ge z$ by
Definition~\ref{def:constants}, and $\kappa_K\ge z$ for every $K\ge m$. Constant processes have
the factor one.

\paragraph{A lottery}\label{sec:smallgame}
Let $b\ge2$ be an integer and $0<\theta\le1$, and put $\zeta=(1-\theta)^b$ and $t=b/(1-\zeta)$.
Let $\sigma$ be a uniformly random permutation of $[b]$, and let $J$ be independent of $\sigma$
with
\[
 \PP(J=j)=\theta(1-\theta)^{j-1}\quad(1\le j\le b),\qquad\PP(J=b+1)=\zeta .
\]
We think of the processes as tickets. The tickets are examined in the order
$\sigma(1),\sigma(2),\dots$, each ticket wins with probability $\theta$ if the earlier ones have
lost, and the examination ends with the first winner. The winner is therefore $\sigma(J)$, and there
is no winner if $J=b+1$. Let $\F_0$ be trivial, and for $n\ge1$ let $\F_n$ be generated by
$\sigma$ and $\min\{J,n\}$: at time $n$ the order is known, and so are the results of the first
$n-1$ examinations. The \emph{lottery} on $b$ processes is
\begin{equation}\label{eq:lottery}
 G^k_n=t\,\PP\{k\text{ wins}\mid\F_n\},\qquad k\in[b],\ 0\le n\le b+1 .
\end{equation}

\begin{lemma}\label{lem:lottery}
The processes $G^1,\dots,G^b$ are test martingales in $(\F_n)$ with $G^k_0=1$. For $1\le n\le J$
the ticket $\sigma(i)$ has the value $t\theta(1-\theta)^{i-n}$ if $i\ge n$ and the value zero if
$i<n$. If there is a winner, it ends at $t$ and the other processes end at zero. If there is no
winner, all processes end at zero, and each of them has had the value $\theta t$.
\end{lemma}

\begin{proof}
A given ticket wins with probability $(1-\zeta)/b=1/t$, so that $G^k_0=1$. Given that $J\ge n$,
$J$ equals $i$ with probability $\theta(1-\theta)^{i-n}$ for $n\le i\le b$, which gives the
values at the times $n\le J$; in particular the ticket $\sigma(i)$ has the value $\theta t$ at time
$i$ if $J\ge i$. Once a win is disclosed, the winner is known. If $J=b+1$, the final
disclosure instead gives terminal value zero to every ticket.
\end{proof}

If there is a winner, then $T(V)\ge t$, and if not, all $b$ maxima are at least $\theta t$, and
$T(V)\ge b\theta t$. The lottery therefore has the factor $t/b=1/(1-\zeta)$ if
$b\theta\ge1$.

\begin{example}\label{ex:two-lower}
For $b=2$ and $\theta=1/2$ we have $\zeta=1/4$ and $t=8/3$. The two processes start at one, and
at time one their values are $4/3$ and $2/3$, in a random order; then either one process ends at $8/3$, or both have had the value $4/3$. Up to scaling, these are the values of the second and
third unit in Example~\ref{ex:design-games}. The factor is $4/3$, hence $\kappa_2\ge4/3$, and with \eqref{eq:kappa2} we get $\kappa_2=4/3$.
\end{example}

Since $\zeta<1/e$ when $b\theta\ge1$, the factor $1/(1-\zeta)$ of one lottery is below
$e/(e-1)$ for every $b$. To get a larger factor, we hold lotteries one after another, and the tickets of
a lottery are whole families of processes.

\begin{lemma}[Composition]\label{lem:composition}
Let $b\ge2$ be an integer. If there are test martingales on $m$ processes with the factor
$0 < z\le b$, then there are test martingales on $bm$ processes with the factor
\begin{equation}\label{eq:composition}
 f_b(z)=\frac z{1-(1-z/b)^b} .
\end{equation}
\end{lemma}

\begin{proof}
Use the lottery to allocate the next stage of the construction to one block of $m$
processes. Choose $\theta=z/b$ so that the case with no winner gives the same lower
bound as the case in which one block continues. Let $G$ be this lottery on $b$ tickets,
and let $E^1,\dots,E^m$ be independent of it, with factor $z$. For $k\in[b]$ and $i\in[m]$ let the process $(k,i)$ equal $G^k_n$ at
the times $n\le b+1$ and $G^k_{b+1}E^i_{n-b-1}$ afterwards. These $bm$ processes are test martingales in one filtration: up to the time $b+1$ it is the
filtration of the lottery, and afterwards it is generated by the lottery and the filtration of
$E^1,\dots,E^m$. The two definitions agree at the time $b+1$ because $E^i_0=1$, and the
martingale property after this time follows from the independence. If the ticket $k$ wins, the processes $(k,i)$ continue as $tE^i$,
and then $T(V)\ge tzm=bm\,f_b(z)$; if there is no winner, every process has had the value
$\theta t=f_b(z)$, and again $T(V)\ge bm\,f_b(z)$.
\end{proof}

For $m=1$ and $z=1$ this is the lottery with $\theta=1/b$. In a repeated composition the rank
at which Simes' event occurs is random: it is the number of processes that are still alive when
a lottery first ends without a winner, and it is one if every lottery has a winner. Since
$f_b(b)=b$, when the initial factor is below $b$, repeated compositions with $b$ blocks stay
below $b$. We therefore let the number of blocks grow. For large $b$ the limit $z'=z/(1-e^{-z})$ of \eqref{eq:composition} satisfies
$e^{z'}\ge e^z+z$, so that each composition raises $e^z$ by about $z$, while it multiplies the
number of processes by $b$. After $d$ compositions the factor is therefore about $\log d$, and
the logarithm of the number of processes is about $d$, up to factors that grow slowly. This is how the iterated logarithm arises in the lower bound. Section~\ref{app:second-order} shows that a
slowly growing number of blocks gives the lower bound of Theorem~\ref{thm:main}(a). For moderate
$K$ compositions give explicit bounds:
with $2$, $4$, $5$ and $5$ blocks, for instance, the factor on $200$ processes is
$f_5(f_5(f_4(f_2(1))))>2.1$.

\subsection{Exact constants for two and three hypotheses}\label{sec:small}

For two processes the upper bound from the potential of Section~\ref{sec:potential} and the
lower bound from the lottery of Example~\ref{ex:two-lower} agree, and $\kappa_2=4/3$. For three
processes we can also find the constant, but the proof needs a finer rule and a different
construction.

\begin{proposition}\label{prop:three}
$\kappa_3=3/2$.
\end{proposition}

The proof is in Section~\ref{app:three}. The stopping rule for the upper bound branches according to whether the first process
reaches $\lambda/2$ before a second process reaches $\lambda/3$. The potential at a
given state is determined only by the numbers of arrivals at its levels. The lower bound comes from three test martingales on
six outcomes, and we have no proof of this kind for $K\ge4$.

\subsection{Tests of the first \texorpdfstring{$m$}{m} ranks}
For arbitrary p-value dependence, the sharp harmonic correction for the first $m$ ranks
is $H_m$ by \citet[Lemma~3.1]{LehmannRomano2005}. In a common filtration, the sharp correction
is exactly the full Simes correction for $m$ processes. Thus the first two or three ranks have
known corrections for every family size.

\begin{proposition}\label{prop:firstranks}
For $1\le m\le K$, $\cjoint(T_m)=\kappa_m$ and $\csep(T_m)=H_m$.
\end{proposition}

At a finite horizon, the $m$th arrival at $\lambda/m$ suffices for rejection. If fewer
processes reach that level, every process that could contribute to rejection has reached
it. Section~\ref{app:firstranks} uses this observation to transfer the event to $m$
martingales, each with expected initial value at most one after rescaling and relabelling.
In Section~\ref{sec:fdr}, $m$ is set by the target false discovery proportion and can be
much smaller than $K$.

\subsection{Proof of Theorem~\ref{thm:main}, and corrections in practice}\label{sec:best}

\begin{proof}[Proof of Theorem~\textup{\ref{thm:main}}]
The upper bound in (a) is Theorem~\ref{thm:upper}(b), and the lower bound is proved in
Section~\ref{app:second-order}. Part (b) is Theorem~\ref{thm:upper}(a). In (c), $\kappa_K$ is
nondecreasing by Section~\ref{sec:constants}, $\kappa_K<H_K$ is
Proposition~\ref{prop:hommel-compare}, $\kappa_2=4/3$ is Example~\ref{ex:two-lower} and
$\kappa_3=3/2$ is Proposition~\ref{prop:three}. Part (d) is \eqref{eq:hommel} with
Proposition~\ref{prop:flat}.
\end{proof}

\paragraph{Corrections in practice}\label{sec:practice-corr}
For two and three hypotheses the exact constants are $4/3$ and $3/2$. For larger $K$,
Proposition~\ref{prop:expmasses} gives an explicit bound at any admissible rate. For
moderate $K$ one can also choose masses numerically using Proposition~\ref{prop:masses},
provided that \eqref{eq:mass-gain} is verified. For $K=200$ the masses of
Section~\ref{app:fixed-rate}, computed at the rate $a=2.404$, satisfy \eqref{eq:mass-gain} in exact
arithmetic and give $\kappa_{200}\le4.14$, compared with $H_{200}\approx5.88$.
The lotteries in Section~\ref{sec:lower} give $\kappa_{200}>2.10363$. A correction for
$K'\ge K$ hypotheses is valid for $K$ hypotheses, and a test of the first $m$ ranks can
use a correction for $m$ hypotheses. No correction is needed in the designs of
Propositions~\ref{prop:one-at-a-time} and~\ref{prop:two}.

\section{Maximal inequalities and other tests}\label{sec:merging}

\subsection{The maximal operator}\label{sec:doob}

The calibration of tests based on running maxima is equivalent to bounding a maximal
operator. For nonnegative integrable random variables $Z_1,\dots,Z_K$ and a filtration
$(\F_n)$, let $\Dop Z=(\sup_n\EE[Z_k\mid\F_n])_{k\le K}$ be the coordinatewise Doob
maximal function.

\begin{theorem}\label{thm:doob}
Let $F$ be as in Definition~\ref{def:constants} and symmetric. Then $\cjoint(F)$ is the smallest
constant $c$ such that
\begin{equation}\label{eq:doob}
 \lambda\,\PP\{F(\Dop Z)\ge\lambda\}\le c\,\EE\sum_{k=1}^KZ_k\qquad(\lambda>0)
\end{equation}
for all probability spaces, filtrations and nonnegative integrable $Z_1,\dots,Z_K$, and $\csep(F)$
is the smallest such constant when every coordinate has a filtration of its own.
\end{theorem}

The coordinates of $\Dop Z$ can attain their maxima at different times. For the
sum of the coordinates at a common time, $\sup_n\|\EE[Z\mid\F_n]\|_{\ell^1_K}$
is the scalar maximal function of $\sum_k Z_k$ and has weak-type constant one.
For Simes' statistic, $T(v)=\sup_y yN_v(y)=\|v\|_{\ell^{1,\infty}_K}$. Thus
\eqref{eq:doob} bounds $\Dop$ from $L^1(\ell^1_K)$ to
$L^{1,\infty}(\ell^{1,\infty}_K)$. The inner weak norm orders the coordinatewise
maxima, and the outer weak norm takes the supremum of $\lambda$ times their
tail probability. The sharp constant is $\kappa_K\sim\log\log K$ in a common
filtration and $H_K$ with separate filtrations.

The classical vector-valued maximal bounds use strong inner norms
\citep{FeffermanStein1971,Bourgain1984,RubioDeFrancia1986}. For the Doob operator,
\citet[Theorems~3.11--3.12]{XieEtAl2019} give weighted $L^p$ and
Musielak--Orlicz bounds with a strong inner $\ell^q$ norm, $q>1$. The weak outer
$L^1$ estimate for dyadic lattice maximal operators in
\citet[Proposition~A.1]{HanninenLorist2019} uses the same Banach lattice for the
input and output coordinates.

For $1<q<\infty$, let $A_q(K)$ be the best constant in \eqref{eq:doob} for $F(v)=\|v\|_{\ell^q_K}$ in a common filtration; it is the constant $\cjoint(G_q)$ of Section~\ref{sec:dictionary} and is at most $q/(q-1)$ for every $K$.
The usual embedding $\|v\|_{\ell^{1,\infty}_K}\le K^{1-1/q}\|v\|_{\ell^q_K}$
gives the constant $K^{1-1/q}A_q(K)$. In the ladder of
Proposition~\ref{prop:ladder}, the terminal vector has a single nonzero coordinate
equal to $K$, while $(\Dop Z)^*_r=K/r$ on every outcome. Therefore
\[
 K^{1-1/q}A_q(K)\ge K^{1-1/q}\Big(\sum_{r=1}^K r^{-q}\Big)^{1/q}\ge H_K,
\]
where the last inequality is H\"older's inequality. Both input norms equal $K$
on the ladder, so the same argument applies with an $\ell^q_K$ input norm.
The embedding cannot give the order $\log\log K$, even with $q$ depending on $K$.
The proof of Theorem~\ref{thm:doob} uses independent relabelling in one direction
and finite-horizon martingale domination in the other (Section~\ref{app:doob}).

\subsection{Rank-dependent critical values}\label{sec:stepup}

For weights $0\le w_1\le\dots\le w_K$ with $w_K>0$ let $S_w(v)=\max_rw_rv^*_r$. The test that
rejects when $S_w(V(n))\ge cK/\alpha$ is the step-up test with the critical values
$\alpha w_r/(cK)$ for the ordered p-values. Simes' statistic has $w_r=r$, and the statistic $T_m$
of the first $m$ ranks has $w_r=\min\{r,m\}$. Weights that are constant between chosen ranks give
the minimum over chosen order statistics, the generalised Hommel rule of
\citet[SI Appendix]{GasparinWangRamdas2025}, whose correction is $C(w)$ below when the chosen quantiles are multiples of $1/K$. Since $S_w\le T$ for its weights, the correction $\kappa_K$
is also enough for it in a common filtration. Under arbitrary dependence the smallest correction
is
\[
 \csep(S_w)=C(w)=\sum_{j=1}^K\frac{w_j-w_{j-1}}j\qquad(w_0=0),
\]
by the extension of Hommel's theorem in \citet[Lemma~3.1]{LehmannRomano2005}
(Section~\ref{app:stepup}); Section~\ref{sec:shape} relates these weights to the shape functions of \citet{BlanchardRoquain2008}. In a common filtration the correction depends on how the weights
compare with $j/\log\log j$.

\begin{proposition}\label{prop:stepup}
Let $0<L_1\le L_2\le\cdots$ be such that the weights $w_j=j/L_j$ do not decrease, and let
$\ell_j=\log(e+\log j)$. There are absolute constants $0<c_1<c_2$ such that, for every $K$,
\[
 c_1\max_{j\le K}\frac{\ell_j}{L_j}\le\cjoint(S_w)\le c_2\max_{j\le K}\frac{\ell_j}{L_j} .
\]
\end{proposition}

For $L_j=1$ this is the order $\log\log K$ of Theorem~\ref{thm:main}, and if $L_j\ge\ell_j$, the
joint constant is bounded. Critical values proportional to $j/\ell_j$, for example, need a
bounded correction in a common filtration, while under arbitrary dependence summation by parts
gives $C(w)=1/\ell_K+\sum_{j<K}1/\{(j+1)\ell_j\}$ for them, which is of order
$\log K/\log\log K$. The iterated logarithm in $\kappa_K$ is thus caused by the high ranks: a
test that selects among the first $j$ ranks needs a correction of order $\log\log j$, and a
step-up test whose critical values are lowered by this factor needs a bounded correction. The
lower bound follows from Proposition~\ref{prop:firstranks}, because $S_w\ge T_m/L_m$ for every
$m$, and the upper bound from a potential of rate two whose masses
are proportional to $1/\{j(e+\log j)^2\}$, a summable sequence (Section~\ref{app:stepup}).

\subsection{Rank-weighted statistics and merging functions}

For the rank-weighted statistics $T^{(q)}$ in Table~\ref{tab:orders}, the potential inequality
gives a correction of order $(\log K)^{1/q}$ for fixed $q>1$, compared with $\log K$ under
separate validity. For $q=1$ the statistic is the sum of the maxima, and the corrections agree
to first order. Theorem~\ref{thm:other} gives the bounds, including the choice of growing $q$
that recovers the upper bound for Simes' statistic.

\begin{table}[t]
\centering\small
\caption{Orders in $K$, or limits, of the smallest corrections (tail constants,
Definition~\ref{def:constants}) for statistics $F$ of the maxima and the corresponding merging
functions of the p-values, under separate validity, which is arbitrary dependence of the
p-values, and under joint validity. Here $T^{(q)}(v)=\{\sum_rr^{q-1}(v^*_r)^q\}^{1/q}$ and
$S_w(v)=\max_rw_rv^*_r$ with $w_r=r/\log(e+\log r)$ (Sections~\ref{sec:rank} and~\ref{sec:stepup}), and $q>1$ is
fixed as $K\to\infty$.}\label{tab:orders}
\begin{tabular}{@{}llcc@{}}
\toprule
statistic $F(V)$ & merging function & separately valid & jointly valid\\
\midrule
$V^*_1$, $rV^*_r$ & Bonferroni, order statistic & $1$ & $1$\\
$(\sum_kV_k^q)^{1/q}$ & generalised mean & $\to q/(q-1)$ & limit below $q/(q-1)$\\
$\sum_kV_k$ & harmonic mean & $\sim\log K$ & $\sim\log K$\\
$T^{(q)}$ & & $\asymp\log K$ & $\asymp(\log K)^{1/q}$\\
$S_w$ & step-up test & $\asymp\log K/\log\log K$ & $\asymp1$\\
$T$ & Simes & $H_K\sim\log K$ & $\kappa_K\sim\log\log K$\\
\bottomrule
\end{tabular}
\end{table}

A merging function valid under arbitrary dependence remains valid for jointly valid p-values,
but its rejection regions can sometimes be enlarged. The grid harmonic merger, admissible
among symmetric mergers under arbitrary dependence, can be improved for every $K\ge2$.
Bonferroni's merger remains admissible. The corrected Simes merger is precise for every $K$
and, for $K=2$, admissible among symmetric mergers (Proposition~\ref{prop:admissible}).
Section~\ref{sec:dictionary} gives the comparisons for generalised means and the
relation with coordinatewise calibration.

\section{Anytime-valid multiple testing}\label{sec:testing}

\subsection{Setting and local tests}\label{sec:testing-setting}

Let $\cH_1,\dots,\cH_K$ be hypotheses, that is, sets of distributions of the data, and let
$(\F_n)$ be the filtration of the whole experiment. For each $k$ let $E^k$ be an e-process for
$\cH_k$ in $(\F_n)$, so that $\EE_P[E^k_\tau\one\{\tau<\infty\}]\le1$ for every stopping time
$\tau$ of $(\F_n)$ and every $P\in\cH_k$. For a distribution $P$ of the data let
$I_0=I_0(P)=\{k:P\in\cH_k\}$ be the set of true hypotheses and $K_0=|I_0|$, and for
$I\subseteq[K]$ write $\cH_I=\bigcap_{k\in I}\cH_k$ and $V_I(n)=(V_k(n))_{k\in I}$. Under every
$P\in\cH_I$ the processes $(E^k)_{k\in I}$ are jointly valid, and the bounds of the previous
sections apply to them with $|I|$ in place of $K$. Our assumption is that the e-process of
every true hypothesis is valid in the filtration of the whole experiment, which includes the data
on the false hypotheses (Section~\ref{sec:design}). Nothing is required of the e-processes of
false hypotheses. The family of $K$ hypotheses is fixed in advance, and the experiment may be
monitored at every time $n$ of this filtration and stopped or continued at any such time. A local test controls its error over time for one intersection hypothesis.
Closed testing uses the local test of the true intersection to obtain a simultaneous
guarantee for all reported sets. The step-up bound uses the maxima of the true
processes to cover every self-consistent set at every time.

\label{sec:local}A \emph{local test} of $\cH_I$ at level $\alpha$ rejects at some time, or never,
and does so with probability at most $\alpha$ under every $P\in\cH_I$. For a nonempty $I$ of
size $s$, let $F_s$ be a symmetric statistic on $[0,\infty)^s$ as in
Definition~\ref{def:constants}, and let $c_s\ge\cjoint[s](F_s)$. The test that rejects as soon as
\begin{equation}\label{eq:local}
 F_s(V_I(n))\ge\frac{s\,c_s}\alpha
\end{equation}
is a local test at level $\alpha$. For Simes' statistic it rejects when
$p_{(r)}(I;n)\le r\alpha/(c_ss)$ for some $r$, where the $p_{(r)}(I;n)$ are the ordered running
p-values of the hypotheses in $I$. Valid choices are $c_1=1$, $c_2=4/3$, $c_3=3/2$, and for
larger $s$ the correction of any potential (Section~\ref{sec:practice-corr}); under separate
validity one has to take $c_s=H_s$.

A potential gives more than a correction. Theorem~\ref{thm:potential} bounds the probability
that the potential reaches one, and this event is in general larger than the event for which the
potential was designed, so that the potential can itself be used as a test.

\begin{proposition}[Potential test]\label{prop:pottest}
Let $\Phi$ be a potential for $s$ processes of rate $a$ with $\Phi(0)<1$, and let
$c=a/\{1-\Phi(0)\}$. For a set $I$ of size $s$, the test that rejects $\cH_I$ at the first time
$n$ with
\[
 \Phi\Big(\frac{\alpha}{cs}\,V_I(n)\Big)\ge1
\]
has level $\alpha$. If $\Phi(v)\ge1$ whenever $F_s(v)\ge1$, it rejects whenever the test
\eqref{eq:local} with $c_s=c$ does.
\end{proposition}

\begin{proof}
The function $v\mapsto\Phi(\alpha v/(cs))$ is a potential of rate $a\alpha/(cs)$ that starts at
$\Phi(0)$. Under $P\in\cH_I$ the $s$ processes of $I$ are jointly valid, and
Theorem~\ref{thm:potential} bounds the probability of rejection by
$\{a\alpha/(cs)\}\,s/\{1-\Phi(0)\}=\alpha$. The second claim is clear, because
$F_s(V_I(n))\ge cs/\alpha$ means $F_s(\alpha V_I(n)/(cs))\ge1$.
\end{proof}

For the potential of Proposition~\ref{prop:masses}, with masses $\mu_j$ on the integers
$a<j\le s$, put $\lambda_s=cs/\alpha$ and $N_{I,n}(y)=\#\{k\in I:V_k(n)\ge y\}$. The potential
test rejects at the first time $n$ at which
\begin{equation}\label{eq:pottest}
 \max_{k\in I}V_k(n)\ge\frac{\lambda_s}a\qquad\text{or}\qquad
 \sum_j\mu_j\Big(1-\frac aj\Big)^{-N_{I,n}(\lambda_s/j)}\ge1 .
\end{equation}
It rejects whenever Simes' test with the correction $c$ does. It also rejects when a single
maximum reaches $\lambda_s/a$, which is below the threshold $\lambda_s$ of Simes' test when
$a>1$, and when maxima at different levels together raise the potential to one. In our simulations it rejected at least as often as Simes' test with either correction and as the grid
harmonic merger (Section~\ref{sec:simulation}).

\subsection{Closed testing and simultaneous true-discovery bounds}\label{sec:closed}
Local tests of all intersection hypotheses give simultaneous bounds by closed testing
\citep{MarcusPeritzGabriel1976,GoemanSolari2011}. Fix $\alpha\in(0,1)$, let $\mathcal U_n$
consist of the empty set and of every nonempty $I$ whose local test has not rejected by time $n$,
and put $d_n(R)=|R|-\max_{I\in\mathcal U_n}|I\cap R|$ for $R\subseteq[K]$. If $I_0$ is not
empty, the local test of $I_0$ never rejects with probability at least $1-\alpha$, and then
$I_0\in\mathcal U_n$ for every $n$. Therefore
\[
 P\{d_n(R)\le|R\setminus I_0|\text{ for all }n\text{ and all }R\subseteq[K]\}\ge1-\alpha
\]
for every distribution $P$ of the data: $d_n(R)$ is a lower bound for the number of false
hypotheses in $R$ that is valid for all sets and all times simultaneously. The analyst may therefore select both the time of reporting and the set $R$ after
inspecting the data. With running maxima, a local rejection based on an earlier
signal still contributes when evidence against other hypotheses arrives later. 

The anytime-valid closed-testing guarantee is that of
\citet[Proposition~1]{Preusse2025}, who uses averages of e-processes in a
common filtration as local tests. In Section~4.1 of the cited version of her preprint, she also considers Simes' local tests based on anytime-valid
p-values, noting that the resulting bounds are not valid under arbitrary
dependence. Our results provide valid corrections for these Simes tests
under both separate and joint validity. In a common filtration, replacing
$H_s$ by $\kappa_s$ enlarges the critical values for intersections of size $s\ge2$.
Each additional local rejection removes a set from $\mathcal U_n$, so the
simultaneous lower bound can only increase. If $sc_s$ does not decrease in $s$, as
for $c_s=\kappa_s$ and for $c_s=H_s$, the critical values $r\alpha/(sc_s)$ do not increase in
$s$, and $d_n(R)$ can be computed with Lemma~6 of \citet{GoemanHemerikSolari2021}, which extends
the shortcut of \citet{GoemanEtAl2019} for Simes' test without correction. If necessary, replace
$sc_s$ by $\max_{1\le j\le s}jc_j$. This preserves validity and
makes the denominators nondecreasing.

\subsection{Step-up procedures and the false discovery proportion}\label{sec:fdr}

Step-up procedures, such as that of \citet{BenjaminiHochberg1995}, select a single set, and the
tail bounds of the previous sections control its false discovery proportion at all times.
Following \citet[Definition~2.5]{BlanchardRoquain2008}, a set $\mathcal R\subseteq[K]$ is
\emph{self-consistent} at the level $\alpha$ for p-values $p_1,\dots,p_K$ if
$p_k\le\alpha|\mathcal R|/K$ for every $k\in\mathcal R$. The Benjamini--Hochberg procedure at the
level $\alpha$ rejects at time $n$ the largest set that is self-consistent for $p(n)$. The running
p-values do not increase, so the rejected sets grow with $n$, and a rejection never has to be
taken back. The false discovery proportion of a set is
$\FDP(\mathcal R)=|\mathcal R\cap I_0|/(|\mathcal R|\vee1)$. To bound the probability of ever reaching an FDP of $x$, it suffices to consider the first
$\min\{K_0,\lceil xK\rceil\}$ ranks among the true hypotheses. Proposition~\ref{prop:firstranks}
gives the exact Simes correction for this restricted range.

\begin{theorem}\label{thm:fdp}
Let $P$ be a distribution of the data with $K_0\ge1$, let $0<\alpha<1$, and for every $n$ let
$\mathcal R_n$ be self-consistent at the level $\alpha$ for $p(n)$. Then, for $0<x\le1$ and
$m_x=\min\{K_0,\lceil xK\rceil\}$,
\[
 P\{\FDP(\mathcal R_n)\ge x\text{ for some }n\}\le\kappa_{m_x}\,\frac{\alpha K_0}{xK}
 \le\kappa_{m_x}\,\frac\alpha x .
\]
Under separate validity the same holds with $H_{m_x}$ in place of $\kappa_{m_x}$.
\end{theorem}

\begin{proof}
Let $\mathcal R=\mathcal R_n$ be nonempty with $\FDP(\mathcal R)\ge x$. Then $\mathcal R$
contains at least $i=\lceil x|\mathcal R|\rceil$ true hypotheses, and $i\le m_x$; each of them has $p_k(n)\le\alpha|\mathcal R|/K<1$, hence $V_k\ge K/(\alpha|\mathcal R|)$. The $i$th largest
maximum $V^*_i(I_0)$ of the true hypotheses is therefore at least $K/(\alpha|\mathcal R|)$, and
\[
 T_{m_x}(V_{I_0})\ge i\,V^*_i(I_0)\ge\frac{\lceil x|\mathcal R|\rceil K}{\alpha|\mathcal R|}
 \ge\frac{xK}\alpha .
\]
The e-processes of the true hypotheses are jointly valid under $P$, and $m_x\le K_0$. By
Proposition~\ref{prop:firstranks} the joint tail constant of $T_{m_x}$ for $K_0$ processes is
$\kappa_{m_x}$, and its separate tail constant is $H_{m_x}$. Consequently the event
$\{T_{m_x}(V_{I_0})\ge xK/\alpha\}$ has probability at most $\kappa_{m_x}\alpha K_0/(xK)$ under
joint and $H_{m_x}\alpha K_0/(xK)$ under separate validity.
\end{proof}

Thus a false discovery proportion of at least $x$ implies Simes' event of the first
$m_x$ ranks among the true hypotheses, and the number $K$ of hypotheses enters the correction
only through $m_x$. For example, when $x=0.05$ and $K=200$, one may use
$\kappa_{10}$ for any $K_0$. If  $c\ge\kappa_{m_x}$, then for the Benjamini--Hochberg
procedure at the level $x\alpha/c$ the probability that the false discovery proportion ever
reaches $x$ is at most $\alpha$. Since $\kappa_m$ does not decrease in $m$, the correction
$\kappa_{\lceil xK\rceil}$ can be used when $K_0$ is not known. The sets $\mathcal R_n$ need not
be those of a step-up procedure: the analyst may choose any self-consistent sets, at any time.
The first step of the proof is the inequality (2.1) of \citet{Su2018} for a fixed sample size;
\citet[Lemma~4.1]{RomanoShaikh2006} and \citet[Theorems~3.2 and~3.3]{LehmannRomano2005} argue in
the same way. The running maxima give validity at all times, also under separate validity, and
the common filtration gives the correction $\kappa_{m_x}$ instead of $H_{m_x}$.

\subsection{The expected maximum false discovery proportion}\label{sec:expected-fdp}
The FDR at a fixed time or at a stopping time is the expectation of the FDP at that time.
Here we bound the expectation of the supremum over time. For this criterion the number
of false hypotheses also enters the correction. Under separate validity, calibration bounds this
expectation directly: a true
hypothesis in a self-consistent set of size $r$ has $V_k\ge K/(\alpha r)$.
The function $h$ of Section~\ref{sec:hommel}, with $\lambda=K/\alpha$, is then at
least $1/r$ for each such hypothesis. Thus $\FDP(\mathcal R_n)\le\sum_{k\in I_0}h(V_k)$ for all $n$, and Lemma~\ref{lem:calibration}
gives
\begin{equation}\label{eq:fdr-sep}
 \EE_P\sup_n\FDP(\mathcal R_n)\le H_K\,\frac{\alpha K_0}K .
\end{equation}
This is the bound of \citet{BenjaminiYekutieli2001} and
\citet[Theorem~4.2]{BlanchardRoquain2008} in an anytime-valid form, and the factor $H_K$ is sharp
under arbitrary dependence \citep{GuoRao2008}. Under joint validity, integrating the bound of
Theorem~\ref{thm:fdp} over $x$ gives
\begin{equation}\label{eq:fdr-joint}
 \EE_P\sup_n\FDP(\mathcal R_n)\le x_0\{1+\log(1/x_0)\}\qquad\text{with }
 x_0=\kappa_{K_0}\,\frac{\alpha K_0}K,
\end{equation}
when $x_0\le1$. For a fixed sample size and p-values that are positively dependent within the
true hypotheses, where $\kappa_{K_0}$ is replaced by one, this is the bound of
\citet[Theorem~3]{Su2018}. The logarithm of the level can be replaced by a logarithm of the
number $L=K-K_0$ of false hypotheses. Let $N$ be an integer with $L\le N<K$, let $h_0=0$ and
$H_0=0$, and for $N\ge1$ let $h_N$ be equal to $h$ on $[K/(\alpha N),\infty)$ and to zero below.
Then $\FDP(\mathcal R)\le\sum_{k\in I_0}h_N(V_k)$ for a self-consistent set $\mathcal R$ of at
most $N$ hypotheses, and $\FDP(\mathcal R)\ge x=1-L/(N+1)$ for a larger one, so that
$\sup_n\FDP(\mathcal R_n)\le\sum_{k\in I_0}h_N(V_k)+\one\{\sup_n\FDP(\mathcal R_n)\ge x\}$. By
Lemma~\ref{lem:calibration}, applied to $h_N$ whose integral is $H_N/\lambda$, and Theorem~\ref{thm:fdp},
\begin{equation}\label{eq:fdr-mixed}
 \EE_P\sup_n\FDP(\mathcal R_n)\le\Big\{H_N+\frac{\kappa_{K_0}}{1-L/(N+1)}\Big\}\frac{\alpha K_0}K .
\end{equation}
For $L=N=0$ this is the bound $\kappa_K\alpha$ of the global null hypothesis. For
$N+1=\lceil(L+1)(1+\kappa_{K_0})\rceil$, or by \eqref{eq:fdr-sep} if this exceeds $K$, the
factor is at most $H_{L+1}+\kappa_{K_0}+1+\log(1+\kappa_{K_0})$. Neither $H_{L+1}$ nor
$\kappa_{K_0}$ can be removed. If the e-processes of the false hypotheses stay at one, the
Benjamini--Hochberg procedure rejects exactly on Simes' event of the true hypotheses at the
level $\alpha K_0/K$, and then it rejects true hypotheses only, so that by Lemma~\ref{lem:scaling} no
factor below $\kappa_{K_0}$ is valid at all levels. The following example gives $H_{L+1}$. The
reason is that joint validity restricts the e-processes of the true hypotheses and does not
restrict those of the false ones.

\begin{example}\label{ex:fdp}
Let $K_0$ hypotheses be true and $L=K-K_0$ false, and let $\eta=\alpha K_0/K$ satisfy
$(L+1)\eta\le1$. One true hypothesis is chosen uniformly at random at time zero, and the
e-processes of the other true hypotheses are identically zero. Let $Q$ be a p-variable,
independent of this choice, that takes each of the values $j\eta$, $j=1,\dots,L+1$, with
probability $\eta$ and the value one otherwise. Let the e-process of the chosen hypothesis be
$K_0$ times the e-process of $Q$ from Proposition~\ref{cor:pvalues}(a), as in the embedding of
Section~\ref{sec:constants}. It climbs through the values $K/(j\alpha)$, $j=L+1,L,\dots,1$, as
long as $Q\le j\eta$, drops to zero when the next value lies below $Q$, and stays at $K/\alpha$ if
it gets there. Until it drops, the e-processes of the false hypotheses stay at one, so that
no self-consistent set contains a false hypothesis, and the chosen hypothesis alone is
self-consistent only if its running p-value has reached $\alpha/K$, in which case the false
discovery proportion is one. If the process drops and $Q=j\eta$ with $2\le j\le L+1$, let the
e-processes of the first $j-1$ false hypotheses jump to $K/\alpha$, one after the other, which is
allowed, because nothing is required of them under $P$. The Benjamini--Hochberg procedure at the level $\alpha$ then rejects
false hypotheses only, until the last of these jumps, after which it rejects $j$ hypotheses,
among them the chosen one. On the event $\{Q>(L+1)\eta\}$, of probability $1-(L+1)\eta$, the false
hypotheses stay at one and nothing is ever rejected. Hence $\sup_n\FDP(\mathcal R_n)=1/j$ when $Q=j\eta$ with $j\le L+1$, and
\[
 \EE_P\sup_n\FDP(\mathcal R_n)=\sum_{j=1}^{L+1}\frac\eta j=H_{L+1}\,\frac{\alpha K_0}K ,
\]
which for $K_0=1$ is the right side of \eqref{eq:fdr-sep}. The filtration is
generated by the choice and the e-process of $Q$. The e-processes of the false hypotheses are
functions of these, and those of the true hypotheses are e-processes in this filtration
(Section~\ref{sec:testing-setting}).
\end{example}

For $K_0=1$ the example also attains the bound of Theorem~\ref{thm:fdp} at
$x=1/j$ for $j=1,\dots,L+1$. It
is a case of the least favourable false hypotheses of \citet[Lemma~2.4]{Su2018}, and by
\citet[Theorem~4]{Su2018} a logarithm of the level is lost even when the p-values of the true
hypotheses are independent.

\section{Simulations}\label{sec:simulation}

We compared tests of the global null hypothesis with $K=200$ and $\alpha=0.05$.
In two designs each unit contributed a vector of Gaussian measurements and each e-process
used the observations for its own metric (Example~\ref{ex:units}). Persistent signals lasted
throughout the experiment. Transient signals occurred in different metrics in successive,
non-overlapping windows. A third design used the coordinated bets of Section~\ref{sec:lower}.
Section~\ref{app:sim} gives the designs, tests and rejection frequencies.

Bonferroni's test, Simes' test with Hommel's correction $H_K\approx5.88$ and the grid harmonic
merger require only the p-values and are valid under arbitrary dependence. Given joint
validity, the same p-values can be used for Simes' test with the correction $4.14$ or for
the potential test (Proposition~\ref{prop:pottest}). The value $4.14$ is an upper bound on $\kappa_{200}$ (Section~\ref{sec:practice-corr}). Two further tests use the e-process paths: their average and a
mixture of averages stopped at eight levels. Both require a common filtration. For the two
processes in Example~\ref{ex:two-pvalues}, for instance, the average has expectation $3/2$ at
a stopping time.

With independent measurements, including all the transient-signal scenarios, uncorrected
Simes is valid by Proposition~\ref{prop:one-at-a-time}. For the correlated Gaussian designs
we have no such guarantee. Under the global null, the valid tests rejected with frequency at
most $0.025$ in the persistent design and $0.032$ in the transient design. The corresponding
maxima for uncorrected Simes were $0.020$ and $0.032$. With coordinated bets, uncorrected
Simes rejected in $2105$ of $20000$ replications, in agreement with the rejection probability
$2.1036\,\alpha\approx0.1052$ from the construction. Simes with either correction, the grid harmonic
merger and the potential test never rejected in this design.

The largest differences between the two corrected Simes tests occurred when many maxima were
similar in size. Capping each process at $1000$ produces such a configuration. With capped
persistent signals and independent measurements, rejection frequencies were $0.94$ with the
joint correction and $0.23$ with Hommel's correction. These frequencies compare the cost of
the two corrections in a design where neither is required. With weak persistent signals and
no cap, a single large maximum could suffice, and Bonferroni's test had the highest rejection
frequency among the five tests using only p-values described above. Under block correlation
the grid harmonic merger rejected more often than jointly corrected Simes, by $0.045$
(paired standard error $0.005$); neither rejection region contains the other
(Section~\ref{sec:dictionary}). The potential test rejected at least as often as either
corrected Simes test and as the grid harmonic merger in every scenario with signals.

In every signal scenario at least one of the two tests using the paths matched or exceeded
the rejection frequencies of all five p-value tests. Averaging did so in every uncapped
scenario. With capped transient signals, evidence for one metric had often declined before
evidence for the next accumulated. Simple averaging then had little power, while the mixture
of stopped averages retained earlier evidence (Figure~\ref{fig:transient}). The choice of
path-based test must be made in advance, and joint validity guarantees the level of both.
The joint corrections and the potential test are particularly useful when only anytime-valid
p-values are available or when a step-up procedure is used.

\section{Discussion}\label{sec:discussion}

The dependence between the observations alone does not determine which
correction is needed when combining anytime-valid p-values. The order in
which the observations become available and the way in which the bets
are chosen matter as well. In many experiments, joint validity can be
established without specifying the joint law of the observations within
a unit. We have shown that this is enough to reduce the correction for
Simes' test from order $\log K$ to order $\log\log K$, although it gives
no improvement for tests of a fixed rank.

\paragraph{The second-order term and stopping rules.}
The leading coefficients in our lower and upper bounds for
$\kappa_K-\log\log K$ are one and two on the $\log\log\log K$ scale,
respectively. We obtain the upper bound in two different ways using
the potential inequality, directly for Simes' statistic and via the
rank-weighted statistics $T^{(q)}$ (Theorem~\ref{thm:other}).
Can the second-order term be improved by a different choice of
potential, or would this require more general stopping rules?
For $K=3$, the rule that attains the sharp bound distinguishes between
different orders of arrival at the levels, whereas the value of a
potential is determined by the arrival counts.
The exact values of $\kappa_K$ for $K\ge4$ remain open.

Under arbitrary dependence, the representation of admissible homogeneous
p-merging functions by calibrators follows from a duality theorem
\citep{VovkWangWang2022}. In our setting, the stopping rules of
Lemma~\ref{lem:budget} play the role of calibrators.
For a rejection region defined by the running maxima at a finite
horizon, we can ask whether the best bound obtained by such rules
is sharp, and whether it can be obtained from a potential.
The martingale representation of
\citet[Lemma~3.1 and Remark~3.8]{BeiglbockNutz2014}
uses predictable trading gains against martingale increments rather
than nonnegative stopping weights with individual budgets.
Whether the corrected Simes merger, which is precise for every $K$,
is admissible among symmetric mergers for $K\ge3$ is another open
question, as is the limiting correction for generalised means of
order below $-1$ in \eqref{eq:means-limit}.

\paragraph{Joint validity and experimental design.}
Although we can establish joint validity for a range of experimental
designs, we do not have a characterisation in terms of the joint law
of the p-values, even for two hypotheses.
Theorem~\ref{thm:criterion} gives a characterisation in a given
filtration, and Proposition~\ref{prop:joint-ville} gives a necessary
but not sufficient condition on the joint law.

Additional assumptions on the experiment can make a correction
unnecessary. For test supermartingales that move one at a time or
have conditionally independent moves, Simes' test is valid without
correction. For two test supermartingales, conditional positive
quadrant dependence also suffices, but for three even conditionally
comonotone moves do not suffice. What conditions on the moves would
extend the positive dependence result to more than two processes?
In particular, we do not know whether uncorrected Simes is valid
in the correlated Gaussian designs of Section~\ref{sec:simulation}.
Between joint and separate validity, a further case of interest is
that of processes that are jointly valid within groups but arbitrarily
dependent between groups, for which we give bounds in
Section~\ref{app:intermediate}.

\paragraph{Anytime-valid multiple testing.}
When the full paths of the e-processes are available, averaging or
stopping individual processes before combining them may be preferable
to combining their running maxima, as illustrated by our simulations.
An advantage of the latter is that the analyst need not decide in
advance when to stop each individual process, and the resulting
p-values can be used in different multiple testing procedures.

For FDP exceedance control, the target FDP determines the number
of ranks $m$ that need to be considered, which can be much smaller
than the number of hypotheses. Joint validity reduces the correction
for these ranks from $H_m$ to $\kappa_m$.
The expectation of the maximum FDP behaves differently. If $L$
hypotheses are false, no correction factor smaller than $H_{L+1}$
in front of $\alpha K_0/K$ is valid uniformly over all levels,
even under joint validity of the true processes.
The exact correction and the best bound at a fixed level remain
open. Thus a common filtration can substantially reduce the cost
of controlling the probability of a large FDP, even in settings
where it offers little improvement for controlling its expected
maximum.

\paragraph{Funding} Rianne de Heide's work was supported by funding from NWO Veni grant number VI.Veni.222.018, Grant ID \url{https://doi.org/10.61686/CYHRG37164}.

\begin{acks}[Use of generative AI]
The authors used Claude (Anthropic, Opus 5.5), a generative AI tool, to refine
the manuscript's structure and language and to write the simulation
code. After a complete first draft of the manuscript had been written,
the authors also used ChatGPT (OpenAI, GPT-6.2) to review and restructure
the manuscript, advise on the division of material between the main
text and the appendix and implement the corresponding changes, generate
critical reviews, check the mathematical arguments and exposition,
and refine the language. ChatGPT was not used to develop the original mathematical ideas,
results, proofs, or simulations.

The authors reviewed all revisions, checked all mathematical results,
proofs, and simulation code, and take full responsibility for the
content of the article.
\end{acks}

\clearpage
\begin{appendix}
\numberwithin{figure}{section}
\numberwithin{table}{section}
\section{Notation}\label{app:notation}

The letter $n$ refers to time, $k$ to processes, $r$ to ranks and $j$ to levels.

\begin{center}\small
\begin{tabular}{@{}p{0.31\textwidth}p{0.62\textwidth}@{}}
\toprule
$E^1,\dots,E^K$ & e-processes, jointly or separately valid (Definition~\ref{def:validity})\\
$V_k(n)$, $V_k$; $V(n)$, $V$ & running maximum and maximum (supremum) of $E^k$; the vectors of them\\
$v^*_1\ge\dots\ge v^*_K$; $N_v(y)$ & the coordinates of $v$ in decreasing order; $\#\{k:v_k\ge y\}$, and $N(y)=N_V(y)$\\
$p_k(n)$, $p_k$; $p_{(1)}\le\dots\le p_{(K)}$ & running and final p-value $1\wedge V_k(n)^{-1}$, $1\wedge V_k^{-1}$; increasing order\\
jointly valid p-variables & vectors that lie above the p-values of jointly valid e-processes, up to small errors (Definition~\ref{def:joint-p})\\
$\tau^k_a$, $R^k_n$, $\rho^k_n$ & certification time of the bound $p_k\le a$, canonical process and best known bound, for random variables $p_k$ in $(0,1]$ (Definition~\ref{def:canonical})\\
$u_k(n)$, $\hat p_k$; \eqref{eq:S}, \eqref{eq:N} & thresholds and rounded p-values; the conditions of Section~\ref{sec:thresholds}\\
$T(v)=\max_rrv^*_r$; $T_m$ & Simes' statistic; the same over the ranks $r\le m$\\
$\cjoint(F)$, $\csep(F)$ & joint and separate tail constants (Definition~\ref{def:constants})\\
$\kappa_K$, $H_K$ & $\cjoint(T)$ and $\csep(T)=\sum_{r\le K}1/r$\\
$\omega^k_n$, $\cB$ & weights and budget of a stopping rule (Lemma~\ref{lem:budget})\\
arrival & the first time at which a process reaches a level\\
$\Phi$, $\varphi_y$, $a$ & potential, its term at the level $y$, and its rate (Definition~\ref{def:potential})\\
$\mu_j$; $\Lambda(a)$ & masses on the levels $1/j$ (Proposition~\ref{prop:masses}); the function of \eqref{eq:Lambda}\\
factor & $z$ such that $T(V)\ge zm$ almost surely (Definition~\ref{def:game})\\
$b$; $\theta$, $\zeta$, $t$ & number of tickets of a lottery; the probability that an examined ticket wins, $(1-\theta)^b$, and the final value $b/(1-\zeta)$ of the winner (Section~\ref{sec:lower})\\
$f_b(z)$ & factor of a composition with $b$ blocks \eqref{eq:composition}\\
$T^{(q)}$, $T_{\beta,q}$; $S_w$, $C(w)$ & the statistics of Section~\ref{sec:rank}; step-up statistic with the weights $w$ and its separate constant (Section~\ref{sec:stepup})\\
$G_q$; $M_{s,K}$ & the statistic $(\sum_kv_k^q)^{1/q}$ of the mean of order $-q$; the mean of order $s$ of the p-values (Section~\ref{sec:dictionary})\\
$\Dop Z$ & coordinatewise Doob maximal function (Section~\ref{sec:doob})\\
$\cH_k$, $I_0$, $K_0$ & hypotheses, set and number of true hypotheses (Section~\ref{sec:testing-setting})\\
$\FDP$ & false discovery proportion (Section~\ref{sec:fdr})\\
\bottomrule
\end{tabular}
\end{center}

\section{Proofs for Section~\ref{sec:setting}}\label{app:setting}

\subsection{The claim in Example~\ref{ex:units}}\label{app:further-setting}

\noindent\textbf{Claim in Example~\ref{ex:units}.}
\emph{If the units are independent under $P$, an e-process for $P$ in the
filtration of the $k$th coordinates is also an e-process in $(\F_n)$.}

Let $E$ be an e-process for $P$ in the filtration $\mathcal C_n=\sigma(X_{1,k},\dots,X_{n,k})$ of
the $k$th coordinates, and let the units be independent under $P$. It suffices to bound
$\EE_PE_\tau$ for stopping times $\tau\le n_0$ of $(\F_n)$, for every $n_0$. On
$\{0,\dots,n_0\}$, $E$ lies below its Snell envelope $\hat E$ in $(\mathcal C_n)$, a
supermartingale with $\hat E_0=\sup_{\tau'}\EE_PE_{\tau'}\le1$, where the supremum is over the
stopping times $\tau'\le n_0$ of $(\mathcal C_n)$ \citep{Neveu1975}. Since $\hat E_{n+1}$ is a
function of the $k$th coordinates of the first $n+1$ units, and unit $n+1$ is independent of
$\F_n$, we have $\EE_P[\hat E_{n+1}\mid\F_n]=\EE_P[\hat E_{n+1}\mid\mathcal C_n]\le\hat E_n$.
Thus $\hat E$ is a supermartingale in $(\F_n)$ as well, and
$\EE_PE_\tau\le\EE_P\hat E_\tau\le\hat E_0\le1$.

\subsection{Proof of Proposition~\ref{prop:one-at-a-time}}\label{app:one-at-a-time}

\begin{restatement}{Proposition}{prop:one-at-a-time}
Let $U$ be a vector of $K$ independent uniform variables, and let $\cA\subseteq[0,1]^K$ be a
Borel set such that $p'\in\cA$ whenever $p\in\cA$ and $p'\le p$. Let $E^1,\dots,E^K$ be test
supermartingales in a common filtration $(\F_n)$ such that, for every $n\ge1$, either at most one
of them changes at time $n$, or $E^1_n,\dots,E^K_n$ are conditionally independent given
$\F_{n-1}$. Then, with $p(n)=(p_k(n))_{k\le K}$,
\[
 \PP\{p(n)\in\cA\text{ for some }n\}\le\PP\{U\in\cA\}.
\]
\end{restatement}

For $x\le v$ in $[0,\infty)^K$, where $x$ stands for the current values of the processes and $v$
for their running maxima, let
\[
 \Xi(x,v)=\PP\big\{\big(1\wedge1/\max(v_k,x_k/U_k)\big)_{k\le K}\in\cA\big\}.
\]
This is the probability of rejection if the processes, from the values $x$ on, reached the
further maxima $x_k/U_k$ independently of each other. Since $\cA$ contains every point that lies
below one of its points, $\Xi(x,v)=1$ when $(1\wedge1/v_k)_k\in\cA$, and
$\Xi(E_0,E_0)\le\PP\{U\in\cA\}$, because $1\wedge U_k/E^k_0\ge U_k$.

\emph{One coordinate.} Fix $k$ and all coordinates of $x$ and $v$ other than the $k$th, and
suppose that $v_k>0$. Let $q(z)$ be the probability of $\cA$ given that the $k$th maximum is
$z>0$, with the other coordinates as in the definition of $\Xi$; it is nondecreasing in $z$. If
the $k$th value moves from $x_k\le v_k$ to $t\ge0$, the new maximum is $\max(v_k,t)$, and the new
value of $\Xi$ is $g(t)=\EE q(\max(v_k,t/U_k))$. We claim that, with
\[
 s=\int_{v_k}^\infty\{q(z)-q(v_k)\}z^{-2}\,dz\ge0,
\]
we have $g(t)\le g(x_k)+s(t-x_k)$ for all $t\ge0$. To see this, let
$g_0(t)=\EE q(t/U_k)=t\int_t^\infty q(z)z^{-2}\,dz$ for $t>0$. This function is absolutely
continuous, and at every continuity point $t$ of $q$ its derivative is
$\int_t^\infty\{q(z)-q(t)\}z^{-2}\,dz$, which is nonnegative and nonincreasing in $t$, because
$q$ is nondecreasing; hence $g_0$ is concave and nondecreasing. For $t\le v_k$ we have
$\PP(\max(v_k,t/U_k)\ge z)=t/z$ for $z>v_k$, and therefore $g(t)=q(v_k)+st=g_0(v_k)+s(t-v_k)$,
while $g(t)=g_0(t)$ for $t\ge v_k$. Since the right derivative of $g_0$ at $v_k$ is
$\int_{v_k}^\infty\{q(z)-q(v_k+)\}z^{-2}\,dz\le s$, the function $g$ is concave and nondecreasing
on $[0,\infty)$ and linear with the slope $s$ on $[0,v_k]$, which gives the claim. If $v_k=0$, then
$x_k=0$, and the $k$th value does not move, because a nonnegative supermartingale that has reached
zero stays there.

\emph{The supermartingale.} Let $\Xi_n=\Xi(E_n,V(n))$. We show that
$\EE[\Xi_n\mid\F_{n-1}]\le\Xi_{n-1}$ for every $n\ge1$. Suppose first that at most one process
changes at time $n$, and let $B^k$ be the event that no process other than the $k$th changes.
These events cover all outcomes, and we assign each outcome to its smallest such $k$. On $B^k$ the inequality above, with $s=s^k$ computed from the values and
maxima at time $n-1$ (and $s^k=0$ if $V_k(n-1)=0$), gives
$\Xi_n\le\Xi_{n-1}+s^k(E^k_n-E^k_{n-1})$, and on $B^j$ with $j\ne k$ the $k$th process does not
change. Therefore $\Xi_n\le\Xi_{n-1}+\sum_ks^k(E^k_n-E^k_{n-1})$ everywhere, and the claim follows,
since the $E^k$ are supermartingales and the $s^k\ge0$ are $\F_{n-1}$-measurable.
There is no integrability issue from the random slopes: $s^k\le 1/V_k(n-1)$ when
$V_k(n-1)>0$, so $s^kE^k_{n-1}\le1$ and $\EE[s^kE^k_n\mid\F_{n-1}]\le1$.
The same bound applies when the other coordinates are updated in succession.

Suppose now that $E^1_n,\dots,E^K_n$ are conditionally independent given $\F_{n-1}$, and reveal
them one after the other. Let $\G_j=\sigma(\F_{n-1},E^1_n,\dots,E^j_n)$, and let $\Xi^{(j)}$ be
the value of $\Xi$ when the first $j$ processes have their values and running maxima of time $n$
and the others those of time $n-1$, so that $\Xi^{(0)}=\Xi_{n-1}$ and $\Xi^{(K)}=\Xi_n$. By the
inequality for one coordinate,
$\Xi^{(j)}\le\Xi^{(j-1)}+s^{(j)}(E^j_n-E^j_{n-1})$ with a $\G_{j-1}$-measurable $s^{(j)}\ge0$, and by
the conditional independence,
$\EE[E^j_n\mid\G_{j-1}]=\EE[E^j_n\mid\F_{n-1}]\le E^j_{n-1}$. This gives
$\EE[\Xi^{(j)}\mid\G_{j-1}]\le\Xi^{(j-1)}$, and the tower property gives the claim.

Thus $(\Xi_n)$ is a supermartingale with values in $[0,1]$. If $p(n)\in\cA$ for some
$n\le n_0$, then $p(n_0)\in\cA$, because $p(n_0)\le p(n)$, and $\Xi_{n_0}=1$. Therefore
$\PP\{p(n)\in\cA\text{ for some }n\le n_0\}\le\EE\Xi_{n_0}\le\EE\Xi_0\le\PP\{U\in\cA\}$ for every
$n_0$.

\subsection{Proof of Proposition~\ref{prop:two}}\label{app:two}

\begin{restatement}{Proposition}{prop:two}
Let $E^1,E^2$ be test supermartingales in a common filtration $(\F_n)$ such that, for every
$n\ge1$, the conditional law of $(E^1_n,E^2_n)$ given $\F_{n-1}$ is positively quadrant dependent.
Then $\PP\{T(V)\ge2/\alpha\}\le\alpha$ for every $\alpha\in(0,1)$: Simes' test needs no
correction.
\end{restatement}

Let $\lambda=2/\alpha$. For $K=2$ Simes' test without correction rejects when one maximum reaches
$\lambda$ or both reach $\lambda/2$, and the set $\cA$ of the p-values at which it rejects
satisfies $\PP\{U\in\cA\}=\alpha$. As in Section~\ref{app:one-at-a-time} let
$\Xi_n=\Xi(E_n,V(n))$. It is enough to show that $\EE[\Xi_n\mid\F_{n-1}]\le\Xi_{n-1}$ for every
$n\ge1$. Indeed, by the last paragraph of that section the probability that
$T(V(n))\ge2/\alpha$ for some $n$ is then at most $\alpha$, for every $\alpha\in(0,1)$. And if
$T(V)\ge2/\alpha$, then for every $\alpha'>\alpha$ there is an $n$ with $T(V(n))\ge2/\alpha'$,
so that $\PP\{T(V)\ge2/\alpha\}\le\alpha'$ for every $\alpha'>\alpha$.

Fix $n$, and write $x=E_{n-1}$ and $v=V(n-1)$. If the test has rejected by time $n-1$, then
$\Xi_n=\Xi_{n-1}=1$. Suppose that it has not, so that $v_1,v_2<\lambda$ and at most one of them
is at least $\lambda/2$. For $t\in[0,\infty)^2$ let $g(t)$ be the value of $\Xi$ when the two
processes move to $t$, so that the maxima become $\max(v_k,t_k)$ and $\Xi_n=g(E_n)$. With independent uniform
$U_1,U_2$ and $m_k=\max(v_k,t_k/U_k)$, put
\[
 a_k(t_k)=\PP(m_k\ge\lambda)=\min\Big\{1,\frac{t_k}\lambda\Big\},\qquad
    b_k(t_k)=\PP(m_k\ge\lambda/2),
\]
where $b_k(t_k)=\min\{1,2t_k/\lambda\}$ if $v_k<\lambda/2$ and $b_k=1$ if $v_k\ge\lambda/2$.
Since the test does not reject when both $m_k$ are below $\lambda$ and not both are at least
$\lambda/2$, we have
\[
 g=1-(1-a_1)(1-a_2)+(b_1-a_1)(b_2-a_2),
\]
and with $d_k=a_k-b_k/2$ this becomes
\begin{equation}\label{eq:h-two}
 g(t)=a_1(t_1)+a_2(t_2)-b_1(t_1)\,d_2(t_2)-d_1(t_1)\,b_2(t_2).
\end{equation}
The functions $b_k$ and $d_k$ are nondecreasing: if $v_k<\lambda/2$, then
$d_k(t_k)=\min\{(t_k-\lambda/2)_+/\lambda,\,1/2\}$, and if $v_k\ge\lambda/2$, then
$d_k=a_k-1/2$.

Let $E'_n$ be a random vector with independent coordinates that have the conditional laws of
$E^1_n$ and $E^2_n$ given $\F_{n-1}$. Nondecreasing functions of the two coordinates of a
positively quadrant dependent pair have a nonnegative covariance \citep{Lehmann1966}. The two
products in \eqref{eq:h-two} therefore have conditional expectations at $E_n$ that are at least
those at $E'_n$, while the first two terms have the same expectations. Hence
$\EE[g(E_n)\mid\F_{n-1}]\le\EE[g(E'_n)\mid\F_{n-1}]$. Finally
$\EE[g(E'_n)\mid\F_{n-1}]\le g(x)=\Xi_{n-1}$, by the argument for conditionally independent values
in Section~\ref{app:one-at-a-time}.

\subsection{Three processes with comonotone moves}\label{app:three-pos}

We describe the test martingales mentioned after Proposition~\ref{prop:two}. Let
$0<\alpha\le3/8$ and $c=1/\alpha$, so that Simes' test without correction rejects when one maximum
reaches $3c$, two reach $3c/2$ or three reach $c$. The processes start at one and move as follows.
\begin{enumerate}[label=\textup{(\arabic*)},leftmargin=2em]
\item With probability $\alpha$ they move to $(3c/8,\,3c/8,\,c)$, and otherwise to $(y,y,0)$ with
$y=5/\{8(1-\alpha)\}$.
\item From $(3c/8,\,3c/8,\,c)$ the third process moves to $3c/2$ with probability $2/3$ and to
zero otherwise.
\item If the third process is at $3c/2$, it moves to $3c$ with probability $1/2$ and to zero
otherwise. If it has dropped, the first process moves to $3c/2$ with probability $1/4$ and to
zero otherwise, and if the first has dropped, the second does the same.
\item If the third process has dropped in (2), the first two move together to $c$ with
probability $3/8$, and to zero otherwise.
\item From $(y,y,0)$ the first two processes move together to $3c/2$ with probability
$2y/(3c)$, and to zero otherwise.
\end{enumerate}
Every move is fair, so these are test martingales in one filtration. At every step the processes
that move are nondecreasing functions of one uniform variable; in the first move this holds
because $y\le3c/8$ for $\alpha\le3/8$. Simes' event occurs in (3) with probability
$1/2+(1/2)\{1-(3/4)^2\}=23/32$, in (4) with probability $3/8$ and in (5) with probability
$2y/(3c)=5\alpha/\{12(1-\alpha)\}$, and it does not occur on the other outcomes. The test
therefore rejects with probability
\[
 \alpha\Big(\frac23\cdot\frac{23}{32}+\frac13\cdot\frac38\Big)+(1-\alpha)\,\frac{5\alpha}{12(1-\alpha)}
 =\alpha\Big(\frac{23}{48}+\frac6{48}+\frac{20}{48}\Big)=\frac{49}{48}\,\alpha .
\]
The excess comes from (4), where the third process has stopped with the maximum $c$ and Simes'
event is completed when the other two reach this level. They rise together and do so with
probability $3/8$, while independent continuations in the sense of
Section~\ref{app:one-at-a-time} would complete the event only with probability
$\frac23\cdot\frac38+\frac13(\frac38)^2=\frac{19}{64}$.

\section{Threshold filtrations and proofs for Section~\ref{sec:structure}}\label{app:structure}

\subsection{Filtrations built from the p-values}\label{sec:thresholds}

Theorem~\ref{thm:criterion} needs a filtration, and the simplest filtrations are built from the
p-values themselves: they disclose the p-values step by step, the large ones first. Let
$p_1,\dots,p_K$ be p-variables, and choose for every $k$ thresholds $1=u_k(0)>u_k(1)>\dots$ that
decrease strictly while they are positive and tend to zero. At time $n$ every p-value above its
threshold is disclosed, and of the others it is known only that they are at most their
thresholds:
\[
 \F_n=\sigma\big(p_j\one\{p_j>u_j(n)\}:j\in[K]\big).
\]
The \emph{threshold processes}
\begin{equation}\label{eq:threshold-process}
 E^k_n=\frac{\one\{p_k\le u_k(n)\}}{u_k(n)},\qquad\text{with $E^k_n=0$ if $u_k(n)=0$,}
\end{equation}
climb along the thresholds and drop to zero when $p_k$ is disclosed. Their p-values are the
rounded values $\hat p_k$, where $\hat p_k$ is the smallest threshold of the $k$th coordinate
that is at least $p_k$. Let $s_k(n)=\PP(p_k\le u_k(n))$, and consider the two conditions
\begin{align}
 \PP\big(p_k\le u_k(n+1)\bigm|\F_n\big)&\le\frac{u_k(n+1)}{u_k(n)}\,\one\{p_k\le u_k(n)\}
 &&\text{for all $k$ and $n$ with }u_k(n)>0,\tag{S}\label{eq:S}\\
 \PP\big(p_k\le u_k(n+1)\bigm|\F_n\big)&=\frac{s_k(n+1)}{s_k(n)}\,\one\{p_k\le u_k(n)\}
 &&\text{for all $k$ and $n$ with }s_k(n)>0.\tag{N}\label{eq:N}
\end{align}
Condition \eqref{eq:N} says that the values disclosed by time $n$ give no information on whether
a p-value that is still hidden will pass its next threshold. Condition \eqref{eq:S} allows them
to give such information, as long as the conditional probability that the next threshold is
passed never exceeds $u_k(n+1)/u_k(n)$; for uniformly distributed p-values \eqref{eq:N} implies
\eqref{eq:S}.

\begin{theorem}\label{thm:thresholds}
The threshold processes are supermartingales in $(\F_n)$ if and only if \eqref{eq:S} holds, and
they are e-processes in $(\F_n)$ if \eqref{eq:N} holds. In both cases they are jointly valid, and
their p-values satisfy $p_k\le\hat p_k<p_k+\varepsilon$ when consecutive thresholds differ by at
most $\varepsilon$. In particular $p$ is jointly valid if \eqref{eq:S} or \eqref{eq:N} holds for
thresholds with arbitrarily small steps.
\end{theorem}

The threshold processes are the canonical processes of Definition~\ref{def:canonical} for the
rounded p-values, provided that the filtration never makes it certain that a hidden p-value
will pass its next threshold.

\begin{proposition}\label{prop:canonical-threshold}
Suppose that no threshold is passed with certainty, that is,
$\PP(p_k\le u_k(n+1)\mid\F_n)<1$ almost surely for all $k$ and $n$. Then the canonical process
$\hat R^k$ of the rounded p-value $\hat p_k$ in the threshold filtration is the threshold
process \eqref{eq:threshold-process} of $p_k$: $\hat R^k_n=E^k_n$ for every $n$. The assumption
holds under \eqref{eq:S}, and under \eqref{eq:N} if $s_k(n+1)<s_k(n)$ whenever $s_k(n)>0$.
\end{proposition}

In a threshold filtration the canonical process, which is defined for every filtration, is
therefore the process that climbs along the thresholds. The proposition is about the rounded p-value and
not about $p_k$ itself: for a single uniformly distributed $p$ and the thresholds
$1,1/2,0$, for example, the canonical process of $p$ pays $2\cdot\one\{p\le1/2\}+p^{-1}\one\{p>1/2\}$ at time one, and this has the
expectation $1+\log2$. In continuous time no rounding is needed. For a uniformly distributed $p$
the process
$t\,\one\{t<1/p\}$, $t\ge1$, climbs along the thresholds $1/t$ and is a martingale with the
supremum $1/p$ \citep[Theorem~2]{ShaferEtAl2011}, and the threshold processes are its discrete
versions.

For several p-values, the condition in the literature that is closest to \eqref{eq:N} is the
reverse martingale model of \citet[Definition~2.1(c)]{HeesenJanssen2015}: for uniform p-values
under the global null hypothesis, their model is \eqref{eq:N} for all thresholds that are common
to the coordinates. They show that the procedure of \citet{BenjaminiHochberg1995} then has a
false discovery rate of exactly $K_0\alpha/K$ when $K_0$ hypotheses are true, so that Simes' test
has level exactly $\alpha$.

The three results are proved in Section~\ref{app:criterion}. Independent p-values satisfy
\eqref{eq:N} for all thresholds, which gives Proposition~\ref{cor:pvalues}(b)
for them, and a single p-variable satisfies it trivially, which gives part (a). In the next
example the p-values are dependent, and the threshold filtration is the history of the failures.

\begin{example}[Common shocks]\label{ex:shocks}
Let $\xi_A$, for the nonempty sets $A\subseteq[K]$, be independent exponential variables with
rates $\beta_A\ge0$, where $\xi_A=\infty$ if $\beta_A=0$, such that $\beta_k=\sum_{A\ni k}\beta_A>0$ for every
$k$. Coordinate $k$ fails at the time $X_k=\min_{A\ni k}\xi_A$ of the first shock that hits it;
this is the multivariate exponential distribution of \citet{MarshallOlkin1967}. The p-values
$p_k=e^{-\beta_kX_k}$ are uniformly distributed, and two of them are dependent when a shock can hit
both coordinates. For times $0=x_0<x_1<\cdots$ that tend to infinity let $u_k(n)=e^{-\beta_kx_n}$.
Then $\{p_k\le u_k(n)\}=\{X_k\ge x_n\}$, and in the threshold filtration at time $n$ one knows which coordinates have failed before $x_n$, and when. Condition
\eqref{eq:N} holds, because a coordinate that has not failed before $x_n$ has been hit by none of
its shocks, and what has been disclosed about the other coordinates is then a function of the
other shocks (Section~\ref{app:criterion}). The threshold processes
$e^{\beta_kx_n}\one\{X_k\ge x_n\}$ are therefore martingales, and $p$ is jointly valid. If only the
singletons have positive rates, the p-values are independent, and if only $[K]$ has, they are equal. One shock for $[K]$ and identically distributed shocks for the singletons give the
example of \citet[Example~3.3]{HeesenJanssen2015}.
\end{example}

Conditions \eqref{eq:S} and \eqref{eq:N} are sufficient for joint validity, but not necessary:
Section~\ref{app:thresholds} gives a jointly valid vector for which both fail for all thresholds
with small steps. General e-processes in a common filtration do not have to climb along
thresholds (Example~\ref{ex:design-games}).

\subsection{Canonical processes and threshold filtrations}\label{app:criterion}\label{app:thresholds}

Fix $k$ and write $p=p_k$, $\tau_a=\tau^k_a$, $\rho_n=\rho^k_n$ and $R=R^k$. Conditional probabilities
are determined up to null sets, but since $D$ is countable, we may fix versions of them for all
$a\in D$ and all $n$, so that all statements below hold outside one null set.

\emph{Certification times and the best known bound.} Let $a\in D$ and
$G=\{\PP(p\le a\mid\F_n)=1\}$. Then $G\in\F_n$ and
$\PP(G\cap\{p>a\})=\EE[\one_G\,\PP(p>a\mid\F_n)]=0$, so that $p\le a$ on $G$ and consequently
$\PP(p\le a\mid\F_m)=1$ on $G$ for every $m\ge n$. Hence $\{\tau_a\le n\}=G$, and $p\le a$ on
$\{\tau_a<\infty\}$. It follows that $\rho_n=\inf\{a\in D:\tau_a\le n\}$ is $\F_n$-measurable, at
least $p$ and at most one, because $\tau_1=0$, and that it does not increase in $n$. Let $Z$ be an
$\F_n$-measurable random variable with $Z\ge p$ almost surely. For every $a\in D$ the bound
$p\le a$ is certain on the event $\{Z\le a\}\in\F_n$, and therefore $\tau_a\le n$ and $\rho_n\le a$ on
this event; hence $\rho_n\le Z$, and $\rho_n$ is the smallest $\F_n$-measurable random variable
that is at least $p$. With $Z=\rho_n$ the same argument shows that $\tau_a\le n$ whenever $a\in D$ and $a\ge\rho_n$.
Therefore $\{a\in D:\tau_a\le n\}=D\cap[\rho_n,1]$, the set $\{a\in D:\tau_a=n\}$ is
$D\cap[\rho_n,\rho_{n-1})$ for $n\ge1$ and $D\cap[\rho_0,1]$ for $n=0$, and \eqref{eq:canonical}
becomes
\begin{equation}\label{eq:canonical-rho}
 R_0=\frac1{\rho_0},\qquad R_n=\frac{\one\{\rho_n<\rho_{n-1}\}}{\rho_n}\quad(n\ge1).
\end{equation}
Every value of $\rho$ is taken first at time zero or at a time at which $\rho$ decreases, and
hence $\sup_nR_n=1/\lim_n\rho_n$.

\emph{Revealed p-values.} If $\tau_a=\infty$, then $\rho_n>a$ for all $n$, so the events
$\{p<a,\,\tau_a=\infty\}$, $a\in D$, are null if $\rho_n\to p$. Conversely, on the event that
$p<\lim_n\rho_n$ there is an $a\in D$ between these two numbers, and $\tau_a=\infty$ for it. This is
the description of revealed p-values in Section~\ref{sec:criterion}. If $p$ is
$\F_\sigma$-measurable for a stopping time $\sigma$ that is finite almost surely, then
$p\one\{\sigma\le n\}+\one\{\sigma>n\}$ is $\F_n$-measurable and at least $p$, so that
$\rho_n=p$ on $\{\sigma\le n\}$, and $p$ is revealed.

\emph{Test supermartingales.} Let $E$ be a nonnegative supermartingale in $(\F_n)$ with $E_0=1$,
let $p=(\sup_nE_n)^{-1}$ and $p(n)=(\max_{m\le n}E_m)^{-1}$. Since $p(n)$ is $\F_n$-measurable
and at least $p$, we have $\rho_n\le p(n)$. For $a\in D$, on the event $\{a<p(n)\}$ all values of
$E$ up to time $n$ are below $1/a$, and $p\le a$ requires that $\sup_{m>n}E_m\ge1/a$, which by
Ville's inequality for $(E_m)_{m\ge n}$ given $\F_n$ has a conditional probability of at
most $aE_n<1$. Hence $\tau_a>n$ on this event, which gives $\rho_n\ge p(n)$, and the two are
equal. By \eqref{eq:canonical-rho},
$R_n=E_n$ if $E_n$ exceeds all earlier values, and $R_n=0$ otherwise.

\begin{restatement}{Theorem}{thm:criterion}
The following are equivalent:
\begin{enumerate}[label=\textup{(\roman*)},leftmargin=2em]
\item there are e-processes $E^1,\dots,E^K$ in $(\F_n)$ with $p_k=(\sup_nE^k_n)^{-1}$ for every
$k\in[K]$;
\item every $p_k$ is revealed in $(\F_n)$, and every canonical process $R^k$ is an e-process in
$(\F_n)$.
\end{enumerate}
If they hold, then $R^k_0=1$ and $p_k=(\sup_nR^k_n)^{-1}$ for every $k$.
\end{restatement}

\begin{proof}[Proof of Theorem~\textup{\ref{thm:criterion}}]
\emph{(i)$\Rightarrow$(ii).} Let $E=E^k$ and $p(n)=1\wedge(\max_{m\le n}E_m)^{-1}$, which is
$\F_n$-measurable and at least $p$. Hence $\rho_n\le p(n)$, and since $p(n)\to p$, $p$ is
revealed. To transfer the stopping bound from $E$ to $R$, we first show that whenever $R$ pays
for a newly certified bound, $E$ can get arbitrarily close to that payment at or after
that time. Specifically, $\sup_{m\ge n}E_m\ge R_n$ for every $n$. For $n=0$ this holds because
$\sup_mE_m=1/p\ge1/\rho_0$. Let $n\ge1$ and $R_n>0$, so that $\rho_n<\rho_{n-1}$. For $m<n$ we have
$E_m\le1/p(n-1)\le1/\rho_{n-1}<1/\rho_n=R_n$, but $\sup_mE_m=1/p\ge R_n$, which gives the
claim. Now let $\tau$ be a stopping time and $0<\eta<1$, and let $\tau'$ be the first time
$m\ge\tau$ at which $E_m\ge(1-\eta)R_\tau$, on $\{\tau<\infty,R_\tau>0\}$, and $\tau'=\infty$
elsewhere. On $\{\tau\le m\}$ the target $(1-\eta)R_\tau$ is known by time $m$, so $\tau'$ is a
stopping time. It is finite on $\{\tau<\infty,R_\tau>0\}$ by the claim, and
$E_{\tau'}\ge(1-\eta)R_\tau$ there. By \eqref{eq:eprocess},
$(1-\eta)\EE[R_\tau\one\{\tau<\infty\}]\le\EE[E_{\tau'}\one\{\tau'<\infty\}]\le1$, and letting
$\eta\downarrow0$ shows that $R$ is an e-process. In particular $\EE R_0\le1$, and since
$R_0=1/\rho_0\ge1$, we get $R_0=1$.

\emph{(ii)$\Rightarrow$(i).} Since $p$ is revealed, $\sup_nR_n=1/\lim_n\rho_n=1/p$, so the
canonical processes are e-processes with the required suprema.
\end{proof}

\begin{restatement}{Theorem}{thm:thresholds}
The threshold processes are supermartingales in $(\F_n)$ if and only if \eqref{eq:S} holds, and
they are e-processes in $(\F_n)$ if \eqref{eq:N} holds. In both cases they are jointly valid, and
their p-values satisfy $p_k\le\hat p_k<p_k+\varepsilon$ when consecutive thresholds differ by at
most $\varepsilon$. In particular $p$ is jointly valid if \eqref{eq:S} or \eqref{eq:N} holds for
thresholds with arbitrarily small steps.
\end{restatement}

\begin{proof}[Proof of Theorem~\textup{\ref{thm:thresholds}}]
Write $Y_n=(p_j\one\{p_j>u_j(n)\})_{j\le K}$ for the vector that is disclosed at time $n$, so
that $\F_n=\sigma(Y_n)$. Since the thresholds decrease, $Y_m$ is a function of $Y_n$ for
$m\le n$, and hence $(\F_n)$ is a filtration. The event $\{p_k\le u_k(n)\}$ is the event that the
$k$th coordinate of $Y_n$ is zero, so it belongs to $\F_n$. If $u_k(n+1)>0$, then
$\EE[E^k_{n+1}\mid\F_n]=\PP(p_k\le u_k(n+1)\mid\F_n)/u_k(n+1)$, and this is at most
$E^k_n=\one\{p_k\le u_k(n)\}/u_k(n)$ if and only if \eqref{eq:S} holds for $k$ and $n$. If
$u_k(n+1)=0$, then $E^k_{n+1}=0$ and \eqref{eq:S} holds trivially. This proves the first claim,
and under \eqref{eq:S} the threshold processes, which start at one, are e-processes.

Under \eqref{eq:N} let $M^k_n=\one\{p_k\le u_k(n)\}/s_k(n)$, and $M^k_n=0$ if
$s_k(n)=0$. If $s_k(n+1)>0$, \eqref{eq:N} gives $\EE[M^k_{n+1}\mid\F_n]=M^k_n$, and if
$s_k(n+1)=0$, then $M^k_{n+1}=0$. Thus $M^k$ is a nonnegative supermartingale with $M^k_0=1$. Since
$p_k$ is a p-variable, $s_k(n)\le u_k(n)$ and therefore $E^k\le M^k$ almost surely, and $E^k$ is an
e-process in $(\F_n)$ by optional stopping and Fatou's lemma.

In both cases let $n_k$ be the first $n$ with $p_k>u_k(n)$; it is finite and at least one.
Then $E^k_n=1/u_k(n)$ for $n<n_k$ and $E^k_n=0$ for $n\ge n_k$, so that
$\hat p_k=u_k(n_k-1)$, and $u_k(n_k)<p_k\le u_k(n_k-1)$ gives
$0\le\hat p_k-p_k<u_k(n_k-1)-u_k(n_k)$.
\end{proof}

\begin{restatement}{Proposition}{prop:canonical-threshold}
Suppose that no threshold is passed with certainty, that is,
$\PP(p_k\le u_k(n+1)\mid\F_n)<1$ almost surely for all $k$ and $n$. Then the canonical process
$\hat R^k$ of the rounded p-value $\hat p_k$ in the threshold filtration is the threshold
process \eqref{eq:threshold-process} of $p_k$: $\hat R^k_n=E^k_n$ for every $n$. The assumption
holds under \eqref{eq:S}, and under \eqref{eq:N} if $s_k(n+1)<s_k(n)$ whenever $s_k(n)>0$.
\end{restatement}

\begin{proof}[Proof of Proposition~\textup{\ref{prop:canonical-threshold}}]
Fix $k$, and let $n_k$ be as in the last proof, so that $\hat p_k=u_k(n_k-1)$. We show that
the best bound on $\hat p_k$ that is known at time $n$ is
$\hat\rho_n=u_k(\min\{n,n_k-1\})$. This variable is $\F_n$-measurable, because $n_k$ is known
at time $n$ on the event $\{n_k\le n\}=\{p_k>u_k(n)\}$, and it is at least $\hat p_k$. Let $Z$
be $\F_n$-measurable with $Z\ge\hat p_k$ almost surely, so that
$Z\ge\hat p_k=\hat\rho_n$ on $\{n_k\le n\}$. On the event $G=\{Z<u_k(n)\}\cap\{n_k>n\}\in\F_n$ the rounded
p-value, which is one of the thresholds, is below $u_k(n)$ and therefore at most $u_k(n+1)$. Then
$p_k\le u_k(n+1)$ on $G$, and $G$ is a null set by the assumption. Hence
$Z\ge u_k(n)=\hat\rho_n$ on $\{n_k>n\}$. By \eqref{eq:canonical-rho}, applied to $\hat p_k$,
the canonical process $\hat R^k$ equals $1/u_k(n)$ for $n<n_k$, that is, on
$\{p_k\le u_k(n)\}$, and zero for $n\ge n_k$; this is the threshold process. For the last
claim, \eqref{eq:S} bounds the conditional probability by $u_k(n+1)/u_k(n)<1$ if $u_k(n)>0$, and
\eqref{eq:N} by $s_k(n+1)/s_k(n)$ if $s_k(n)>0$; if $u_k(n)=0$ or $s_k(n)=0$, the event
$\{p_k\le u_k(n)\}$ is null, and the conditional probability vanishes.
\end{proof}

\emph{How to check \eqref{eq:N}.} Since $\{p_k\le u_k(n)\}\in\F_n$, condition \eqref{eq:N} holds
for $k$ and $n$ if and only if
\[
 \PP(B\cap\{p_k\le u_k(n+1)\})=\frac{s_k(n+1)}{s_k(n)}\,\PP(B\cap\{p_k\le u_k(n)\})
 \qquad\text{for every }B\in\F_n .
\]
For $s_k(n+1)>0$ this says that the conditional law of $Y_n$ given $p_k\le u_k(n+1)$ equals its
conditional law given $p_k\le u_k(n)$, so the condition compares the two events at the thresholds. The condition holds if, on the event $\{p_k\le u_k(n)\}$, the
disclosed vector $Y_n$ is a function of a random element $W$ that is independent of $p_k$. Indeed,
every $B\in\F_n$ then satisfies $B\cap\{p_k\le u_k(n)\}=\{W\in B'\}\cap\{p_k\le u_k(n)\}$ for a
measurable set $B'$, the same holds with $u_k(n+1)$ in place of $u_k(n)$, and the two
probabilities in the display are $\PP(W\in B')s_k(n+1)$ and $\PP(W\in B')s_k(n)$. For
independent p-values we take $W=(p_j)_{j\ne k}$: on the event that $p_k$ is hidden its coordinate
of $Y_n$ is zero, and the other coordinates are functions of the other p-values. Independent
p-values therefore satisfy \eqref{eq:N} for every choice of the thresholds. In
Example~\ref{ex:shocks} we take $W=(\xi_A)_{A\not\ni k}$, which is independent of
$X_k=\min_{A\ni k}\xi_A$. On the event $\{X_k\ge x_n\}$ every shock $\xi_A$ with $A\ni k$ is at
least $x_n$, so that $\min\{X_j,x_n\}=\min\{\min_{A\ni j,\,A\not\ni k}\xi_A,\,x_n\}$ for $j\ne k$,
and the $j$th coordinate of $Y_n$, which is $e^{-\beta_jX_j}\one\{X_j<x_n\}$, is a function of
$\min\{X_j,x_n\}$. Moreover $u_k(n)-u_k(n+1)\le\beta_k(x_{n+1}-x_n)$, so the steps of the
thresholds are small when the times are close to each other.

\emph{The conditions are not necessary.} Let $(p_1,p_2)$ be $(3/5,1)$, $(1,3/5)$ or
$(3/4,3/4)$, each with probability $1/3$. If the outcome is revealed at time one, the processes
that move from one to $\one\{p_k<1\}/p_k$ at that time are test martingales with the suprema
$1/p_k$, so $p$ is jointly valid. For thresholds with steps below $3/20$ the first disclosure,
with $3/4<u_k(1)<1$, shows which p-values equal one and thus reveals the outcome. At the step with $3/5<u_1(n+1)<3/4\le u_1(n)$ the
conditional probability that $p_1\le u_1(n+1)$ is then one on the outcome $(3/5,1)$, while
\eqref{eq:N} requires $1/2$ and \eqref{eq:S} at most $u_1(n+1)/u_1(n)<1$.

\subsection{P-values of e-processes, Proposition~\ref{cor:pvalues} and Lemma~\ref{lem:sep-merging}(a)}\label{app:pvalues}

\emph{Overshoot.} If $p=1\wedge(\sup_nE_n)^{-1}$ for an e-process $E$, $u<1$ and $\PP(p<u)>0$,
then the first time $\tau$ at which $E$ exceeds $1/u$ is finite on $\{p<u\}$, and hence
$1\ge\EE[E_\tau\one\{\tau<\infty\}]>\PP(p<u)/u$. A uniformly distributed p-variable is therefore
not the p-value of any e-process in discrete time; it can only be approximated, which is
the reason for the small errors in Definition~\ref{def:joint-p}. For nonnegative martingales in
discrete time that start at one, the supremum has an atom at one
\citep[Section~8.3]{RamdasEtAl2020}.

\begin{restatement}{Proposition}{cor:pvalues}
\begin{enumerate}[label=\textup{(\alph*)},leftmargin=2em]
\item Let $p=(p_1,\dots,p_K)$ be a vector of p-variables, with arbitrary dependence, and let
$\varepsilon>0$. There are separately valid e-processes whose p-values $\hat p_k$ satisfy
$p_k\le\hat p_k<p_k+\varepsilon$ for every $k$, and $\hat p_k=p_k$ for every $k$ for which $p_k$
takes finitely many values.
\item Independent p-variables are jointly valid, and so are comonotone ones, that is,
$p_k=g_k(U)$ for a uniformly distributed $U$ and nondecreasing functions $g_k$ with
$g_k(u)\ge u$.
\end{enumerate}
\end{restatement}

\emph{Proposition~\ref{cor:pvalues}.}
\begin{proof}[Proof of Proposition~\textup{\ref{cor:pvalues}}]
(a) Consider first one p-variable $p$, and let
$1=u(0)>u(1)>\dots$ be thresholds as in Section~\ref{sec:thresholds} and
$s(n)=\PP(p\le u(n))$. For $K=1$ the filtration $\F_n=\sigma(p\one\{p>u(n)\})$ is trivial on
$\{p\le u(n)\}$, so that
$\PP(p\le u(n+1)\mid\F_n)=\{s(n+1)/s(n)\}\one\{p\le u(n)\}$ when $s(n)>0$, which is \eqref{eq:N}.
By Theorem~\ref{thm:thresholds} the threshold process is an e-process in $(\F_n)$, hence in its
own natural filtration, and its p-value $\hat p$, the smallest threshold that is at least $p$,
satisfies $p\le\hat p<p+\varepsilon$ if consecutive thresholds differ by at most $\varepsilon$.
If $p$ takes the values $u_0>u_1>\dots>u_m$, then $u_0=1$, because $1=\PP(p\le u_0)\le u_0$, and the
thresholds $u(n)=u_n$ for $n\le m$, followed by zero, give $\hat p=p$: the e-process
$E_n=u_n^{-1}\one\{p\le u_n\}$ climbs along the values of $p$ and drops to zero when the next
value lies below $p$.

This process is a function of the p-variable alone, so for a vector of p-variables the
construction, applied to each coordinate, gives e-processes,
each in its own natural filtration, with p-values $\hat p_k$ that equal $p_k$ or lie below
$p_k+\varepsilon$.

(b) For independent p-variables, \eqref{eq:N} holds for all thresholds
(Section~\ref{app:thresholds}), and Theorem~\ref{thm:thresholds}, with thresholds whose steps are
at most $\varepsilon$, gives jointly valid e-processes with p-values below $p_k+\varepsilon$. If
$p_k=g_k(U)$, let $E$ be an e-process for $U$ as in (a), with p-value $\hat U<U+\varepsilon$. Then
$K$ copies of $E$ are jointly valid in its natural filtration, and
$\hat U<U+\varepsilon\le p_k+\varepsilon$ for every $k$.
\end{proof}

\begin{restatement}[(a)]{Lemma}{lem:sep-merging}
Let $F$ be as in Definition~\ref{def:constants}.
$\csep(F)$ is the smallest $c$ for which $p\mapsto cK/F(1/p)$ is a p-merging function.
\end{restatement}

\emph{Lemma~\ref{lem:sep-merging}(a).} 
\begin{proof}[Proof of Lemma~\textup{\ref{lem:sep-merging}(a)}]
The test $cK/F(1/p)\le\alpha$ rejects exactly when
$F(1/p)\ge cK/\alpha$, and for the p-values of e-processes $1/p_k=\max(V_k,1)\ge V_k$, with
equality for the e-processes of Proposition~\ref{cor:pvalues}(a). If $p\mapsto cK/F(1/p)$ is a p-merging function, then
$\PP\{F(V)\ge cK/\alpha\}\le\alpha$ for all separately valid e-processes and all
$\alpha\in(0,1)$. This gives the tail bound for $\lambda>cK$, and for $\lambda\le cK$
the bound is at least one. Hence $c\ge\csep(F)$. Conversely, if $c\ge\csep(F)$, then by Proposition~\ref{cor:pvalues}(a)
$\PP\{F(1/p)\ge cK/\alpha\}\le\alpha$ for all vectors of p-variables with finitely many values.
Finitely many values suffice: rounding each $p_k$ up to the grid
$\{u(1+\varepsilon)^i:i=0,1,\dots\}\cap(0,1]$, with $1$ added, keeps it a p-variable, and on the
event $\{\min_kp_k\ge u\}$ it lowers $F(1/p)$ by at most the factor $1+\varepsilon$, because $F$ is
nondecreasing and homogeneous. Thus for $\lambda>cK$ and sufficiently small $\varepsilon$ the probability of
$\{F(1/p)\ge\lambda,\ \min_kp_k\ge u\}$ is at most $(1+\varepsilon)cK/\lambda$.
Let $u\downarrow0$, using $\PP(\min_kp_k=0)=0$, then $\varepsilon\downarrow0$.
\end{proof}

\subsection{Proof of Lemma~\ref{lem:joint-p}(b)}\label{app:joint-p}

\begin{restatement}[(b)]{Lemma}{lem:joint-p}
Let $F$ be as in Definition~\ref{def:constants}.
$\cjoint(F)$ is the smallest $c$ such that $\PP\{F(1/p)\ge\lambda\}\le cK/\lambda$ for all
$\lambda>0$ and all jointly valid vectors $p$ of p-variables (Definition~\ref{def:joint-p}).
\end{restatement}

Let $p$ be jointly valid, $\lambda>0$ and $\varepsilon>0$, and let $p'$ and $E^1,\dots,E^K$, in a
filtration $(\F_n)$, be as in Definition~\ref{def:joint-p}. The processes $\tilde E^k$ with
$\tilde E^k_0=1$ and $\tilde E^k_{n+1}=E^k_n$ are jointly valid in the filtration
$\tilde\F_0=\{\emptyset,\Omega\}$, $\tilde\F_{n+1}=\F_n$, because a stopping time of
$(\tilde\F_n)$ is either zero or at least one, and their maxima are $\max(V_k,1)=1/\hat p_k$.
Since $F$ is nondecreasing and $1/\hat p_k\ge1/(p'_k+\varepsilon)$,
\[
 \PP\{F(1/(p+\varepsilon))\ge\lambda\}=\PP\{F(1/(p'+\varepsilon))\ge\lambda\}
 \le\PP\{F(1/\hat p)\ge\lambda\}\le\cjoint(F)\frac K\lambda,
\]
with the operations taken coordinatewise. As $\varepsilon\downarrow0$, $F(1/(p+\varepsilon))$
increases to $F(1/p)$, by continuity, so $\PP\{F(1/p)>\lambda\}\le\cjoint(F)K/\lambda$, and
$\PP\{F(1/p)\ge\lambda\}\le\PP\{F(1/p)>\lambda'\}$ for $\lambda'<\lambda$ gives the bound for
$\{F(1/p)\ge\lambda\}$. Conversely, the p-values $p_k=1\wedge V_k^{-1}$ of jointly valid
e-processes form a jointly valid vector, and $1/p_k\ge V_k$. Hence
$\PP\{F(V)\ge\lambda\}\le\PP\{F(1/p)\ge\lambda\}$, and no constant smaller than $\cjoint(F)$
bounds the tails of all jointly valid vectors.

\subsection{Proof of Proposition~\ref{prop:joint-ville}}\label{app:joint-ville}

\begin{restatement}{Proposition}{prop:joint-ville}
Let $p$ be a jointly valid vector of p-variables, $u\in(0,1)^K$ and $0<t\le1$. Then
\[
 \PP(p\le tu)\le t\,\Big\{\PP(p\le u)+\sum_{k=1}^K\big(u_k-\PP(p_k\le u_k)\big)\Big\}.
\]
In particular, if the $p_k$ are uniformly distributed, their joint distribution function $C$
satisfies $C(tu)\le t\,C(u)$.
\end{restatement}

\emph{P-values of jointly valid e-processes.} Suppose first that $p_k=1\wedge V_k^{-1}$ for
jointly valid e-processes $E^1,\dots,E^K$ in a filtration $(\F_n)$. Let $0<\varepsilon<1$, put
$y_k=(1-\varepsilon)/u_k$, and let $\tau_k$ and $\tau'_k$ be the first times at which $E^k$
reaches $y_k$ and $y_k/t$, so that $\tau'_k\ge\tau_k$, $E^k_{\tau_k}\ge y_k$ on
$\{\tau_k<\infty\}$ and $E^k_{\tau'_k}\ge y_k/t$ on $\{\tau'_k<\infty\}$. Since $1/u_k>y_k$, we have
$\{p_k\le u_k\}\subseteq\{\tau_k<\infty\}$, and in the same way
$\{p_k\le tu_k\}\subseteq\{\tau'_k<\infty\}$.

Once the last process reaches its first level, all first crossings have been recorded.
We can then reserve this process's stopping budget for the higher level.
Let $\bar\tau=\max_k\tau_k$, and let $A_k$ be the event that $\bar\tau<\infty$ and that $k$ is
the smallest index with $\tau_k=\bar\tau$, so that on $A_k$ coordinate $k$ is the last to reach
its level. The events $A_k$ are disjoint, their union is $\{\bar\tau<\infty\}$, and $A_k\in\F_{\tau_k}$ with
$A_k\subseteq\{\tau_k<\infty\}$. Since $\tau'_k\ge\tau_k$, the time $\tau^*_k$ that equals
$\tau'_k$ on $A_k$ and $\tau_k$ off $A_k$ is a stopping time, and \eqref{eq:eprocess} gives
\[
 1\ge\EE\big[E^k_{\tau^*_k}\one\{\tau^*_k<\infty\}\big]\ge\frac{y_k}t\,\PP(A_k\cap\{\tau'_k<\infty\})
 +y_k\PP(\tau_k<\infty)-y_k\PP(A_k),
\]
that is, $\PP(A_k\cap\{\tau'_k<\infty\})\le t\{1/y_k-\PP(\tau_k<\infty)+\PP(A_k)\}$. On
$\{p\le tu\}$ every coordinate reaches its level, hence $\bar\tau<\infty$, and the event $A_k$
that occurs has $\tau'_k<\infty$. Summing over $k$, we get
\[
 \PP(p\le tu)\le t\,\Big\{\sum_k\big(1/y_k-\PP(\tau_k<\infty)\big)+\PP(\bar\tau<\infty)\Big\}.
\]
Finally, $\{\bar\tau<\infty\}\setminus\{p\le u\}$ is contained in the union of the events
$\{\tau_k<\infty\}\setminus\{p_k\le u_k\}$, which have the probabilities
$\PP(\tau_k<\infty)-\PP(p_k\le u_k)$, and therefore
$\PP(\bar\tau<\infty)\le\PP(p\le u)+\sum_k\{\PP(\tau_k<\infty)-\PP(p_k\le u_k)\}$. Hence
$\PP(p\le tu)\le t\{\PP(p\le u)+\sum_k(u_k/(1-\varepsilon)-\PP(p_k\le u_k))\}$, and
$\varepsilon\downarrow0$ gives the claim.

\emph{Jointly valid vectors.} Now let $p$ be jointly valid, and let $\varepsilon>0$ be so small
that $u_k+\varepsilon<1$ for every $k$. By Definition~\ref{def:joint-p} there are a vector $p'$
with the law of $p$ and jointly valid e-processes with p-values $\hat p\le p'+\varepsilon$. Let
$u^\varepsilon=u+\varepsilon$ and $t_\varepsilon=\max_k(tu_k+\varepsilon)/(u_k+\varepsilon)\le1$,
so that $\{p'\le tu\}\subseteq\{\hat p\le t_\varepsilon u^\varepsilon\}$. The first part, applied
to $\hat p$, $u^\varepsilon$ and $t_\varepsilon$, gives
\[
 \PP(p\le tu)\le t_\varepsilon\Big\{\sum_{k=1}^K(u_k+\varepsilon)
 -\EE\Big[\sum_{k=1}^K\one\{\hat p_k\le u_k+\varepsilon\}-\prod_{k=1}^K\one\{\hat p_k\le u_k+\varepsilon\}\Big]\Big\}.
\]
A sum of indicators minus their product does not decrease when one of the indicators is raised
from zero to one, and $\one\{\hat p_k\le u_k+\varepsilon\}\ge\one\{p'_k\le u_k\}$. The expectation
is therefore at least $\sum_k\PP(p_k\le u_k)-\PP(p\le u)$, and
\[
 \PP(p\le tu)\le t_\varepsilon\Big\{\PP(p\le u)+\sum_{k=1}^K\big(u_k-\PP(p_k\le u_k)\big)+K\varepsilon\Big\}.
\]
As $\varepsilon\downarrow0$ we have $t_\varepsilon\to t$, which proves the proposition.

\section{Proofs for Section~\ref{sec:tools}}\label{app:tools}

\subsection{Proof of Lemma~\ref{lem:scaling}}\label{app:scaling}

\begin{restatement}[ (Worst cases)]{Lemma}{lem:scaling}
Let $F$ be as in Definition~\ref{def:constants}, and let $z<\cjoint(F)$. Then there are jointly
valid e-processes with $F(V)\ge zK$ almost surely. Hence, for every $c<\cjoint(F)$ and every
$\alpha\in(0,1)$, there are jointly valid e-processes with
$\PP\{F(V(n))\ge cK/\alpha\text{ for some }n\}>\alpha$. The same is true for $\csep(F)$ and
separately valid e-processes.
\end{restatement}

By the definition of $\cjoint(F)$ there are $\lambda>0$ and jointly valid $E^1,\dots,E^K$ in a
filtration $(\F_n)$ such that the event $A=\{F(V)\ge\lambda\}$ has probability $\pi>zK/\lambda$.
We condition on this event: let $\mathbb Q=\PP(\,\cdot\mid A)$ and $\tilde E^k=\pi E^k$. For
every stopping time $\tau$,
\[
 \EE_{\mathbb Q}\big[\tilde E^k_\tau\one\{\tau<\infty\}\big]
    =\EE\big[\one_AE^k_\tau\one\{\tau<\infty\}\big]\le1 ,
\]
so that the $\tilde E^k$ are jointly valid under $\mathbb Q$, and
$F(\tilde V)=\pi F(V)\ge\pi\lambda>zK$, $\mathbb Q$-almost surely. For $\csep(F)$ we start from
separately valid processes; the display then holds for the stopping times of the filtration of
$E^k$, which is also the filtration of $\tilde E^k$, and the $\tilde E^k$ are separately
valid under $\mathbb Q$.

For the second claim choose $c'$ and $z$ with $c<c'<z<\cjoint(F)$ and jointly valid
$\tilde E^1,\dots,\tilde E^K$ with $F(\tilde V)\ge zK$ almost surely. If $c'/\alpha\le z$, put
$\hat E^k=\tilde E^k$. Otherwise let $B$ be an event of probability $z\alpha/c'<1$ that is
independent of the filtration and known at time zero, and put
$\hat E^k=\{c'/(z\alpha)\}\one_B\tilde E^k$; these processes are jointly valid. In both cases
$F(\hat V)\ge c'K/\alpha$ on an event of probability greater than $\alpha$, and since $F$ is
continuous and $c'>c$, on this event $F(\hat V(n))\ge cK/\alpha$ for some $n$. The same construction applies
to separately valid processes.

\subsection{Proof of Proposition~\ref{prop:flat}}\label{app:flat}

\begin{restatement}[ (Flat profiles)]{Proposition}{prop:flat}
Let $j_1<\dots<j_L$ be ranks in $[K]$ and $x_1\ge\dots\ge x_L\ge1$ levels, and put
$\pi_l=(K/j_l)(1/x_l-1/x_{l-1})$, with $1/x_0=0$. If $\sum_l\pi_l\le1$, there are separately
valid e-processes and disjoint events $B_1,\dots,B_L$ with $\PP(B_l)=\pi_l$ such that on $B_l$ at
least $j_l$ of the maxima are at least $x_l$. In particular, for $\lambda\ge KH_K$ the ranks
$1,\dots,K$ with the levels $\lambda/r$ give $\PP\{T(V)\ge\lambda\}\ge H_KK/\lambda$, so that
$\csep(T)=H_K$.
\end{restatement}

This is the construction of \citet[Lemma~3.1(ii)]{LehmannRomano2005}, applied to e-processes
through Proposition~\ref{cor:pvalues}. Let $B_1,\dots,B_L$ be disjoint events with $\PP(B_l)=\pi_l$. On
$B_l$ let a uniformly chosen set of $j_l$ coordinates of a random vector $Y$ equal $x_l$ and the
others zero, and outside these events let $Y=0$. On $B_i$ a fixed coordinate is selected with probability $j_i/K$, so the
contribution of $B_i$ to the mass at $x_i$ is $\pi_i j_i/K$, so that, with $x_{L+1}=0$,
\[
\PP(Y_k\ge y)=\sum_{i\le l}\Bigl(\frac1{x_i}-\frac1{x_{i-1}}\Bigr)=\frac1{x_l}\le\frac1y
\qquad\text{for }x_{l+1}<y\le x_l,
\]
and $\PP(Y_k\ge y)=0$ for $y>x_1$. Thus the $p_k=1\wedge Y_k^{-1}$ are p-variables with finitely
many values, and Proposition~\ref{cor:pvalues} gives separately valid e-processes with maxima
$1/p_k\ge Y_k$. For Simes' statistic take $L=K$, $j_l=l$ and $x_l=\lambda/l\ge1$: then
$\pi_l=K/(l\lambda)$, these probabilities add up to $KH_K/\lambda\le1$, and $T(V)\ge\lambda$ on
each $B_l$, which with \eqref{eq:hommel} gives $\csep(T)=H_K$.

\subsection{Potentials whose levels are spread by a measure}\label{app:potential}

For the statistics $T^{(q)}$ of Section~\ref{sec:rank} the levels of a potential fill the
half-line, and the sum over the levels becomes an integral. The potential inequality remains
true, because such a potential can be replaced by potentials with finitely many levels, to which
Theorem~\ref{thm:potential} applies.

\begin{definition}\label{def:potential-gen}
Let $\nu$ be a Borel measure on $(0,\infty)$, and let $\varphi_y(i)\ge0$, for $y>0$ and
$i\in\{0,1,\dots,K\}$, be measurable in $y$ and nondecreasing in $i$, with
$\int\varphi_y(0)\,\nu(dy)<\infty$ and $\int_{(0,x]}\varphi_y(K)\,\nu(dy)<\infty$ for every $x>0$.
The function
\[
 \Phi(v)=\int\varphi_y\big(N_v(y)\big)\,\nu(dy),\qquad v\in[0,\infty)^K,
\]
is a \emph{potential}. It has \emph{rate} $a>0$ if \eqref{eq:growth} holds for all $y>0$ and
$1\le i\le K$.
\end{definition}

Definition~\ref{def:potential} is the case of a counting measure $\nu$ on finitely many levels.

\begin{theorem}\label{thm:potential-gen}
Let $\Phi$ be a potential in the sense of Definition~\ref{def:potential-gen}, of rate $a$ and
with $\Phi(0)<1$. Then the inequality of Theorem~\ref{thm:potential} holds for $\Phi$: for all
jointly valid e-processes $E^1,\dots,E^K$,
\[
 \PP\{\Phi(V)\ge1\}\le\frac{aK}{1-\Phi(0)} .
\]
Corollary~\ref{cor:potential} and the remark that follows it hold for these potentials as well.
\end{theorem}

\begin{proof}
We deduce the theorem from Theorem~\ref{thm:potential} by collecting the levels into finitely
many. Let $0<\varepsilon<1-\Phi(0)$. Choose $y_0>0$ so small that
$c_0=\int_{(0,y_0]}\varphi_y(K)\,\nu(dy)\le\varepsilon$, put $y_l=(1+\varepsilon)^ly_0$, and let
$L$ be so large that $ay_L\ge1$. For $0\le i\le K$ let
\begin{align*}
 \tilde\varphi_l(i)&=\int_{(y_{l-1},y_l]}\varphi_y(i)\,\nu(dy)\qquad(1\le l\le L),\\
 \tilde\varphi_{L+1}(i)&=\min\Big\{1,\int_{(y_L,\infty)}\varphi_y(i)\,\nu(dy)\Big\}.
\end{align*}
These numbers are finite and nondecreasing in $i$. Let $\tilde\Phi$ be the potential with the finitely
many levels $y_0,\dots,y_L$ that has the term $\tilde\varphi_{l+1}$ at the level $y_l$, where the constant
$c_0$ is added to the term of the level $y_0$:
\[
 \tilde\Phi(v)=c_0+\sum_{l=0}^L\tilde\varphi_{l+1}\big(N_v(y_l)\big).
\]
Each interval of levels of $\Phi$ is thus replaced by its lower end, which a process reaches no
later than any level of the interval. The potential $\tilde\Phi$ has three properties.
\begin{enumerate}[label=\textup{(\roman*)},leftmargin=2em]
\item Its rate is $a(1+\varepsilon)$. Indeed, for $l\le L$, integrating \eqref{eq:growth} over
$(y_{l-1},y_l]$ gives
$\tilde\varphi_l(i)-\tilde\varphi_l(i-1)\le ay_l\,\tilde\varphi_l(i)=a(1+\varepsilon)\,y_{l-1}\tilde\varphi_l(i)$, and at the level
$y_L$ the condition always holds, because $ay_L\ge1$.
\item $\tilde\Phi(0)\le c_0+\int\varphi_y(0)\,\nu(dy)\le\Phi(0)+\varepsilon$.
\item $\tilde\Phi(v)\ge1$ whenever $\Phi(v)\ge1$. Indeed, $N_v(y)$ does not increase in $y$, so that
$\varphi_y(N_v(y))\le\varphi_y(N_v(y_{l-1}))$ for $y>y_{l-1}$, and
$\varphi_y(N_v(y))\le\varphi_y(K)$ for $y\le y_0$. Hence
\[
 \Phi(v)\le c_0+\sum_{l=1}^L\tilde\varphi_l\big(N_v(y_{l-1})\big)
 +\int_{(y_L,\infty)}\varphi_y\big(N_v(y_L)\big)\,\nu(dy).
\]
If the last integral is at least one, then $\tilde\varphi_{L+1}(N_v(y_L))=1$ and $\tilde\Phi(v)\ge1$.
Otherwise the right side is $\tilde\Phi(v)$.
\end{enumerate}
By (iii) and Theorem~\ref{thm:potential}, applied to $\tilde\Phi$,
\[
 \PP\{\Phi(V)\ge1\}\le\PP\{\tilde\Phi(V)\ge1\}\le\frac{a(1+\varepsilon)K}{1-\Phi(0)-\varepsilon},
\]
and $\varepsilon\downarrow0$ gives the theorem. For the truncated expectation bound,
the same comparison gives $\min\{\Phi,1\}\le\min\{\tilde\Phi,1\}$ and
$\EE\min\{\tilde\Phi(V),1\}\le\tilde\Phi(0)+a(1+\varepsilon)K$.
Taking $\varepsilon\downarrow0$ gives $\EE\min\{\Phi(V),1\}\le\Phi(0)+aK$.
For Corollary~\ref{cor:potential} note that
$v\mapsto\Phi(v/\lambda)$ is a potential in the sense of Definition~\ref{def:potential-gen} for
the image of $\nu$ under $y\mapsto\lambda y$, of rate $a/\lambda$; the proofs of the corollary and
of the remark after it then apply without change.
\end{proof}

\section{Proofs for Section~\ref{sec:simes}}\label{app:proofs}

\subsection{The lower bound of Theorem~\ref{thm:main}(a)}\label{app:second-order}

\begin{restatement}[(a)]{Theorem}{thm:main}
Let $\psi=\log\log K$.
	As $K\to\infty$,
		\[
		\psi+\log\psi-\log\log\psi-\log2+o(1)
		\le\kappa_K
		\le\psi+2\log\psi+1+o(1).
		\]
		In particular $\kappa_K\sim\log\log K$ and
		$\kappa_K-\log\log K\asymp\log\log\log K$.
\end{restatement}

We compose lotteries by Lemma~\ref{lem:composition}, starting from one constant process, with a
number of blocks that grows slowly. The exponentiated factor $e^z$ is convenient because
its increment in one composition can be compared directly with $z$.

\begin{lemma}\label{lem:growth}
Let $b\ge2$ be an integer and $0<z\le b$. Then $f_b(z)\le z+1$, and $e^{f_b(z)}\le e^z+ez$ if
$z\ge1$. If $z\le b/2$, then $e^{f_b(z)}\ge e^z+z\,e^{-z^2/b}$.
\end{lemma}

\begin{proof}
Let $\zeta=(1-z/b)^b$, so that $f_b(z)-z=z\zeta/(1-\zeta)$. Since $\zeta\le e^{-z}$,
$f_b(z)\le z/(1-e^{-z})=z+x$ with $x=z/(e^z-1)\le1$. For $z\ge1$, $e^x\le1+(e-1)x$ and
$e^z/(e^z-1)\le e/(e-1)$ give $e^{f_b(z)}\le e^z+(e-1)xe^z\le e^z+ez$. For $z\le b/2$,
$\log(1-z/b)\ge-z/b-z^2/b^2$ gives $\zeta\ge e^{-z-z^2/b}$, and
$e^{f_b(z)}-e^z\ge e^z\{f_b(z)-z\}\ge ze^z\zeta\ge ze^{-z^2/b}$.
\end{proof}

Let $b_i=\lceil(1+2\log i)^2\{1+\log(1+\log i)\}\rceil$ for $i\ge2$. Start from one constant
process, which has the factor $z_1=1$, and compose with $b_i$ blocks at the $i$th step. By
Lemma~\ref{lem:composition} this gives test martingales on $K_d=b_2\cdots b_d$ processes with the
factors $z_i=f_{b_i}(z_{i-1})$, as long as $z_{i-1}\le b_i$. Let $u_i=e^{z_i}$. We show by induction that
$u_i\le e(i+1)^2$, which holds for $i=1$. If $u_{i-1}\le ei^2$, then
$1\le z_{i-1}\le1+2\log i\le b_i/2$ (since $1+2\log i>2$ for $i\ge2$), so that the
$i$th composition is allowed, and
Lemma~\ref{lem:growth} gives
$u_i\le u_{i-1}+e\log u_{i-1}\le ei^2+e(1+2\log i)\le e(i+1)^2$. Hence
$z_{i-1}^2/b_i\le1/\{1+\log(1+\log i)\}\to0$, and Lemma~\ref{lem:growth} gives
$u_i-u_{i-1}\ge(1-\varepsilon_i)z_{i-1}$ with $\varepsilon_i\to0$. Since $z_{i-1}\ge1$, summing
gives $u_d\ge(1-o(1))d$, that is, $z_d\ge\log d-o(1)$. Summing again, now with this lower bound
for $z_{i-1}$, gives $u_d\ge(1-o(1))d\log d$, that is, $z_d\ge\log d+\log\log d-o(1)$. On the
other hand, $\log b_i=2\log\log i+\log\log\log i+O(1)$, so that
$\log K_d=d\{2\log\log d+\log\log\log d+O(1)\}$ and
\[
 \psi_d=\log\log K_d=\log d+\log\log\log d+\log2+o(1).
\]
Hence $\log\log d=\log\psi_d+o(1)$ and $\log\log\log d=\log\log\psi_d+o(1)$, and
\[
 \kappa_{K_d}\ge z_d\ge\psi_d+\log\psi_d-\log\log\psi_d-\log2-o(1).
\]
Finally $\psi_{d+1}-\psi_d=\log(1+\log b_{d+1}/\log K_d)\to0$, $\kappa_K$ is nondecreasing in $K$
and $x+\log x-\log\log x$ increases for large $x$, so it holds for all $K$ with $\psi=\log\log K$.

\subsection{Proof of Proposition~\ref{prop:three}}\label{app:three}

\begin{restatement}{Proposition}{prop:three}
$\kappa_3=3/2$.
\end{restatement}

\emph{Upper bound.} Fix $\lambda>0$. As in the proof of Theorem~\ref{thm:potential}, a process
arrives at a level when it first reaches it, and arrivals at the same time are ordered by the
labels of the processes and then by the levels. We write $E^{(1)}$, $E^{(2)}$, $E^{(3)}$ for the
processes in the order of their arrivals at $\lambda/3$. We say that \emph{case A} holds if
$E^{(1)}$ arrives at $\lambda/2$ before $E^{(2)}$ arrives at $\lambda/3$, and \emph{case B} if
$E^{(2)}$ arrives at $\lambda/3$ before $E^{(1)}$ arrives at $\lambda/2$. Until either of these crossings occurs, the rule spends only $1/3$ on the first arrival
at $\lambda/3$. It then uses the corresponding row below. Unlisted crossings have weight
zero.
\begin{center}\small
\begin{tabular}{@{}llll@{}}
\toprule
 & $E^{(1)}$ & $E^{(2)}$ & $E^{(3)}$\\
\midrule
case A & $\tfrac13$ at $\lambda/3$,\ \ $\tfrac29$ at $\lambda/2$,\ \ $\tfrac49$ at $\lambda$
 & $\tfrac13$ at $\lambda/3$,\ \ $\tfrac23$ at $\lambda/2$ & $1$ at $\lambda/3$\\
case B & $\tfrac13$ at $\lambda/3$,\ \ $\tfrac23$ at $\lambda/2$
 & $\tfrac23$ at $\lambda/3$,\ \ $\tfrac13$ at $\lambda$ & $1$ at $\lambda/3$\\
\bottomrule
\end{tabular}
\end{center}
The first weight is common to both rows. A second or third label is used only after its
arrival, and by the time any branch-specific weight is assigned the branch is known.
If neither crossing that distinguishes the branches occurs, only the first weight can
have been spent. The weights are therefore adapted to the common
filtration, and the weights of every process add up to at most one. An arrival at a level $y$
with the weight $w$ collects at least $wy$.

Suppose that $T(V(n))\ge\lambda$, so that one process has arrived at $\lambda$, two at
$\lambda/2$ or three at $\lambda/3$. We show that the rule has collected at least $2\lambda/3$.
One of the two cases holds: if $E^{(2)}$ has not arrived at $\lambda/3$, the event can only be
that $E^{(1)}$ has arrived at $\lambda$, and then it has arrived at $\lambda/2$.

\emph{Case A.} The arrivals of $E^{(1)}$ at $\lambda/3$ and at $\lambda/2$ have collected
$\lambda/9$ each. For the event, $E^{(1)}$ must arrive at $\lambda$, or $E^{(2)}$ at
$\lambda/2$, or $E^{(3)}$ at $\lambda/3$; every other way to the event passes through one of
these arrivals. The first collects $4\lambda/9$, and before the second or the third, $E^{(2)}$ has
arrived at $\lambda/3$ and collected $\lambda/9$, and each of the two collects $\lambda/3$. In
every case the total is at least $2\lambda/3$.

\emph{Case B.} The arrivals of $E^{(1)}$ and $E^{(2)}$ at $\lambda/3$ have collected $\lambda/9$
and $2\lambda/9$. For the event, $E^{(3)}$ must arrive at $\lambda/3$, or $E^{(1)}$ at
$\lambda/2$, or $E^{(2)}$ at $\lambda$. Each of these arrivals collects $\lambda/3$, and the
total is again at least $2\lambda/3$.

By Lemma~\ref{lem:budget} the collected value has an expectation of at most $3$. The probability
that $T(V(n))\ge\lambda$ for some $n$ is therefore at most $(3/2)\cdot3/\lambda$, and as at the
end of the proof of Proposition~\ref{prop:hommel-compare} this gives $\kappa_3\le3/2$.

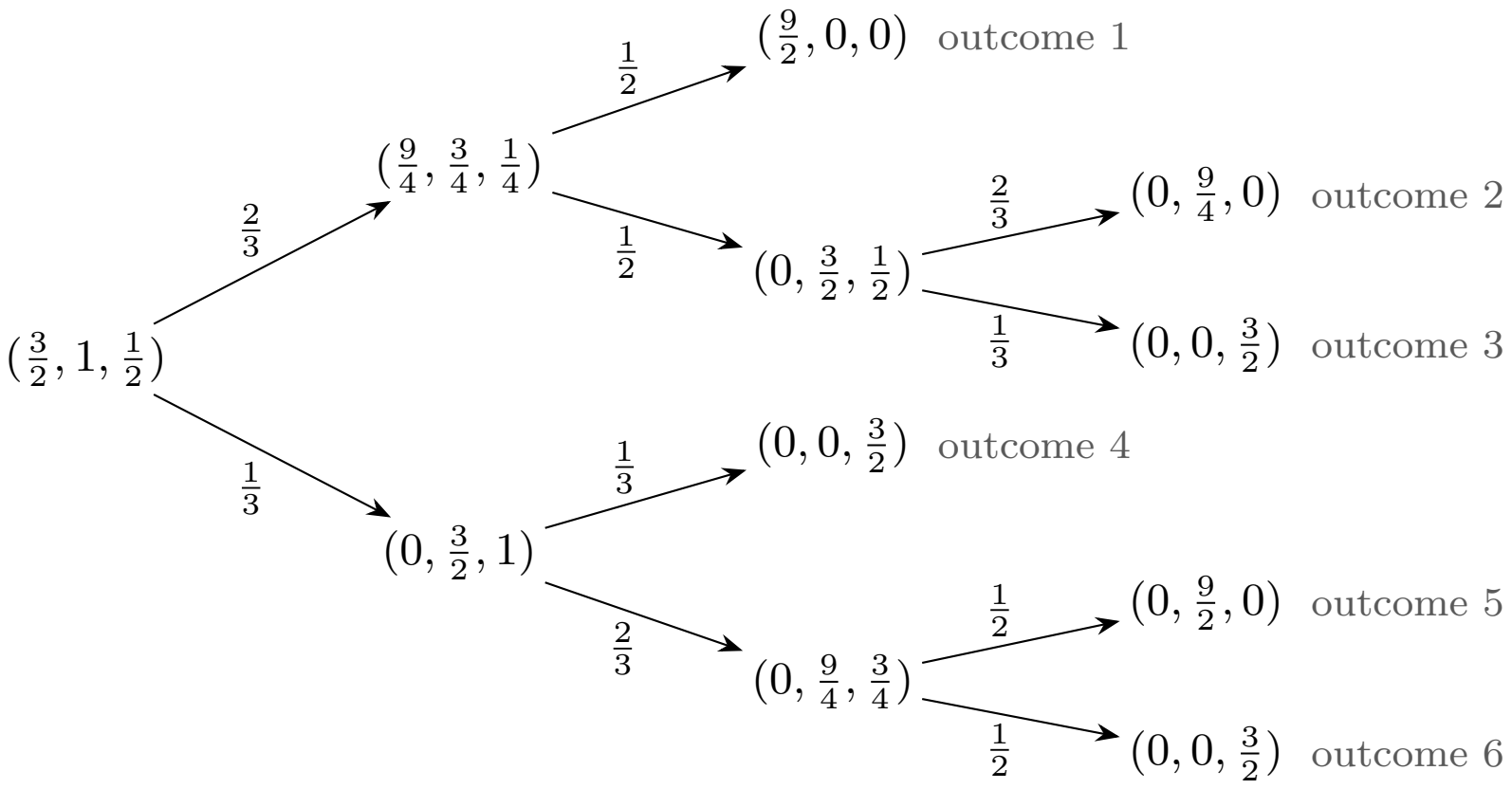
\begin{figure}[!htb]
\centering
\begin{tikzpicture}[xscale=0.93,font=\footnotesize,>=Stealth,
 st/.style={inner sep=1.5pt},
 pr/.style={font=\scriptsize,inner sep=1pt},
 fin/.style={font=\scriptsize,anchor=west,text=black!65}]
\node[st] (r) at (0,0) {$(\tfrac32,1,\tfrac12)$};
\node[st] (u) at (2.8,1.35) {$(\tfrac94,\tfrac34,\tfrac14)$};
\node[st] (d) at (2.8,-1.35) {$(0,\tfrac32,1)$};
\node[st] (u1) at (5.6,2.25) {$(\tfrac92,0,0)$};
\node[st] (u2) at (5.6,0.6) {$(0,\tfrac32,\tfrac12)$};
\node[st] (d1) at (5.6,-0.6) {$(0,0,\tfrac32)$};
\node[st] (d2) at (5.6,-2.25) {$(0,\tfrac94,\tfrac34)$};
\node[st] (u2a) at (8.4,1.15) {$(0,\tfrac94,0)$};
\node[st] (u2b) at (8.4,0.1) {$(0,0,\tfrac32)$};
\node[st] (d2a) at (8.4,-1.7) {$(0,\tfrac92,0)$};
\node[st] (d2b) at (8.4,-2.75) {$(0,0,\tfrac32)$};
\draw[->] (r) -- node[pr,above left] {$\tfrac23$} (u);
\draw[->] (r) -- node[pr,below left] {$\tfrac13$} (d);
\draw[->] (u) -- node[pr,above left] {$\tfrac12$} (u1);
\draw[->] (u) -- node[pr,below left] {$\tfrac12$} (u2);
\draw[->] (d) -- node[pr,above left] {$\tfrac13$} (d1);
\draw[->] (d) -- node[pr,below left] {$\tfrac23$} (d2);
\draw[->] (u2) -- node[pr,above left] {$\tfrac23$} (u2a);
\draw[->] (u2) -- node[pr,below left] {$\tfrac13$} (u2b);
\draw[->] (d2) -- node[pr,above left] {$\tfrac12$} (d2a);
\draw[->] (d2) -- node[pr,below left] {$\tfrac12$} (d2b);
\node[fin] at (u1.east) {outcome $1$};
\node[fin] at (u2a.east) {outcome $2$};
\node[fin] at (u2b.east) {outcome $3$};
\node[fin] at (d1.east) {outcome $4$};
\node[fin] at (d2a.east) {outcome $5$};
\node[fin] at (d2b.east) {outcome $6$};
\end{tikzpicture}
\caption{The martingales $(M^1,M^2,M^3)$ in the proof of $\kappa_3\ge3/2$: their values as the
outcome is revealed, with the conditional probabilities of the steps.}\label{fig:game3}
\end{figure}

\emph{Lower bound.} Consider a random outcome with six values, which have the following
probabilities and final values $Y=(Y^1,Y^2,Y^3)$.
\begin{center}\small
\begin{tabular}{@{}ccccccc@{}}
\toprule
outcome & $1$ & $2$ & $3$ & $4$ & $5$ & $6$\\
\midrule
probability & $\tfrac13$ & $\tfrac29$ & $\tfrac19$ & $\tfrac19$ & $\tfrac19$ & $\tfrac19$\\[2pt]
final values $Y$ & $(\tfrac92,0,0)$ & $(0,\tfrac94,0)$ & $(0,0,\tfrac32)$ & $(0,0,\tfrac32)$
 & $(0,\tfrac92,0)$ & $(0,0,\tfrac32)$\\[2pt]
maxima of $M$ & $(\tfrac92,1,\tfrac12)$ & $(\tfrac94,\tfrac94,\tfrac12)$ & $(\tfrac94,\tfrac32,\tfrac32)$
 & $(\tfrac32,\tfrac32,\tfrac32)$ & $(\tfrac32,\tfrac92,1)$ & $(\tfrac32,\tfrac94,\tfrac32)$\\
\bottomrule
\end{tabular}
\end{center}
The outcome is revealed in three steps: first whether it is at most $3$, then which of the sets
$\{1\}$, $\{2,3\}$, $\{4\}$, $\{5,6\}$ contains it, then the outcome itself. Let $M^i_1=\EE Y^i$,
and let $M^i_2$, $M^i_3$ and $M^i_4$ be the conditional expectations of $Y^i$ after the first,
the second and the third step. Figure~\ref{fig:game3} shows these values, and the last row of the
table gives the maxima of $M^1$, $M^2$ and $M^3$. At the start the values are
$(M^1_1,M^2_1,M^3_1)=(3/2,1,1/2)$, which add up to $3$. Finally let $\Pi$ be a uniformly random
permutation of $\{1,2,3\}$ that is independent of the outcome and revealed at time one, and put
$E^{\Pi(i)}_0=1$ and $E^{\Pi(i)}_n=M^i_n$ for $1\le n\le4$. These are three test martingales in
one filtration with $E^k_0=1$. On every outcome one maximum is at least $9/2$, two are at least
$9/4$, or all three are at least $3/2$. Hence $T(V)\ge9/2$ almost surely, the factor is $3/2$,
and $\kappa_3\ge3/2$.

\FloatBarrier
\subsection{Proof of Proposition~\ref{prop:firstranks}}\label{app:firstranks}

\begin{restatement}{Proposition}{prop:firstranks}
For $1\le m\le K$, $\cjoint(T_m)=\kappa_m$ and $\csep(T_m)=H_m$.
\end{restatement}

\emph{Lower bound.} Let $E^1,\dots,E^m$ be jointly valid with the vector of maxima $V$, and let
$\tilde E^1,\dots,\tilde E^K$ be their embedding into $K$ processes
(Section~\ref{sec:constants}), with the vector of maxima $\tilde V$. The $m$ largest coordinates
of $\tilde V$ are $(K/m)V^*_1,\dots,(K/m)V^*_m$, so that $T_m(\tilde V)=(K/m)T(V)$ and
$\PP\{T_m(\tilde V)\ge(K/m)\lambda\}=\PP\{T(V)\ge\lambda\}$ for every $\lambda$, which shows that
$\cjoint(T_m)\ge\kappa_m$.

\emph{Upper bound.} Let $E^1,\dots,E^K$ be jointly valid in $(\F_n)$. Fix $\lambda>0$ and a horizon $n_0$. By Section~\ref{sec:eprocesses} we may replace the
processes on this horizon by dominating nonnegative martingales with $\EE E^k_0\le1$.
Write $y=\lambda/m$ for the lowest crossing level. We
show that
\begin{equation}\label{eq:slots}
 \PP\{T_m(V(n_0))\ge\lambda\}\le\kappa_m\,\frac K\lambda .
\end{equation}
This proves the claim: if $T_m(V)\ge\lambda$ and $\lambda'<\lambda$, there is
an $n_0$ with $T_m(V(n_0))\ge\lambda'$. First take $n_0\to\infty$ in the bound at
$\lambda'$, then take $\lambda'\uparrow\lambda$.

We consider the processes up to time $n_0$. We want one martingale to follow the first process to
reach $y$, another to follow the second, and so on. The identity of the process to
be followed is unknown until it arrives. We define the martingale by conditioning
on its selected terminal value, so it is defined before the arrival as well.
Arrivals at the same time are ordered by process label. For $j\le m$ let $Y_j$ be the
value at time $n_0$ of the process that is the $j$th to arrive, and let $Y_j=0$ if fewer than
$j$ processes arrive. Put
\[
 M^j_n=\frac mK\,\EE[Y_j\mid\F_n],\qquad1\le j\le m,\ 0\le n\le n_0 .
\]
The nonnegative martingale $M^j$ follows the $j$th process to arrive: once this process has
arrived, the event that process $k$ was the $j$th arrival by time $n$ is in $\F_n$.
On this event $Y_j=E^k_{n_0}$, so $M^j_n=(m/K)E^k_n$ by the martingale property.
The indices selected at the terminal time are distinct,
so that
\[
 \sum_{j\le m}\EE M^j_0=\frac mK\,\EE\sum_{j\le m}Y_j\le\frac mK\,\EE\sum_{k\le K}E^k_{n_0}\le m .
\]
This bound gives a total initial budget of $m$, which we divide equally in expectation.
Let $\Pi$ be a uniformly random permutation of $[m]$ that is independent of $\F_{n_0}$ and
known at time zero. The processes $M^{\Pi(1)},\dots,M^{\Pi(m)}$ are nonnegative martingales in
the filtration $(\sigma(\F_n,\Pi))$, and each of them starts with the expectation $m^{-1}\sum_j\EE M^j_0\le1$, so they
are jointly valid.

Now suppose that $T_m(V(n_0))\ge\lambda$, so that for some $r\le m$ there are $r$ processes whose
maxima up to time $n_0$ are at least $\lambda/r$. If at least $m$ processes arrive, every $M^j$
has the value of at least $(m/K)y$ at the arrival of its process, and all $m$ of them reach
$(m/K)\lambda/m$. If fewer than $m$ processes arrive, each of the $r$ processes is followed by
its own $M^j$, and it reaches $\lambda/r\ge y$ at its arrival or later; hence $r$ of the $M^j$
reach $(m/K)\lambda/r$. In both cases Simes' statistic of the maxima of $M^1,\dots,M^m$ is at
least $(m/K)\lambda$. This statistic is symmetric, and the definition of $\kappa_m$, applied to
the processes $M^{\Pi(i)}$, bounds its probability by
$\kappa_m\,m/\{(m/K)\lambda\}$, which is \eqref{eq:slots}.

\emph{Separate validity.} Let $h$ be the function of Section~\ref{sec:hommel} with $m$ in
place of $K$: it equals $1/r$ on $[\lambda/r,\lambda/(r-1))$ for $2\le r\le m$, one on
$[\lambda,\infty)$ and zero below $\lambda/m$. On the event $\{T_m(V)\ge\lambda\}$ some $r\le m$
maxima are at least $\lambda/r$, so that $\sum_kh(V_k)\ge1$, and
$\int y^{-1}dh(y)=H_m/\lambda$, so Lemma~\ref{lem:calibration} gives $\csep(T_m)\le H_m$. For $\lambda\ge KH_m$,
Proposition~\ref{prop:flat} with the ranks $1,\dots,m$ and the levels $\lambda/r$ gives
$\PP\{T_m(V)\ge\lambda\}\ge H_mK/\lambda$, and therefore $\csep(T_m)=H_m$.

\section{Further results and proofs for Section~\ref{sec:merging}}\label{app:rank}

\subsection{Between the harmonic mean and Simes' test}\label{sec:rank}

For $q\ge1$ let
\[
 T^{(q)}(v)=\Big(\sum_{r=1}^Kr^{q-1}(v^*_r)^q\Big)^{1/q},\qquad v\in[0,\infty)^K .
\]
For $q=1$ this is the sum $\sum_kv_k$, the statistic of the harmonic mean of the p-values
\citep{Wilson2019}, and as $q\to\infty$ it tends to Simes' statistic $T(v)$. In analysis
$T^{(q)}(v)$ is the quasinorm of $v$ in the Lorentz space $\ell^{1,q}_K$
\citep{Lorentz1950}; see \citet[Chapter~4]{BennettSharpley1988}. Like Simes' test, a test based
on $T^{(q)}$ rejects when $j$ p-values are of order $j\alpha/K$, for every $j$: if $j$ maxima are equal
to $h$ and the others vanish, then $T^{(q)}=W_j^{1/q}h$, where
$W_j=\sum_{r\le j}r^{q-1}$ lies between $j^q/q$ and $j^q$. The statistics are comparable with
Simes' statistic: for every $q>1$ and every $v$,
\begin{equation}\label{eq:comparison}
 q^{-1/q}\,T(v)\le T^{(q)}(v)\le\min\Big\{H_K^{1/q}\,T(v),\ \sum_{k=1}^Kv_k\Big\}.
\end{equation}
Indeed, $T^{(q)}(v)^q\ge(v^*_j)^qW_j\ge(jv^*_j)^q/q$ for every $j$; moreover
$r^{q-1}(v^*_r)^q\le T(v)^q/r$ and $r^{q-1}(v^*_r)^q\le T(v)^{q-1}v^*_r$ for every $r$, and
$T(v)\le\sum_kv_k$. By the first inequality in \eqref{eq:comparison}, the tail of Simes'
statistic is bounded by the tail of $T^{(q)}$: for all e-processes and every $\lambda>0$,
\begin{equation}\label{eq:simes-by-rank}
  \PP\{T(V)\ge\lambda\}\le\PP\big\{T^{(q)}(V)\ge q^{-1/q}\lambda\big\},
\end{equation}
so that $\kappa_K\le q^{1/q}\,\cjoint(T^{(q)})$ and $H_K\le q^{1/q}\,\csep(T^{(q)})$.
Weights that depend on the rank are also used for ordered p-values in the rank truncated
product \citep{DudbridgeKoeleman2003} and the generalised Simes test \citep{Sarkar2008}, and for
the ordered absolute values of regression coefficients in the sorted $\ell_1$ norm
\citep{BogdanEtAl2015}.

\begin{theorem}\label{thm:other}
Let $q>1$ be fixed, and let $\vartheta_q=\sup_{x>0}x^q/(e^x-1)$ and
$\chi_q=\frac q{q-1}\{(q-1)\vartheta_q\}^{1/q}$. As $K\to\infty$,
\begin{align*}
 q^{-1/q}H_K&\le\csep(T^{(q)})\le(1+o(1))\log K,\\
 H_K^{1/q}&\le\cjoint(T^{(q)})\le(\chi_q+o(1))(\log K)^{1/q}.
\end{align*}
For the sum, $q=1$, both constants are $(1+o(1))\log K$. Moreover, if $q$ grows with $K$ as
$q=\psi+2\log\psi$, where $\psi=\log\log K$, then
\begin{equation}\label{eq:rank-simes}
 \kappa_K\le q^{1/q}\,\cjoint(T^{(q)})\le\psi+2\log\psi+1+O\Big(\frac{\log\psi}\psi\Big).
\end{equation}
\end{theorem}

Under arbitrary dependence the correction is of order $\log K$ for all $q$, and in a common
filtration it is of order $(\log K)^{1/q}$: for the harmonic mean the two corrections agree to
first order, and the gain increases with $q$, towards Simes' test. The bound
\eqref{eq:rank-simes} is the upper bound of Theorem~\ref{thm:main}(a), so \eqref{eq:simes-by-rank} loses nothing to this order.

The joint upper bounds follow from the potential inequality, like the bounds for Simes'
statistic. Simes' event is a union of $K$ events $\{N_v(1/r)\ge r\}$, and its potentials have their
levels at the points $1/j$. The statistic $T^{(q)}$ depends on the numbers $N_v(y)$ at all
levels, because $T^{(q)}(v)^q=\int_0^\infty W_{N_v(y)}\,d(y^q)$ by the layer-cake formula. Its
potential therefore has a term at every level, and it is an integral in the sense of
Remark~\ref{rem:integral},
\[
 \Phi(v)=\int_0^\infty\varphi_y\big(N_v(y)\big)\,\frac{dy}y .
\]
As in Proposition~\ref{prop:masses}, the term of a level $y<1/a$ starts at a mass $m(y)$ and, up to a cut-off,
is multiplied by $(1-ay)^{-1}$ at each arrival, which is the largest growth that
\eqref{eq:growth} allows. We take the smallest masses for which the growth of the term of
every level is at least the part of this level in the layer-cake formula, so that
$\Phi(v)-\Phi(0)\ge T^{(q)}(v)^q$ for all $v$. The separate upper bound is a calibration, and the lower bounds come from
\eqref{eq:simes-by-rank} and from the ladder of Proposition~\ref{prop:ladder}
(Section~\ref{app:rp-joint}).

\paragraph{Other exponents}\label{sec:other-exponents}
The statistics $T^{(q)}$ are the case $\beta=q-1$ of the family
\[
 T_{\beta,q}(v)=\Big(\sum_{r=1}^Kr^\beta(v^*_r)^q\Big)^{1/q},\qquad\beta\ge0,\ q\ge1,
\]
which for $\beta=0$ consists of the statistics of the generalised means. The same methods apply
to the whole family, but for the other exponents a common filtration does not change the order of the correction, although for $\beta=0$ and $q>1$ it lowers the limit of the constant
\eqref{eq:means-limit}. If $q>\beta+1$, both tail constants lie between $1$ and $q/(q-\beta-1)$,
and if $q<\beta+1$, both are of order $K^{(\beta+1)/q-1}$ (Section~\ref{app:rp-joint}). In
both cases the upper bounds hold already under separate validity, and jointly valid processes
attain their order.

\subsection{The scale \texorpdfstring{$T^{(q)}$}{T(q)}}\label{app:rp-joint}

Fix $q>1$, and let $W_j=\sum_{r\le j}r^{q-1}$ and $W_0=0$. Since
$\{v^*_r\ge y\}=\{N_v(y)\ge r\}$, the statistic has the layer-cake representation
\begin{equation}\label{eq:layer}
 T^{(q)}(v)^q=\sum_{r=1}^Kr^{q-1}\int_0^{v^*_r}d(y^q)=\int_0^\infty W_{N_v(y)}\,d(y^q).
\end{equation}
For $0<s<1$ let
\[
 \Gamma_q(s)=\max_{1\le j\le K}\frac{W_j}{(1-s)^{-j}-1},\qquad
 I_q=\int_0^1qs^{q-1}\Gamma_q(s)\,ds .
\]
Since $(1-s)^{-j}-1\ge js$ and $W_j\le W_K$, we have $\Gamma_q(s)\le W_K/s$ and $I_q<\infty$.

\begin{theorem}\label{thm:rp-joint}
If $E^1,\dots,E^K$ are jointly valid, then for every $\lambda>0$
\[
 \PP\{T^{(q)}(V)\ge\lambda\}\le c_q\,\frac K\lambda,\qquad
 c_q=\frac q{q-1}\big\{(q-1)I_q\big\}^{1/q}.
\]
\end{theorem}

\begin{proof}
At level $y$ we require a gain of at least $qy^qW_i$ after $i$ arrivals.
Integrating this gain recovers \eqref{eq:layer}. For $ay<1$ the smallest initial
mass allowing this gain at every $i$ is determined by the maximum in $\Gamma_q$.
Fix $a>0$ and let $\nu(dy)=dy/y$. For $ay<1$ let $m(y)=qy^q\Gamma_q(ay)$ and
\[
 \varphi_y(i)=\min\big\{m(y)(1-ay)^{-i},\ m(y)+qy^qW_K\big\},
\]
and for $ay\ge1$ let $\varphi_y(i)=qy^qW_i$. These numbers are nondecreasing in $i$, and the cut-off in the first formula keeps the terms
integrable near $y=1/a$. For $ay<1$,
$(1-ay)\varphi_y(i+1)$ is the minimum of $m(y)(1-ay)^{-i}$ and $(1-ay)\{m(y)+qy^qW_K\}$, hence at
most $\varphi_y(i)$, which is \eqref{eq:growth}; for $ay\ge1$ condition \eqref{eq:growth} always
holds. Since the integrability conditions of Definition~\ref{def:potential-gen} follow from
$\Gamma_q(s)\le W_K/s$ and $q>1$, $\Phi(v)=\int\varphi_y(N_v(y))\,\nu(dy)$ is a potential of
rate $a$. By the definition of $\Gamma_q$, $\varphi_y(i)-\varphi_y(0)\ge qy^qW_i$ for all $y$ and
$i$, and by \eqref{eq:layer}
\[
 \Phi(v)-\Phi(0)\ge\int_0^\infty qy^{q-1}W_{N_v(y)}\,dy=T^{(q)}(v)^q ,
\]
which is at least one when $T^{(q)}(v)\ge1$. With $s=ay$,
$\Phi(0)=\int_0^{1/a}qy^{q-1}\Gamma_q(ay)\,dy=a^{-q}I_q$. By Theorem~\ref{thm:potential-gen} and
the remark after Corollary~\ref{cor:potential},
$\cjoint(T^{(q)})\le a\{1+\Phi(0)\}=a+a^{1-q}I_q$, which is smallest at
$a=\{(q-1)I_q\}^{1/q}$, where it equals $c_q$.
\end{proof}

The masses $m(y)$ are the smallest ones for which the growth of every term is at least its part
$qy^qW_{N_v(y)}$ of \eqref{eq:layer}, and $I_q$ is, up to the factor $a^{-q}$, their total. The
proof uses the weights $r^{q-1}$ only through the numbers $W_j$, so with $W_j=\sum_{r\le j}w_r$ it
gives the same bound for the statistic $\{\sum_rw_r(v^*_r)^q\}^{1/q}$ with arbitrary weights
$w_r\ge0$.

\begin{lemma}\label{lem:I-bound}
Let $\vartheta_t=\sup_{x>0}x^t/(e^x-1)$. For $q\ge2$,
\[
 I_q\le\vartheta_q\log K+q\,\vartheta_{q-1}+\frac{1+q/K}{q-1},
 \qquad\text{and}\qquad
 \vartheta_t\le\Big(\frac te\Big)^t+\Big(\frac{t-1}e\Big)^{t-1}\quad\text{for }t\ge1,
\]
where the last term is one for $t=1$. For $1<q<2$, $I_q\le\vartheta_q\log K+(q+1)/(q-1)$.
\end{lemma}

\begin{proof}
Since the weights $r^{q-1}$ do not decrease, $W_j\le\int_0^jx^{q-1}dx+j^{q-1}=j^q/q+j^{q-1}$,
and $W_j/j$ does not decrease in $j$. For $s<1/K$ we use $(1-s)^{-j}-1\ge js$, which gives
$\Gamma_q(s)\le\max_jW_j/(js)=W_K/(Ks)$ and
\[
 \int_0^{1/K}qs^{q-1}\Gamma_q(s)\,ds\le\frac{qW_K}K\int_0^{1/K}s^{q-2}\,ds=\frac{qW_K}{(q-1)K^q}
 \le\frac{1+q/K}{q-1} .
\]
For $s\ge1/K$ we use $(1-s)^{-j}\ge e^{js}$. If $q\ge2$, then for every $j$
\[
 \frac{W_j}{(1-s)^{-j}-1}\le\frac1{qs^q}\cdot\frac{(js)^q}{e^{js}-1}+\frac1{s^{q-1}}\cdot\frac{(js)^{q-1}}{e^{js}-1}
  \le\frac{\vartheta_q}{qs^q}+\frac{\vartheta_{q-1}}{s^{q-1}}.
\]
This gives $\int_{1/K}^1qs^{q-1}\Gamma_q(s)\,ds\le\vartheta_q\log K+q\,\vartheta_{q-1}$. If $1<q<2$,
we bound the second term by $j^{q-2}/s\le1/s$ instead, using $e^{js}-1\ge js$. It then
contributes $q\int_{1/K}^1s^{q-2}ds=q(1-K^{1-q})/(q-1)$ to the integral, and since
$K^{1-q}\ge1/K$, this and the bound for $s<1/K$ add up to at most $(q+1)/(q-1)$, which gives the
last claim. Finally,
$x^t/(e^x-1)=x^te^{-x}+x^te^{-x}/(e^x-1)\le x^te^{-x}+x^{t-1}e^{-x}$, because $e^x-1\ge x$, and
$x^te^{-x}\le(t/e)^t$ for all $x>0$.
\end{proof}

\begin{restatement}{Theorem}{thm:other}
Let $q>1$ be fixed, and let $\vartheta_q=\sup_{x>0}x^q/(e^x-1)$ and
$\chi_q=\frac q{q-1}\{(q-1)\vartheta_q\}^{1/q}$. As $K\to\infty$,
\begin{align*}
 q^{-1/q}H_K&\le\csep(T^{(q)})\le(1+o(1))\log K,\\
 H_K^{1/q}&\le\cjoint(T^{(q)})\le(\chi_q+o(1))(\log K)^{1/q}.
\end{align*}
For the sum, $q=1$, both constants are $(1+o(1))\log K$. Moreover, if $q$ grows with $K$ as
$q=\psi+2\log\psi$, where $\psi=\log\log K$, then
\begin{equation*}
 \kappa_K\le q^{1/q}\,\cjoint(T^{(q)})\le\psi+2\log\psi+1+O\Big(\frac{\log\psi}\psi\Big).\tag{\ref*{eq:rank-simes}}
\end{equation*}
\end{restatement}

\begin{proof}[Proof of Theorem~\textup{\ref{thm:other}}]
\emph{Separate validity.} The lower bound follows from \eqref{eq:simes-by-rank} and
$\csep(T)=H_K$. For the upper bound, $T^{(q)}(v)\le\sum_kv_k$ by \eqref{eq:comparison}, and it
suffices to bound the constant of the sum. Let $0<\varepsilon<1$ and $y_0=\varepsilon\lambda/K$,
and let $h(y)=\min\{y,\lambda\}/\{(1-\varepsilon)\lambda\}$ for $y\ge y_0$ and $h(y)=0$ for
$y<y_0$. If $\sum_kV_k\ge\lambda$, then either some $V_k\ge\lambda$, or the maxima that are at
least $y_0$ add up to at least $\lambda-Ky_0=(1-\varepsilon)\lambda$; in both cases
$\sum_kh(V_k)\ge1$. The measure $dh$ has an atom of size $y_0/\{(1-\varepsilon)\lambda\}$ at
$y_0$ and the density $1/\{(1-\varepsilon)\lambda\}$ on $(y_0,\lambda)$, so that
$\int y^{-1}dh(y)=\{1+\log(K/\varepsilon)\}/\{(1-\varepsilon)\lambda\}$. By
Lemma~\ref{lem:calibration} and Markov's inequality,
$\csep(\sum_kv_k)\le\{1+\log(K/\varepsilon)\}/(1-\varepsilon)$, and $\varepsilon=1/\log K$ gives
\begin{equation}\label{eq:sum-sep}
 \csep\Big(\sum_kv_k\Big)\le\log K+\log\log K+2+o(1).
\end{equation}

\emph{Joint validity.} On the ladder of Proposition~\ref{prop:ladder} the ordered maxima are
$K/r$ on every outcome, so that $T^{(q)}(V)=K(\sum_rr^{q-1}r^{-q})^{1/q}=KH_K^{1/q}$ and
$\cjoint(T^{(q)})\ge H_K^{1/q}$; for $q=1$ this is $\cjoint(\sum_kv_k)\ge H_K$, which with
\eqref{eq:sum-sep} gives the claim for the sum. For fixed $q>1$, Lemma~\ref{lem:I-bound} gives
$I_q\le\vartheta_q\log K+O(1)$, and Theorem~\ref{thm:rp-joint} gives
$\cjoint(T^{(q)})\le\frac q{q-1}\{(q-1)\vartheta_q\log K+O(1)\}^{1/q}=(\chi_q+o(1))(\log K)^{1/q}$.

\emph{Growing $q$.} In \eqref{eq:rank-simes} the first inequality is \eqref{eq:simes-by-rank},
and by Theorem~\ref{thm:rp-joint} it remains to bound $q^{1/q}c_q$ for $q=\psi+2\log\psi$. Let
$K\to\infty$, so that $q\to\infty$. Since $\{(q-1)/e\}^{q-1}\le(e/q)(q/e)^q$,
Lemma~\ref{lem:I-bound} gives $\vartheta_q\le(q/e)^q(1+e/q)$ and
$q\,\vartheta_{q-1}\le e\,(q/e)^q\{1+e/(q-1)\}$, and therefore
\[
 I_q\le\Big(\frac qe\Big)^q\log K\,\Big\{1+O\Big(\frac1q\Big)\Big\},
\]
because $1/\log K=e^{-\psi}$ is of smaller order than $1/q$. Hence
\[
 q^{1/q}c_q=\frac q{q-1}\big\{q(q-1)I_q\big\}^{1/q}
 \le\frac{q^2}{q-1}\cdot\frac{\{q(q-1)\log K\}^{1/q}}e\cdot\Big\{1+O\Big(\frac1q\Big)\Big\}^{1/q}.
\]
By the choice of $q$ we have $e^q=\psi^2\log K$, so that the middle factor is
$\{q(q-1)/\psi^2\}^{1/q}\le(q/\psi)^{2/q}=1+O(\log\psi/\psi^2)$, because
$q/\psi=1+2\log\psi/\psi$. The last factor is $1+O(1/q^2)$, and $q^2/(q-1)=q+1+O(1/q)$. The
right side is therefore $q+1+O(\log\psi/\psi)$, as in \eqref{eq:rank-simes}.
\end{proof}

\emph{Other exponents.} We prove the claims of Section~\ref{sec:rank} on the family
$T_{\beta,q}$. Let $G_s(v)=(\sum_kv_k^s)^{1/s}$. For $s>1$ the function
$h(y)=\min\{(y/\lambda)^s,1\}$ satisfies $\sum_kh(V_k)\ge1$ when $G_s(V)\ge\lambda$, and
$\int y^{-1}dh(y)=s/\{(s-1)\lambda\}$, which gives $\csep(G_s)\le s/(s-1)$ by
Lemma~\ref{lem:calibration}. Let $q>\beta+1$ and $s=q/(\beta+1)$. Since
$r(v^*_r)^s\le G_s(v)^s$, we have $r^\beta(v^*_r)^{q-s}\le G_s(v)^{q-s}$ for every $r$, so that
$T_{\beta,q}(v)^q\le G_s(v)^{q-s}\sum_r(v^*_r)^s=G_s(v)^q$ and
$\csep(T_{\beta,q})\le q/(q-\beta-1)$. On the other hand $T_{\beta,q}(v)\ge v^*_1$, and therefore
$\cjoint(T_{\beta,q})\ge1$ by the example that follows \eqref{eq:one-rank}.

Let $q<\beta+1$, put $\gamma=(\beta+1)/q>1$, and fix $s$ with $1/\gamma<s<1$. For $\lambda'>0$
let $y_0=\lambda'K^{-1/s}$, and let $h(y)=\min\{(y/\lambda')^s,1\}$ for $y\ge y_0$ and $h(y)=0$
for $y<y_0$. Suppose that $\sum_kh(v_k)<1$. If $v^*_r\ge y_0$, then $rh(v^*_r)<1$, and hence
$v^*_r<\lambda'r^{-1/s}$; if $v^*_r<y_0$, the same bound holds because $r\le K$. Since
$\beta-q/s>-1$, it follows that
\[
 T_{\beta,q}(v)^q<\lambda'^q\sum_{r\le K}r^{\beta-q/s}
 \le\frac{\lambda'^qK^{q(\gamma-1/s)}}{\min\{1,\,q(\gamma-1/s)\}} .
\]
With $A=\min\{1,q(\gamma-1/s)\}^{-1/q}$ this shows that $\sum_kh(V_k)\ge1$ when
$T_{\beta,q}(V)\ge A\lambda'K^{\gamma-1/s}$. The measure $dh$ has an atom of size $1/K$ at $y_0$
and the density $sy^{s-1}\lambda'^{-s}$ on $(y_0,\lambda')$, and therefore
$\int y^{-1}dh(y)\le K^{1/s-1}/\{(1-s)\lambda'\}$. By Lemma~\ref{lem:calibration} and Markov's
inequality, $\csep(T_{\beta,q})\le AK^{\gamma-1}/(1-s)$. For the lower bound let $y\ge1$, and let
$E^1=\dots=E^K$ be one process that starts at one and moves to $y$ with probability $1/y$ and to
zero otherwise. These processes are jointly valid, and with probability $1/y$ all maxima equal
$y$, so that $T_{\beta,q}(V)=y(\sum_{r\le K}r^\beta)^{1/q}\ge yK^\gamma(\beta+1)^{-1/q}$ and
$\cjoint(T_{\beta,q})\ge(\beta+1)^{-1/q}K^{\gamma-1}$.

\subsection{Shape functions}\label{sec:shape}
\citet{BlanchardRoquain2008} describe the step-up procedures that control the false discovery
rate under arbitrary dependence by a probability distribution $\nu$ on $[K]$, which they view as a prior for the number of
rejections: the critical values are $\alpha\beta_\nu(r)/K$ with the
shape function $\beta_\nu(r)=\sum_{j\le r}j\,\nu(\{j\})$ (their Theorem~4.2). For the global null
hypothesis these are the tests of Section~\ref{sec:stepup} with the correction $C(w)$: the weights $w/C(w)$
are the shape function of the prior $\nu(\{j\})=(w_j-w_{j-1})/\{jC(w)\}$, and their theorem
reduces to Hommel's inequality. The correction $C(w)$ is thus the sum of the numbers
$(w_j-w_{j-1})/j$, which the prior normalises. For the linear shape these numbers are $1/j$, and
their sum $H_K$ is the correction of \citet{BenjaminiYekutieli2001}. Both constants of
$S_w$ lie between $\max_rw_r/r$, the bound for the single ranks, and $C(w)$; for
$w_r=r^\gamma$ with $\gamma>1$ these bounds differ by a factor of at most
$\max\{\gamma,\gamma/(\gamma-1)\}$. The statistics of Section~\ref{sec:rank} fit into the same
scheme. For $w_r=r^{(\beta+1)/q}$,
\begin{equation}\label{eq:rank-shape}
 (\beta+1)^{-1/q}\,S_w(v)\le T_{\beta,q}(v)\le H_K^{1/q}\,S_w(v),
\end{equation}
as in \eqref{eq:comparison}, so that $T_{\beta,q}$ is, up to these factors, the step-up statistic
with a power shape, and the line $q=\beta+1$ corresponds to the linear shape. As in
Section~\ref{sec:rank}, among the power shapes a common filtration changes the order of the
correction only at the linear one. In general the order can change only where $C(w)$ is much
larger than $\max_rw_r/r$, and there a potential, whose masses grow with the number of arrivals
at a level, gives a smaller correction: its bound,
the rate times one plus the total mass, is of the order of $\log\log K$ for the linear shape and
bounded for the shape $j/\log(e+\log j)$ (Proposition~\ref{prop:stepup}).

\subsection{Step-up tests}\label{app:stepup}

\emph{The separate constant.} Let $r_1<\dots<r_L$ be the ranks $j$ with $w_j>w_{j-1}$, and let
$x_l=\lambda/w_{r_l}$, so that $x_1>\dots>x_L$. Let $h$ equal $1/r_l$ on $[x_l,x_{l-1})$, with
$x_0=\infty$, and zero below $x_L$. If $S_w(V)\ge\lambda$, some $r$ maxima are at least
$\lambda/w_r$, and this level is $x_l$ for an $l$ with $r_l\le r$, hence $\sum_kh(V_k)\ge1$.
Summation by parts gives
$\int y^{-1}dh(y)=\lambda^{-1}\sum_l(w_{r_l}-w_{r_{l-1}})/r_l=C(w)/\lambda$, where $w_{r_0}=0$,
and Lemma~\ref{lem:calibration} gives $\csep(S_w)\le C(w)$. For
$\lambda\ge\max\{w_K,KC(w)\}$, Proposition~\ref{prop:flat} with the ranks $r_l$ and the levels
$x_l$ gives $\PP\{S_w(V)\ge\lambda\}\ge C(w)K/\lambda$, and hence $\csep(S_w)=C(w)$.

\begin{restatement}{Proposition}{prop:stepup}
Let $0<L_1\le L_2\le\cdots$ be such that the weights $w_j=j/L_j$ do not decrease, and let
$\ell_j=\log(e+\log j)$. There are absolute constants $0<c_1<c_2$ such that, for every $K$,
\[
 c_1\max_{j\le K}\frac{\ell_j}{L_j}\le\cjoint(S_w)\le c_2\max_{j\le K}\frac{\ell_j}{L_j} .
\]
\end{restatement}

\begin{proof}[Proof of Proposition~\textup{\ref{prop:stepup}}]
Let $M_K=\max_{j\le K}\ell_j/L_j$.

\emph{Lower bound.} Let $m\le K$. Since the $L_j$ do not decrease, $w_r\ge r/L_m$ for $r\le m$,
so that $S_w(v)\ge T_m(v)/L_m$ and $\cjoint(S_w)\ge\cjoint(T_m)/L_m=\kappa_m/L_m$ by
Proposition~\ref{prop:firstranks}. By Theorem~\ref{thm:main}, $\kappa_m\ge1$ for every $m$ and $\kappa_m\sim\log\log m$, hence $\kappa_m\ge c_1\ell_m$ with an absolute
constant $c_1>0$. The maximum over $m$ gives the lower bound.

\emph{Upper bound.} Let $d_j=2\ell_j$ and $w^\circ_j=j/d_j$. Then $w_j\le2M_Kw^\circ_j$ for
$j\le K$, so that $S_w\le2M_KS_{w^\circ}$ and $\cjoint(S_w)\le2M_K\,\cjoint(S_{w^\circ})$, and we show
that $\cjoint(S_{w^\circ})\le5$. The numbers $d_j\ge2$ and $w^\circ_j$
increase with $j$: as a function of $\log x$, $d(x)=2\log(e+\log x)$ has a derivative below one,
and $d\ge2$, so $\log x-\log d(x)$ increases.

We use the potentials of Section~\ref{sec:upper} with the levels $1/w^\circ_j$ in place of
$1/j$ and the rate two. Let $\mu_j\ge0$ be masses on the indices $j\le K$ with $w^\circ_j>2$,
and let $\Phi$ be the potential with the terms $\mu_j(1-2/w^\circ_j)^{-i}$ at the levels
$1/w^\circ_j$ and the term $\one\{i\ge1\}$ at the level $1/2$. It has rate two, and
$\Phi(0)=\sum_j\mu_j$. If $S_{w^\circ}(v)\ge1$, then $N_v(1/w^\circ_r)\ge r$ for some $r$: if
$w^\circ_r\le2$, a maximum has reached the level $1/2$, and if $w^\circ_r>2$, every level
$1/w^\circ_j$ with $j\ge r$ has at least $r$ arrivals. Hence $\Phi(v)-\Phi(0)\ge1$ on
$\{S_{w^\circ}(v)\ge1\}$, provided that
\begin{equation}\label{eq:maxtype-gain}
 \sum_{j\ge r}\mu_j\Big\{\Big(1-\frac2{w^\circ_j}\Big)^{-r}-1\Big\}\ge1
 \qquad\text{for every $r$ with }w^\circ_r>2 ,
\end{equation}
and then $\cjoint(S_{w^\circ})\le2(1+\sum_j\mu_j)$ by the remark after
Corollary~\ref{cor:potential}. If $w^\circ_K\le2$, there is no such $r$, and no masses are needed. Otherwise let
$\mu_j=2e^{-d_j}/j$, add $1/6$ to $\mu_K$, and let $w^\circ_r>2$. For $j\ge r$ we have $(1-2/w^\circ_j)^{-r}\ge e^{2rd_j/j}$, which is at least
$e^{d_j}$ if $j\le2r$, and then
$\mu_j\{(1-2/w^\circ_j)^{-r}-1\}\ge2(1-e^{-d_j})/j\ge2(1-e^{-2})/j$. If $2r\le K$, the left
side of \eqref{eq:maxtype-gain} is therefore at least
$2(1-e^{-2})\sum_{j=r}^{2r}1/j\ge2(1-e^{-2})\log2\ge1$. If $2r>K$, the level of the index $K$
alone gives at least $(e^{d_K}-1)/6\ge(e^2-1)/6\ge1$. Finally $e^{-d_j}=(e+\log j)^{-2}$, and
comparison with an integral gives
\[
 \sum_j\mu_j\le\frac16+2\Big(\frac1{e^2}+\int_1^\infty\frac{dx}{x(e+\log x)^2}\Big)
    =\frac16+2\Big(\frac1{e^2}+\frac1e\Big)<\frac32 ,
\]
so that $\cjoint(S_{w^\circ})\le2(1+3/2)=5$ and $\cjoint(S_w)\le10M_K$.
\end{proof}

\subsection{Comparison with merging under arbitrary dependence}\label{sec:dictionary}

The separate constants are the constants of the theory of merging p-values
\citep{VovkWang2020,VovkWangWang2022}: by Lemma~\ref{lem:sep-merging}(a), $p\mapsto cK/F(1/p)$
is a p-merging function if and only if $c\ge\csep(F)$. Call a Borel function
$\phi:[0,1]^K\to[0,\infty)$, nondecreasing in each argument, a \emph{merging function for
jointly valid e-processes} if $\PP\{\phi(p)\le\alpha\}\le\alpha$ for every $\alpha\in(0,1)$ and
every vector $p$ of p-values of jointly valid e-processes. Then $p\mapsto cK/F(1/p)$ is such a
function if and only if $c\ge\cjoint(F)$ (Section~\ref{app:merging}). Every p-merging function
is a merging function for jointly valid e-processes, and Table~\ref{tab:compare}, in which
$M_{s,K}$ is the mean of order $s$, compares the two theories. One result remains true without
change.

\begin{table}[t]
\centering\small
\caption{Merging functions under arbitrary dependence
\citep{Ruger1978,Hommel1983,VovkWang2020,VovkWang2021,VovkWangWang2022} and in a common
filtration: the smallest valid constant in front of the function, and admissibility of the
function cut off at one. The grid harmonic function with the
constant $c$ rejects at the level $\alpha$ when
$\sum_k\one\{cp_k\le\alpha\}/\lceil Kcp_k/\alpha\rceil\ge1$, with $1/0=\infty$.}\label{tab:compare}
\begin{tabular}{@{}p{0.24\textwidth}p{0.33\textwidth}p{0.36\textwidth}@{}}
\toprule
function & arbitrary dependence & common filtration\\
\midrule
Bonferroni, $Kp_{(1)}$ & constant $1$; admissible & constant $1$; admissible\\
one rank, $(K/r)p_{(r)}$ & constant $1$ & constant $1$\\
Simes, $\min_r(K/r)p_{(r)}$ & constant $H_K$; without it, a lower bound for all symmetric
functions & constant $\kappa_K\sim\log\log K$; same lower bound; for $K=2$, with $\kappa_2$,
admissible among symmetric functions\\
grid harmonic & constant $H_K$; admissible among symmetric functions & constant ${}<H_K$, but
$\sim\log K$; not admissible with $H_K$\\
harmonic, $M_{-1,K}$ & constant $\sim\log K$ & $\sim\log K$; smaller for $K=2,3$\\
$K^{1-1/q}M_{-q,K}$, $q>1$ & constant $\to q/(q-1)$ & limit below $q/(q-1)$; smaller for
$K=2$\\
$M_{s,K}$, $s>-1$ & constant $\to(s+1)^{1/s}$\newline ($e$ for $s=0$) & the same limit; smaller
for $K=2$, $s\le1$\\
\bottomrule
\end{tabular}
\end{table}

\begin{proposition}\label{prop:simes-min}
Let $K\ge2$. Every symmetric merging function for jointly valid e-processes satisfies
$\phi(p)\ge\min_rKp_{(r)}/r$, the function of Simes' test without correction.
\end{proposition}

This is Theorem~3.1 of \citet{VovkWangWang2022}, whose proof uses the law of the ladder, which
jointly valid e-processes attain (Section~\ref{app:merging}). Thus $\kappa_K$ is the smallest
factor by which this lower bound has to be multiplied to become valid.

\paragraph{Constants}
Under arbitrary dependence nothing has to be checked, and the theory is more complete: the
constants of all means are known
\citetext{\citealp{VovkWang2020}; \citealp[Proposition~8.1]{VovkWangWang2022}}, and the
admissible homogeneous functions are described by calibrators.
In a common filtration less is known, and Theorem~\ref{thm:main} gives $\kappa_K$ exactly only
for $K\le3$, but the constants are smaller or the same (Table~\ref{tab:compare}).

For the means of order $s\ge-1$ the two theories agree to first order. By
Proposition~\ref{prop:simes-min} at the point $(1/K,2/K,\dots,1)$, a constant in front of a
symmetric function $\phi$ is valid only if it is at least $1/\phi(1/K,2/K,\dots,1)$. For the
mean of order $s>-1$ this number tends to $(s+1)^{1/s}$, understood as $e$ for $s=0$, which is the
limit of the constants under arbitrary dependence \citep[Proposition~1]{VovkWang2020}; for the
arithmetic mean the constant lies between $2K/(K+1)$ and $2$. For the harmonic mean both constants are asymptotic to $\log K$
(Theorem~\ref{thm:other}), but for the means of order below $-1$ the leading constants
differ. Let $G_q(v)=(\sum_kv_k^q)^{1/q}$ be the statistic of the mean of order $-q$, so that
$cK/G_q(1/p)=cK^{1-1/q}M_{-q,K}(p)$. For every $q>1$,
\begin{equation}\label{eq:means-limit}
 \lim_{K\to\infty}\cjoint(G_q)<\frac q{q-1}=\lim_{K\to\infty}\csep(G_q)
\end{equation}
(Section~\ref{app:merging}). The second limit is Proposition~5 of \citet{VovkWang2020}, and the
first is bounded with a potential in which, below its highest level, every further maximum at a
level adds more than the one before. For $q=2$ the first limit lies between $\pi/\sqrt6$ and
$1.96$, and the second is $2$. For fixed $K$ the constants can differ for the other means as
well: for $K\ge2$ and $1\le q<\infty$,
\begin{equation}\label{eq:two-means}
 \csep(G_q)\ge2^{1/q},\qquad
 \cjoint(G_q)\le\min_{0<x\le1}\frac{\{1+(K-1)x^q\}^{1/q}}{x(2-x)}
\end{equation}
(Section~\ref{app:merging}). For $K=2$ the first bound is an equality, and the second is smaller for every $q$. The harmonic mean
of two p-values therefore needs at most the factor $1+\sqrt3/2$ instead of the factor $2$ of arbitrary
dependence, and the same holds for every mean of two p-values of order $-1\le s\le1$. For the
harmonic mean of three p-values the second bound is $(3+\sqrt5)/2$, which is less than the
constant under arbitrary dependence \citep[Proposition~6]{VovkWang2020}.

\paragraph{Calibrators and admissibility}\label{sec:mechanism}
The description of the admissible functions by \citet{VovkWangWang2022} is based on a duality
theorem of optimal transport, their equation~(7): the supremum of the probability of a
rejection region over all couplings of $K$ uniformly distributed variables equals the smallest
value of $\sum_k\int_0^1g_k$ over nonnegative functions $g_k$ of the single coordinates with
$\sum_kg_k(p_k)\ge1$ on the region. It follows that an admissible homogeneous p-merging function
has the rejection regions
\begin{equation}\label{eq:calibrator-region}
 \Big\{p:\sum_{k=1}^K\lambda_kf_k(p_k/\alpha)\ge1\Big\},\qquad0<\alpha<1,
\end{equation}
for weights $\lambda_k\ge0$ that add up to one and calibrators $f_k$, which are decreasing
functions with $\int_0^1f_k\le1$ (their Theorems~5.1 and~5.2).
Admissibility can then be decided within this class (their Proposition~6.1), and an admissible
function is precise, that is, for each region this supremum is its level (their
Proposition~2.1).

In our language a calibrator is a stopping rule that stops every process on the basis of its own
path (Section~\ref{sec:improve}), and the duality says that under separate validity no other
rules are needed. The p-values of jointly valid e-processes form a smaller class of laws. Every
region \eqref{eq:calibrator-region} remains valid for this class, but the supremum of its
probability can be smaller, because the laws at which the level is attained may not belong to the class. For $K=2$ and Hommel's function these are laws like that of
Example~\ref{ex:two-pvalues}. Instead of the functions $g_k$ we have the stopping rules of
Lemma~\ref{lem:budget}, in which the weight of one process may depend on the paths of all the
others, for example on the order in which the processes arrive at a level. Whether
these budget-constrained stopping rules recover sharp rejection probabilities is open
(Section~\ref{sec:discussion}). Following
\citet{VovkWangWang2022}, we call a merging function $\phi$ for jointly valid e-processes
\emph{admissible} if no other such function $\phi'\le\phi$ is strictly smaller somewhere,
\emph{admissible among symmetric functions} if no symmetric one is, and \emph{precise} if
the supremum of $\PP\{\phi(p)\le\alpha\}$ over jointly valid e-processes is $\alpha$ for every
$\alpha<1$.

\begin{proposition}\label{prop:admissible}
Let $K\ge2$.
\begin{enumerate}[label=\textup{(\alph*)},leftmargin=2em]
\item Let $F$ be a p-merging function with the rejection regions
$\{p:K^{-1}\sum_kf(p_k/\alpha)\ge1\}$, $0<\alpha<1$, for a left-continuous calibrator $f$ that
takes finitely many values on $(0,1]$, at least two of them positive and the largest at least
$K$. Then there is a number $g'>1$ such that $\PP\{F(p)\le\alpha\}\le\alpha/g'$ for every
$\alpha\in(0,1)$ and all p-values of jointly valid e-processes. Hence $F$ is neither precise nor
admissible in this class. This applies to the grid harmonic function for every $K$.
\item Bonferroni's function $\phi_B(p)=1\wedge K\min_kp_k$ is admissible: if $\phi$ is a merging
function for jointly valid e-processes and $\phi\le\phi_B$, then $\phi=\phi_B$.
\item For $K=2$ the function $\phi_2(p)=\min\{\frac83p_{(1)},\frac43p_{(2)},1\}$, which is Simes'
function with the correction $\kappa_2$, cut off at one, is admissible among symmetric
functions.
\item For every $K$, Simes' function with the correction $\kappa_K$ is precise.
\end{enumerate}
\end{proposition}

Part (a) follows from Proposition~\ref{prop:hommel-compare}: a sum of calibrated
p-values with at least two levels, in which a single p-value can complete the rejection, can be
improved in a common filtration. The grid harmonic function is admissible among symmetric p-merging functions
for every $K$, and among all p-merging functions when $K$ is not a prime number
\citep[Theorem~7.1]{VovkWangWang2022}. It is the function $F_{\mathrm{Hom}}$ of
\citet{GasparinWangRamdas2025}, and it rejects whenever Hommel's test does, that is, whenever
the procedure of \citet{BenjaminiYekutieli2001} rejects a hypothesis. In a common filtration it
is not admissible for any $K$, and neither is Hommel's function, because $\kappa_K<H_K$. For
$K\le3$ the two functions coincide and are strictly dominated by Simes' function with
$\kappa_K$, but for large $K$ this is no longer true. At p-values $(t,2t,\dots,Kt)$ with small
$t$, which jointly valid e-processes attain with probability $Kt$ (proof of
Proposition~\ref{prop:simes-min}), the ratio of the grid harmonic function to
Hommel's is smallest, and asymptotic to $1/\log K$
\citep[Proposition~9.1]{VovkWangWang2022}. There the grid harmonic function is smaller than
Simes' function with $\kappa_K$ by a factor of the order of $\log\log K$, while at a single
small p-value it is larger by the factor $H_K/\kappa_K$. The smallest constant that can replace
$H_K$ in it is $\sim\log K$ (Section~\ref{app:merging}).

Bonferroni's function is admissible under arbitrary dependence as well
\citep[Proposition~6.1]{VovkWang2021}. The rejection regions of $\phi_2$ are
$\{\frac12\sum_kf(p_k/\alpha)\ge1\}$ with
$f=2\cdot\one_{[0,3/8]}+\one_{(3/8,3/4]}$, whose integral is $9/8$, so $f$ is not a calibrator.

\paragraph{Averaging}
Under arbitrary dependence averaging is the natural way to merge, in two senses: the
arithmetic mean essentially dominates every symmetric function that merges e-values
\citep[Proposition~3.1]{VovkWang2021}, and by \eqref{eq:calibrator-region} every admissible
homogeneous symmetric p-merging function averages calibrated p-values. The first statement
remains true for the current values of e-processes in a common filtration, because at a fixed
time these can be arbitrary e-variables: let all processes start at one and move to
the given e-variables at time one. For the maxima the second statement fails by
Proposition~\ref{prop:admissible}: a stopping rule of Lemma~\ref{lem:budget} is still an average
of stopped values, but the weight of one process depends on the paths of the others, and this is
possible only in a common filtration. A test that averages e-values obtained from the single
maxima by an adjuster \citep{ShaferEtAl2011,DawidEtAl2011,ChoeRamdas2026} is valid under separate
validity, so it cannot reject whenever Simes' test with a correction below $H_K$ does.

\paragraph{Exchangeability and randomisation}
\citet{GasparinWangRamdas2025} restrict arbitrary dependence in another way, to exchangeable
p-values. This cannot improve a symmetric function, because p-variables become exchangeable when
their labels are permuted at random (their Proposition~3.5); in particular Hommel's constant
$H_K$ cannot be lowered. Their improvements use the order of the p-values: the test rejects when
the average of the calibrated values over some initial segment is large (their Theorem~5.2 for
the grid harmonic function), by the exchangeable Markov inequality of \citet{RamdasManole2026}.
A common filtration improves the symmetric functions themselves, and for these functions
exchangeability gives nothing in addition. Indeed, a random permutation of the labels that is
independent of the experiment and known at time zero preserves joint validity, because on each
value of the permutation a stopping time of the enlarged filtration agrees with a stopping time
of the original one. Their second method, randomisation \citep{XuRamdas2026}, can also be used
here: let $U$ be uniformly distributed and independent of the processes. Since
$\EE\min\{\Phi(V),1\}\le\Phi(0)+aK$ (Section~\ref{sec:potential}), the test that rejects as soon
as
$\Phi(V(n))\ge\Phi(0)+U\{1-\Phi(0)\}$ has the same bound $aK/\{1-\Phi(0)\}$ for its level as the
test that rejects when $\Phi(V(n))\ge1$, and it rejects whenever that test does.

\subsection{Merging functions}\label{app:merging}

\emph{The joint constant.} Let $F$ be as in Definition~\ref{def:constants}. The function
$p\mapsto cK/F(1/p)$ is at most $\alpha$ exactly when $F(1/p)\ge cK/\alpha$, and for the p-values
of e-processes $1/p_k=\max(V_k,1)$. If $E^1,\dots,E^K$ are jointly valid, then so are the
processes that start with the value one at time zero and then follow the $E^k$
(Section~\ref{app:joint-p}), and their maxima are $\max(V_k,1)$. Hence, for $c\ge\cjoint(F)$,
the probability of $\{F(1/p)\ge cK/\alpha\}$ is at most $\alpha$. Conversely, if this probability
is at most $\alpha$ for every $\alpha\in(0,1)$, then $\PP\{F(V)\ge\lambda\}\le cK/\lambda$ for
every $\lambda>cK$, and for $\lambda\le cK$ this bound is trivial. Hence $c\ge\cjoint(F)$.

\begin{restatement}{Proposition}{prop:simes-min}
Let $K\ge2$. Every symmetric merging function for jointly valid e-processes satisfies
$\phi(p)\ge\min_rKp_{(r)}/r$, the function of Simes' test without correction.
\end{restatement}

\begin{proof}[Proof of Proposition~\textup{\ref{prop:simes-min}}]
This is the argument of \citet[Theorem~3.1]{VovkWangWang2022}, with a law that jointly valid
e-processes attain. Fix $p$ and let $\alpha=\min_rp_{(r)}/r$, so that $K\alpha\le p_{(K)}\le1$
and $p_{(r)}\ge r\alpha$ for every $r$. We may assume that $\alpha>0$. Let $E^1,\dots,E^K$ be
the ladder of Proposition~\ref{prop:ladder}, and let $B$ be an independent event of probability
$K\alpha$ that is known at time zero. The processes $(K\alpha)^{-1}\one_BE^k$ are jointly valid.
On $B$ their ordered maxima are $1/(r\alpha)$, $r\le K$, so their p-values $p'$ are a permutation
of $(\alpha,2\alpha,\dots,K\alpha)$; off $B$ all p-values are one. Let $\phi$ be symmetric, and
put $c=\phi(\alpha,2\alpha,\dots,K\alpha)$. Then $\phi(p)\ge c$, because $\phi$ is nondecreasing.
If $c\ge1$, there is nothing to prove, and if $c<1$, validity at a level $\alpha'\in(c,1)$ gives
$\alpha'\ge\PP\{\phi(p')\le\alpha'\}\ge K\alpha$, and $\alpha'\downarrow c$ gives $c\ge K\alpha$.
\end{proof}

\emph{The grid harmonic merger.} At level $\alpha$ this merger rejects when
$V\in\lambda\cA_{\mathrm{gh}}$ with $\lambda=KH_K/\alpha$, where
$\cA_{\mathrm{gh}}=\{v:\sum_{k:\,v_k\ge1/K}1/\lceil1/v_k\rceil\ge1\}$; this set contains Simes'
event $\{T(v)\ge1\}$. Let $c$ be a constant that can replace $H_K$ under joint validity, that is,
$\PP\{V\in\lambda\cA_{\mathrm{gh}}\}\le cK/\lambda$ for all jointly valid e-processes and all
$\lambda$. On the ladder $V^*_r=K/r$ on every outcome, so that for $z>0$ the $r$th largest coordinate of
$V/(zK)$ is $1/(zr)$, and for $zr\le K$ it contributes $1/\lceil zr\rceil$ to the sum. Hence
$V\in zK\cA_{\mathrm{gh}}$ on every outcome if $\sum_{r\le K/z}1/\lceil zr\rceil\ge1$, and then
$c\ge z$. With $t=1/z$ the condition reads $\sum_{r\le tK}1/\lceil r/t\rceil\ge1$. The smallest
such $t$ is the number $\gamma_K$ of \citet[Proposition~9.1]{VovkWangWang2022}, the smallest
ratio of the merger to Hommel's function, and $c\ge1/\gamma_K$.

\emph{Means.} We prove \eqref{eq:two-means} and the statements after it. Let $K\ge2$ and
$1\le q<\infty$. Choose two of the $K$ coordinates at random, give them the p-values $(2/K)U$
and $(2/K)(1-U)$ for a uniformly distributed $U$ that is independent of the choice, and let the
other p-values be one. A coordinate is chosen with probability $2/K$, so these are p-variables,
and $G_q(1/p)\ge K2^{1/q}$ on every outcome, because $u\mapsto u^{-q}$ is convex.
Lemma~\ref{lem:sep-merging}(a) then gives $\csep(G_q)\ge2^{1/q}$. For $K=2$ this is an equality: if
$G_q(V)\ge\lambda$, one maximum is at least $2^{-1/q}\lambda$, and hence
$\PP\{G_q(V)\ge\lambda\}\le2\cdot2^{1/q}/\lambda$.

Now let the processes be jointly valid, let $0<x\le1$, and put $u=\{1+(K-1)x^q\}^{-1/q}$ and
$t=xu$, so that $u^q+(K-1)t^q=1$. If $G_q(V)\ge\lambda$, one maximum is at least $u\lambda$ or
two are at least $t\lambda$. The process that reaches $t\lambda$ first is stopped there with the
weight $1-x$ and at $u\lambda$ with the weight $x$; the second process that reaches $t\lambda$
is stopped there with the weight one, and no other process is stopped. If several processes
arrive at the same time, the labels decide their order. If the first process reaches $u\lambda$,
the collected value is at least $(1-x)t\lambda+xu\lambda$, and if two processes reach
$t\lambda$, it is at least $(1-x)t\lambda+t\lambda$; both numbers are $x(2-x)u\lambda$. As in
the proof of Proposition~\ref{prop:hommel-compare}, Lemma~\ref{lem:budget} gives
$\cjoint(G_q)\le1/\{x(2-x)u\}$, as in \eqref{eq:two-means}.

For $K=2$ this bound equals $2^{1/q}$ at $x=1$, and its logarithmic derivative there is $1/2$,
so it is smaller for $x$ slightly below one. For $q=1$ its minimum is attained at
$x=2/(1+\sqrt{2K-1})$ and equals $(K+\sqrt{2K-1})/2$, which is $1+\sqrt3/2$ for $K=2$ and
$(3+\sqrt5)/2$ for $K=3$. Under arbitrary dependence the constant of the harmonic mean of three
p-values is $(y+3)^2/\{3(y+1)\}$ for a certain $y>0$ \citep[Proposition~6]{VovkWang2020}, and
this is at least $8/3>(3+\sqrt5)/2$, because $(y+3)^2-8(y+1)=(y-1)^2$. For $K=2$ a mean of
order $s\ge-1$ is at least the harmonic mean, so the factor $1+\sqrt3/2$ is valid for it, and
under arbitrary dependence the means of order $s\le1$ need the factor $2$
\citep[Proposition~8.1]{VovkWangWang2022}.

\emph{Means of order below $-1$.} We prove \eqref{eq:means-limit}. Let $q>1$. By the embedding
of Section~\ref{sec:constants}, for which $G_q(\tilde V)=(K/m)G_q(V)$, the constant
$\cjoint(G_q)$ does not decrease in $K$. It is at least $(\sum_{r\le K}r^{-q})^{1/q}$ by
Proposition~\ref{prop:simes-min}, and at most $\csep(G_q)\le q/(q-1)$
\citep[Proposition~5]{VovkWang2020}. Let $a>1$,
and let $\Phi$ be the potential of Definition~\ref{def:potential-gen} that has the measure
$dy/y$ on $(0,1/a)$ with the terms
\[
 \varphi_y(i)=qy^q\Big\{\frac{1-ay}{ay}+i+ay\binom i2\Big\},
\]
and a unit mass at the level $1/a$ with the term $\delta\one\{i\ge1\}$, where the number $\delta$ is
chosen below. This potential has rate $a$, because
$\varphi_y(i)-\varphi_y(i-1)=qy^q\{1+ay(i-1)\}=ay\,\varphi_y(i)-qy^q(ay)^2\binom i2$, and
$\Phi(0)=a^{-1}\int_0^{1/a}qy^{q-2}(1-ay)\,dy=a^{-q}/(q-1)$. Let $G_q(v)\ge1$. If
$v^*_1\ge1/a$, the term of the level $1/a$ gives $\Phi(v)-\Phi(0)\ge\delta$. Otherwise
integration over the levels gives
\[
 \Phi(v)-\Phi(0)=\sum_kv_k^q+\frac{qa}{q+1}\sum_{i=2}^K(i-1)(v^*_i)^{q+1},
\]
because $\binom{N_v(y)}2$ is the number of pairs of coordinates that are at least $y$, and the
$i$th largest coordinate is the smaller one in $i-1$ pairs. Here
$\sum_{i\ge2}(v^*_i)^q\ge1-a^{-q}$, and by H\"older's inequality the power $1+1/q$ of this sum
is at most $Z^{1/q}\sum_{i\ge2}(i-1)(v^*_i)^{q+1}$, where $Z=\sum_{j\ge1}j^{-q}$. Hence
$\Phi(v)-\Phi(0)\ge\delta$ with $\delta=1+qa(1-a^{-q})^{1+1/q}/\{(q+1)Z^{1/q}\}$, and
Theorem~\ref{thm:potential-gen} with the remark after Corollary~\ref{cor:potential} gives, for
every $K$,
\[
 \cjoint(G_q)\le a+\frac{a^{1-q}}{(q-1)\delta} .
\]
With $\delta=1$ the right side equals $q/(q-1)$ at $a=1$ and has the derivative zero there, so that
it is $q/(q-1)+O((a-1)^2)$; but $\delta-1$ is of the order of $(a-1)^{1+1/q}$, which lowers the
right side by a quantity of the same order. The right side is therefore less than $q/(q-1)$ for
$a$ close to one. For $q=2$ and $a=5/4$ it is less than $1.96$.

\begin{restatement}{Proposition}{prop:admissible}
Let $K\ge2$.
\begin{enumerate}[label=\textup{(\alph*)},leftmargin=2em]
\item Let $F$ be a p-merging function with the rejection regions
$\{p:K^{-1}\sum_kf(p_k/\alpha)\ge1\}$, $0<\alpha<1$, for a left-continuous calibrator $f$ that
takes finitely many values on $(0,1]$, at least two of them positive and the largest at least
$K$. Then there is a number $g'>1$ such that $\PP\{F(p)\le\alpha\}\le\alpha/g'$ for every
$\alpha\in(0,1)$ and all p-values of jointly valid e-processes. Hence $F$ is neither precise nor
admissible in this class. This applies to the grid harmonic function for every $K$.
\item Bonferroni's function $\phi_B(p)=1\wedge K\min_kp_k$ is admissible: if $\phi$ is a merging
function for jointly valid e-processes and $\phi\le\phi_B$, then $\phi=\phi_B$.
\item For $K=2$ the function $\phi_2(p)=\min\{\frac83p_{(1)},\frac43p_{(2)},1\}$, which is Simes'
function with the correction $\kappa_2$, cut off at one, is admissible among symmetric
functions.
\item For every $K$, Simes' function with the correction $\kappa_K$ is precise.
\end{enumerate}
\end{restatement}

\begin{proof}[Proof of Proposition~\textup{\ref{prop:admissible}}]
(a) Let $h(x)=f(1/x)/K$ for $x>0$ and $h(0)=0$. Since $f$ is left-continuous, this is a
right-continuous step function with at least two levels whose largest value is at least one,
and $c_h=\int x^{-1}dh(x)=K^{-1}\int_0^1f\le1/K$. For the
p-values $p_k=1\wedge V_k^{-1}$ and $\lambda=1/\alpha$ we have $f(p_k/\alpha)=Kh(V_k/\lambda)$,
because $f$ vanishes on $(1,\infty)$. Hence $\{F(p)\le\alpha\}=\{\sum_kh(V_k/\lambda)\ge1\}$,
and by Proposition~\ref{prop:hommel-compare} its probability is at most $K\alpha/g'_h$ with a
number $g'_h>1/c_h\ge K$. This is the first claim with $g'=g'_h/K$, and $F$ is not precise. Let
$\phi$ equal $F/g'$ where $F<1$ and one elsewhere. For $\alpha<1$ the event $\{\phi\le\alpha\}$
is $\{F\le g'\alpha\}$ if $g'\alpha<1$ and $\{F<1\}$ otherwise, and its probability is at most
$\alpha$ in the first case and at most $1/g'\le\alpha$ in the second. Thus $\phi$ is a merging
function for jointly valid e-processes with $\phi\le F$, and $\phi<F$ where $0<F<1$, so $F$ is
not admissible. The grid harmonic calibrator $K\one\{H_Kx\le1\}/\lceil KH_Kx\rceil$ has the
values $K/m$, $m\le K$.

(b) Suppose that $\phi\le\phi_B$ and $\phi(p^0)<\phi_B(p^0)$ for some $p^0$. Take $\alpha$ with
$\phi(p^0)<\alpha<\phi_B(p^0)$, and put $\lambda=K/\alpha$. Since $K\min_kp^0_k>\alpha$, the
number $\theta=\max_k1/(\lambda p^0_k)$ is less than one. The function $\phi$ rejects at level
$\alpha$ when one maximum reaches $\lambda$, because $\phi\le\phi_B$, and also when
$V_k\ge1/p^0_k$ for every $k$, because it is nondecreasing, in particular when all maxima
are at least $\theta\lambda$. Let $G^1,\dots,G^K$ be the lottery of Section~\ref{sec:lower} on
$K$ processes with this $\theta$, so that $\zeta=(1-\theta)^K$ and $t=K/(1-\zeta)$. By
Lemma~\ref{lem:lottery} either one process ends at $t$, or all processes have had the value
$\theta t$. Consequently $\phi$ rejects at level $\alpha$ for the processes $(\lambda/t)G^k$,
on every outcome. Here $\lambda/t=(1-\zeta)/\alpha$. If this is at most one, these processes are
jointly valid, and $\phi$ rejects with probability one. Otherwise let $B$ be an independent event
of probability $t/\lambda$ that is known at time zero: the processes $(\lambda/t)\one_BG^k$ are
jointly valid, and $\phi$ rejects on $B$, which has the probability $\alpha/(1-\zeta)>\alpha$.
Both cases contradict the validity of $\phi$.

(c) The function $\phi_2$ is a merging function for jointly valid e-processes, because
$\kappa_2=4/3$. Suppose that $\phi$ is another symmetric one with $\phi\le\phi_2$ and
$\phi(p^0)<\phi_2(p^0)$ for some $p^0$. Take $\alpha$ between these two values, put
$\lambda=8/(3\alpha)$, and let $x_1\ge x_2$ be the coordinates of $1/(\lambda p^0)$. Since
$\phi_2(p^0)>\alpha$, we have $x_1<1$ and $x_2<1/2$. Let $\bar x_1=\max\{x_1,1/2\}$ and
$\bar x_2=\max\{x_2,3/8\}$. Since $\phi$ is symmetric and nondecreasing and
$\phi\le\phi_2$, it rejects at level $\alpha$ whenever $V^*_1\ge\lambda$, or
$V^*_2\ge\lambda/2$, or $V^*_1\ge\bar x_1\lambda$ and $V^*_2\ge\bar x_2\lambda$. We construct two
nonnegative martingales in one filtration for which one of these three events occurs on every outcome,
although their starting values, in units of $\lambda$, add up to less than $3/4$. Let
$d=1/2-\bar x_2\in(0,1/8]$ and
\begin{gather*}
 \pi_1=1-4\bar x_1d,\qquad\pi_2=\frac{4\bar x_1d}{\pi_1},\qquad
 \pi_3=\frac{2\bar x_1-1}{4\bar x_1\bar x_2},\qquad y_0=\frac12-\frac1{4\bar x_1},\\
 y_1=\frac12-\frac{\pi_1}{4\bar x_1},\qquad
 y_2=\frac14-(1-\bar x_1)d,\qquad y_3=\pi_2\bar x_2+(1-\pi_2)y_2 .
\end{gather*}
Since $1/2\le\bar x_1<1$, we have $4\bar x_1d\le1/2$, so that $\pi_1\ge1/2$, $\pi_2\le1$ and
$\pi_3\le1$. In units of $\lambda$, both processes start at $(\bar x_2+y_3)/2$. At the first
step a fair coin decides which of the two processes moves to $\bar x_2$, and the other moves
to $y_3$. From then on we call the first of these $A$ and the second $B$; the coin assigns these
roles, and the processes keep their labels. The last column gives the final maxima of $(A,B)$.
\begin{center}\small
\begin{tabular}{@{}lllll@{}}
\toprule
values of $(A,B)$ & move & probability & new values & maxima\\
\midrule
$(\bar x_2,y_3)$ & $B$ to $\bar x_2$ & $\pi_2$ & $(y_1,\bar x_2)$ & \\
 & $A$ to $1/2$ & $1-\pi_2$ & $(1/2,y_2)$ & \\
$(y_1,\bar x_2)$ & $B$ to $1/2$ & $\pi_1$ & $(y_0,1/2)$ & \\
 & $A$ to $1/2$ & $1-\pi_1$ & $(1/2,y_0)$ & \\
$(y_0,1/2)$ & $A$ to $1/2$ & $1-1/(2\bar x_1)$ & $(1/2,0)$ & $(1/2,1/2)$\\
 & $B$ to $\bar x_1$ & $1/(2\bar x_1)$ & $(0,\bar x_1)$ & $(\bar x_2,\bar x_1)$\\
$(1/2,y_0)$ & $A$ to $\bar x_1$ & $1/(2\bar x_1)$ & $(\bar x_1,0)$ & $(\bar x_1,\bar x_2)$\\
 & $B$ to $1/2$ & $1-1/(2\bar x_1)$ & $(0,1/2)$ & $(1/2,1/2)$\\
$(1/2,y_2)$ & $B$ to $\bar x_2$ & $\pi_3$ & $(\bar x_1(1-2\bar x_2),\bar x_2)$ & \\
 & $A$ to $\bar x_1$ & $1-\pi_3$ & $(\bar x_1,(1-\bar x_1)\bar x_2)$ & \\
$(\bar x_1(1-2\bar x_2),\bar x_2)$ & $A$ to $\bar x_1$ & $1-2\bar x_2$ & $(\bar x_1,0)$ & $(\bar x_1,\bar x_2)$\\
 & $B$ to $1/2$ & $2\bar x_2$ & $(0,1/2)$ & $(1/2,1/2)$\\
$(\bar x_1,(1-\bar x_1)\bar x_2)$ & $A$ to $1$ & $\bar x_1$ & $(1,0)$ & $(1,\,\cdot\,)$\\
 & $B$ to $\bar x_2$ & $1-\bar x_1$ & $(0,\bar x_2)$ & $(\bar x_1,\bar x_2)$\\
\bottomrule
\end{tabular}
\end{center}
Every move is fair: for instance, from $(\bar x_2,y_3)$ the first coordinate has the mean
$\pi_2y_1+(1-\pi_2)/2=1/2-\pi_1\pi_2/(4\bar x_1)=\bar x_2$, and from $(y_1,\bar x_2)$ the second
has the mean $\pi_1/2+(1-\pi_1)y_0=1/2-(1-\pi_1)/(4\bar x_1)=\bar x_2$; the other moves are
checked in the same way. On every outcome one maximum reaches one, or both reach $1/2$, or they
reach $\bar x_1$ and $\bar x_2$. The starting values add up to
\[
 g=\bar x_2+y_3=\tfrac34-2(1-\bar x_1)d<\tfrac34 .
\]
The first step is fair as well, because each process moves to $\bar x_2$ or to $y_3$ with
probability $1/2$. The two processes, multiplied by $\lambda$, are thus martingales in one
filtration that start at $\lambda g/2$, and $\phi$, which is symmetric, rejects at level $\alpha$
on every outcome. If $\lambda g/2\le1$, they are jointly valid, and $\phi$ rejects with
probability one. Otherwise let $B_0$ be an event of probability $2/(\lambda g)=3\alpha/(4g)$
that is independent of them and known at time zero: the two processes, multiplied by
$\lambda\one_{B_0}$, are jointly valid, and $\phi$ rejects on $B_0$, whose probability exceeds
$\alpha$. Both cases contradict the validity of $\phi$.

(d) By Lemma~\ref{lem:scaling} there are, for every $z<\kappa_K$, jointly valid e-processes with
$T(V)\ge zK$ almost surely. Multiply them by $\kappa_K/(z\alpha)$ on an independent event of
probability $z\alpha/\kappa_K$ that is known at time zero, and by zero otherwise. The new
processes are jointly valid, and Simes' test with the correction $\kappa_K$ rejects them at
level $\alpha$ with probability $z\alpha/\kappa_K$, which is as close to $\alpha$ as we like.
\end{proof}

\subsection{Proof of Theorem~\ref{thm:doob}}\label{app:doob}

\begin{restatement}{Theorem}{thm:doob}
Let $F$ be as in Definition~\ref{def:constants} and symmetric. Then $\cjoint(F)$ is the smallest
constant $c$ such that
\begin{equation*}
 \lambda\,\PP\{F(\Dop Z)\ge\lambda\}\le c\,\EE\sum_{k=1}^KZ_k\qquad(\lambda>0)\tag{\ref*{eq:doob}}
\end{equation*}
for all probability spaces, filtrations and nonnegative integrable $Z_1,\dots,Z_K$, and $\csep(F)$
is the smallest such constant when every coordinate has a filtration of its own.
\end{restatement}

Let $c_\Dop$ be the smallest constant in \eqref{eq:doob}; note that $F(0)=0$ by homogeneity.

\emph{$c_\Dop\le\cjoint(F)$.} Let $Z$ be given and $m_Z=\EE\sum_kZ_k>0$; if $m_Z=0$, there is
nothing to prove. Let $\Pi$ be a uniformly random permutation of $[K]$ that is independent of
$Z$ and of the filtration, and put $\F'_n=\sigma(\F_n,\Pi)$. Then
$\EE[Z_j\mid\F'_n]=\EE[Z_j\mid\F_n]$, and
\[
 E^k_n=\frac K{m_Z}\,\EE[Z_{\Pi(k)}\mid\F'_n]
 =\frac K{m_Z}\sum_{j=1}^K\one\{\Pi(k)=j\}\,\EE[Z_j\mid\F_n]
\]
are nonnegative martingales in $(\F'_n)$ with $\EE E^k_0=1$, and by optional stopping and Fatou's
lemma they are jointly valid e-processes. Their maxima are $V_k=(K/m_Z)(\Dop Z)_{\Pi(k)}$, so that
$F(V)=(K/m_Z)F(\Dop Z)$ by symmetry and homogeneity, and
$\lambda\PP\{F(\Dop Z)\ge\lambda\}=\lambda\PP\{F(V)\ge K\lambda/m_Z\}\le\cjoint(F)m_Z$.

\emph{$\cjoint(F)\le c_\Dop$.} Let $E^1,\dots,E^K$ be jointly valid in $(\F_n)$. By
Section~\ref{sec:eprocesses}, for any fixed horizon $n_0$ they lie below nonnegative
martingales $M^k$ up to $n_0$, with $\EE M^k_0\le1$. Take $Z_k=M^k_{n_0}$. Then $\EE[Z_k\mid\F_n]=M^k_n$ for
$n\le n_0$, so that $V_k(n_0)\le(\Dop Z)_k$, and \eqref{eq:doob} gives
$\lambda\PP\{F(V(n_0))\ge\lambda\}\le c_\Dop K$. As $n_0\to\infty$, $F(V(n_0))$ increases to
$F(V)$. Hence, if $F(V)\ge\lambda$, then for every $\lambda'<\lambda$ there is an $n_0$ with
$F(V(n_0))\ge\lambda'$, and $\lambda\PP\{F(V)\ge\lambda\}\le c_\Dop K$ follows.

\emph{Separate filtrations.} Let $(\F^k_n)$ be the filtration of the $k$th coordinate. The bound
of $\csep(F)$ by the constant in \eqref{eq:doob} is proved as above, using a dominating
martingale for each $E^k$ in its own natural filtration on each finite horizon. For the converse, put
$E^k_n=(K/m_Z)\sum_j\one\{\Pi(k)=j\}Y^j_n$ with $Y^j_n=\EE[Z_j\mid\F^j_n]$. A stopping time $\tau$
of the natural filtration of $E^k$, applied to the path $(K/m_Z)Y^j$, defines a stopping time
$\tau_j$ of the natural filtration of $Y^j$ with $\tau=\tau_j$ on $\{\Pi(k)=j\}$. Since $\Pi$ is
independent of $Y^j$,
$\EE[E^k_\tau\one\{\tau<\infty\}]
=\sum_j\PP\{\Pi(k)=j\}(K/m_Z)\EE[Y^j_{\tau_j}\one\{\tau_j<\infty\}]\le1$.
The resulting processes are separately valid. Symmetry and homogeneity of $F$
give the converse bound on the maximal-operator constant as in the common-filtration case.

\subsection{Between joint and separate validity}\label{app:intermediate}

For the expectation of the largest false discovery
proportion over time, the best factor in front of $\alpha K_0/K$ that is valid at all levels
lies between $\max\{H_{L+1},\kappa_{K_0}\}$ and $H_{L+1}+\kappa_{K_0}+1+\log(1+\kappa_{K_0})$
when $L$ hypotheses are false (Section~\ref{sec:expected-fdp}). By \eqref{eq:fdr-sep} it is also at most
$H_K$, so a common filtration lowers the factor of \eqref{eq:fdr-sep} by at most
$H_K-H_{L+1}\le\log\{K/(L+1)\}$. The exact factor, and the best bound at a fixed level, are
open. Another example is Simes' test for $B$ groups of $m$ processes that are jointly valid
within each group and arbitrarily dependent between the groups. Its correction is at least
$\max\{H_B,\kappa_{Bm}\}$, by groups of equal processes and by one common filtration, and at
most $\min\{H_{Bm},\kappa_mc_B\}$, where $c_B=\csep[B](\sum_bv_b)$.
Indeed, $T(V)\le\sum_b T(V_b)$ by the representation $T(v)=\sup_y yN_v(y)$,
where $V_b$ denotes the maxima within group $b$. The variables
$1\wedge m\kappa_m/T(V_b)$ are p-variables, so the separate bound for their
reciprocals gives the second term. It is thus of the order of $\log\log m$
for a fixed number of groups, and asymptotic to $\log B$ for groups of a fixed size.

\section{Simulations}\label{app:sim}

This section gives the details of Section~\ref{sec:simulation}; throughout, $\alpha=0.05$ and
$K=200$.

\subsection{Designs}\label{app:sim-design}

In the first two designs units arrive one at a time, and each reveals a vector of $K$ Gaussian
measurements with unit variances, one for each metric. The null hypothesis of a metric states
that its measurements have mean zero, and each e-process uses only the measurements of its own
metric, so that the e-processes of the true hypotheses are jointly valid
(Example~\ref{ex:units}).

\paragraph{Persistent signals}
Each metric is monitored over $2000$ units with the normal mixture martingale
$(1+n/100)^{-1/2}\exp\{S_{k,n}^2/(200+2n)\}$ of \citet{Robbins1970}, where $S_{k,n}$ is the sum of
the first $n$ measurements of metric $k$. The measurements of a unit are independent, or
equicorrelated with correlation $0.5$, or correlated in blocks of ten consecutive metrics with
correlation $0.9$ within a block, or correlated in pairs of consecutive metrics with correlation
$-0.9$ within a pair. The last design is used under the global null hypothesis only, where the
sign of the correlation does not matter, because the martingale depends on the measurements
through $S_{k,n}^2$. There are three alternatives, in each of which the first $K_1$ metrics have a constant
positive mean. In the first, $40$ metrics have the mean $0.06$ (``weak'').
In the second, $40$ metrics have the mean $0.09$, and every test is applied to the capped
processes $\min(E^k_n,1000)$, which are again e-processes (``cap''). In the third, $60$ metrics
have the mean $0.1$, and each e-process is stopped when it first reaches $500$ (``stopped''). A
capped process can fall again after it has been at the cap, while a stopped process keeps the
value at which it was stopped, which may exceed the level.

\paragraph{Transient signals}
Here $4800$ units form $48$ segments of $100$ units, and the measurements of a unit are
independent. The e-process of metric $k$ is the average of $48$ likelihood ratio martingales for
the mean one against the mean zero, one started at the beginning of each segment,
\[
 E^k_n=\frac1{48}\sum_{j=0}^{47}L^{k,j}_n,\qquad
 L^{k,j}_n=\exp\Big\{S_{k,n}-S_{k,100j}-\frac{n-100j}2\Big\}\quad(n>100j),
\]
and $L^{k,j}_n=1$ for $n\le100j$. This is similar to the e-detectors of
\citet{ShinEtAl2024}: the evidence for a signal decays after the signal has ended. The signal of
metric $i\le K_1$ is active in a window at the beginning of segment $i$, so the signals of
different metrics do not overlap. In the first two settings every signal has the mean $1$ or
$1.5$ and lasts $20$ units. In the third, ``mixed'' setting the means $0.65$, $1$ and $1.5$
alternate from one signal to the next, and the window lengths $10$, $20$ and $40$ change after
every three signals. The number $K_1$ of signals runs over $0,4,8,\dots,48$, and the e-processes are
capped at $500$, $1000$ or $2000$, or not capped; all these scenarios use the same noise.

\paragraph{Coordinated bets}
The third design shows what the corrections protect against. Its processes are the test
martingales of Section~\ref{sec:lower} on $200=2\cdot4\cdot5\cdot5$ processes, obtained from one
constant process by four compositions (Lemma~\ref{lem:composition}) with $2$, $4$, $5$ and $5$
blocks, which have the factor $z=f_5(f_5(f_4(f_2(1))))=2.1036$. An independent event of
probability $z\alpha$ is revealed first; on this event all processes are multiplied by
$1/(z\alpha)$, and otherwise they are set to zero. These processes are jointly valid, and $T(V)\ge K/\alpha$ on
the event. By the remark that follows Example~\ref{ex:design-games}, such processes can be
realised as likelihood ratio processes of single coordinates in the design of
Example~\ref{ex:units}, with bets that depend on the past. On many outcomes the threshold
$K/\alpha$ of Simes' test without correction is attained with equality, and on some so is that
of Bonferroni's test. The program therefore computes the maxima of this design as rational
numbers, so that the decisions of these two tests do not depend on rounding.

\subsection{Tests}\label{app:sim-tests}

We compare nine tests of the global null hypothesis, which differ in what they use and in the
assumption that guarantees their level.

\emph{Tests that use the p-values and are valid under separate validity.} Bonferroni's test (Bonf)
rejects when a maximum reaches $K/\alpha$. Simes' test with Hommel's correction (S-$H$) uses
$H_K=5.878$; it rejects when the procedure of \citet{BenjaminiYekutieli2001} rejects a
hypothesis. The grid harmonic merger (GH) of \citet[Theorem~7.1]{VovkWangWang2022}, the function
$F_{\mathrm{Hom}}$ of \citet{GasparinWangRamdas2025}, rejects when
$\sum_k1/\lceil\lambda/V_k\rceil\ge1$, where the sum is over the maxima $V_k\ge\lambda/K$ and
$\lambda=KH_K/\alpha$.

\emph{Tests that use the p-values and are valid under joint validity.} Simes' test with a joint correction
(S-J) uses the correction of a potential of Proposition~\ref{prop:masses} for $s=K$ hypotheses,
which is computed as follows. For a given $a$ we solve the equations
\[
 \sum_{j=r}^s\tilde\mu_j\Big\{\Big(1-\frac aj\Big)^{-r}-1\Big\}=1\qquad(a<r\le s)
\]
numerically, from $r=s$ downwards, and replace negative solutions by zero. Section~\ref{app:fixed-rate} explains the corresponding exact recursion. Let $d$ be the
smallest value of the left sides for the masses that were found, multiplied by $1-2\cdot10^{-9}$
as a numerical safety margin. For any lower bound $d>0$ on those left sides,
$\mu_j=\tilde\mu_j/(d+\sum_i\tilde\mu_i)$ satisfies \eqref{eq:mass-gain} and yields
the correction $a(1+\sum_j\tilde\mu_j/d)$. The grid search in the simulations gives
$a\approx2.404$ and a correction of about $4.1384$. The potential test (Pot) of
Proposition~\ref{prop:pottest} uses the same numerical masses. With exact evaluation
of a feasible potential, \eqref{eq:pottest} includes every rejection of S-J at the
same correction. Section~\ref{app:fixed-rate} verifies the correction $4.14$ for Simes' test at $K=200$ in exact arithmetic, using a separate feasible vector. The floating-point
masses in the simulations use the numerical margin above. The exact value of
$\kappa_{200}$ is unknown.

\emph{Tests that use the paths and are valid under joint validity.} Averaging (Avg) rejects when the average
of the $K$ e-processes reaches $1/\alpha$. The mixture (Mix) uses the eight levels
$y_i=K/(\alpha2^{i-1/2})$, $i=1,\dots,8$: every e-process is stopped when it first reaches
$y_i$, the stopped processes are averaged over $i$ and over the metrics, and the test rejects
when this average reaches $1/\alpha$. Both averages are e-processes in the common filtration,
because stopped e-processes and averages of jointly valid e-processes are e-processes.

\emph{Two reference tests.} The level test (Lev) rejects once
$\#\{k:V_k(n)\ge\ell\}\ge K/(\alpha\ell)$, where $\ell$ is the cap or the stopping level. It is
valid by \eqref{eq:one-rank}, but it has to know $\ell$ in advance. Simes' test without
correction (Unc) is valid when the measurements of a unit are independent
(Proposition~\ref{prop:one-at-a-time}), but not in general.

\subsection{The mass constraints at a fixed rate}\label{app:fixed-rate}

Fix $0<a<m$, put $j_0=\lfloor a\rfloor+1$ and set
$A_{rj}=(1-a/j)^{-r}-1$ for $j\ge r\ge j_0$. The change of variables
$w_j=\mu_j/(1-\sum_i\mu_i)$ rewrites \eqref{eq:mass-gain} as
$\sum_{j\ge r} A_{rj}w_j\ge1$ with $w_j\ge0$. The inverse is
$\mu_j=w_j/(1+\sum_iw_i)$, and the correction becomes $a(1+\sum_iw_i)$.

The sum $\sum_iw_i$ is minimised by working backwards from $m$ and setting
\[
 w_r=\max\Big\{0,\frac{1-\sum_{j>r}A_{rj}w_j}{A_{rr}}\Big\}.
\]
To see this, start with any feasible vector. Once the masses above $r$ have been
fixed by the recursion, reduce $w_r$ to the displayed value and transfer the excess
to $w_{r-1}$ if $r>j_0$. Rows above $r$ are unaffected and row $r$ remains feasible.
In each row below $r$, the coefficient of $w_{r-1}$ is at least that of $w_r$.
At $r=j_0$ the excess can be discarded. Thus the recursion keeps feasibility and
never increases the total mass. The minimum is for the constraints of
Proposition~\ref{prop:masses} at the chosen rate $a$. The rate in the simulations
is selected by a grid search.

For an exact check at $m=200$, take $a=601/250$ and $D=10^{12}$. Set
$B_{rj}=\lfloor D A_{rj}\rfloor$ using integer arithmetic, and define nonnegative
integers $M_r$ backwards, starting at $r=200$, by
\[
 M_r=\max\Big\{0,\Big\lceil\frac{D^2-\sum_{j>r}B_{rj}M_j}{B_{rr}}\Big\rceil\Big\},
 \qquad r=200,\dots,3.
\]
The diagonals $B_{rr}$ are positive. Each row satisfies
$\sum_{j\ge r} B_{rj}M_j\ge D^2$, so $w_j=M_j/D$ is feasible for the exact
coefficients $A_{rj}$. The recursion gives $\sum_j M_j=721444545784$ and hence
$a(1+\sum_j M_j/D)=4.138352688064736<4.14$.

\subsection{Results}\label{app:sim-results}

Every scenario of the first two designs was replicated $2000$ times, and the third design
$20000$ times. The standard error of a rejection frequency is at most $0.012$ in the first two
designs and $0.003$ in the third. The scenarios of the transient design share their noise, so
their frequencies are dependent.

\begin{table}[t]
\caption{Persistent signals, $K=200$, $\alpha=0.05$, $2000$ replications: frequency of rejecting
the global null hypothesis. The level test needs a level known in advance.}\label{tab:persistent}
\centering\small\setlength{\tabcolsep}{5pt}
\begin{tabular}{@{}llccccccccc@{}}
\toprule
signals & measurements & Bonf & S-$H$ & GH & S-J & Pot & Avg & Mix & Lev & Unc\\
\midrule
\tablerows{sim_persistent}
\bottomrule
\end{tabular}
\end{table}

\paragraph{Persistent signals}
With weak signals and no cap (Table~\ref{tab:persistent}), one large maximum decides: averaging is the most powerful test,
and among the tests that use the p-values Bonferroni's test is, followed by the potential test.
With independent measurements the potential test rejected more often than Simes' test with the
joint correction by $0.13$ (paired standard error $0.008$), and the latter more often than
Simes' test with Hommel's correction by $0.08$ (standard error $0.006$). With a cap or a
stopping level many maxima have nearly the same size. A capped process cannot reach $K/\alpha$,
so that Bonferroni's test has no power; a stopped process could reach it, but none did in our
replications. With a cap the two corrections of Simes' test differ by $0.71$ when the
measurements are independent (paired standard error $0.01$) and by $0.32$ when they are
correlated in blocks. The tests that use the paths rejected in almost all replications.

\begin{figure}[t]
\centering
\includegraphics[width=\textwidth]{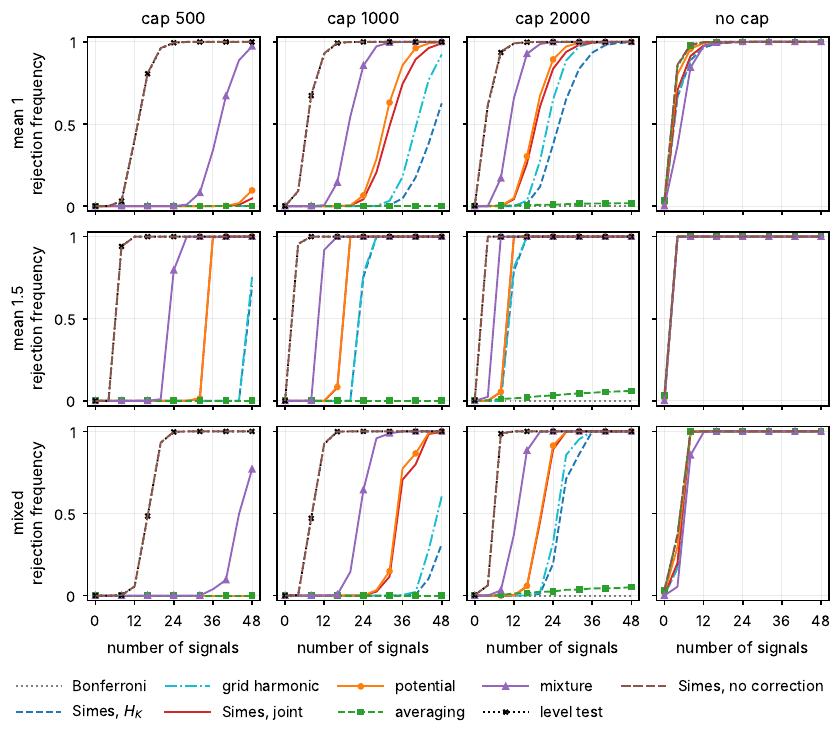}
\caption{Transient signals, $K=200$, $\alpha=0.05$, independent measurements, $2000$
replications: frequency of rejecting the global null hypothesis as a function of the number of
signals. Rows: the three settings of the signals. Columns: the cap. The level test uses the specified
cap, and Simes' test without correction is valid in this design because the measurements of a
unit are independent.}\label{fig:transient}
\end{figure}

\paragraph{Transient signals}
Figure~\ref{fig:transient} shows the rejection frequencies. Without a cap, where the level test
is not defined, all other tests rejected with frequency at least $0.84$ once there were eight or
more signals. With a cap the capped processes come back from the cap after their signals have
ended, so their average stays small, and averaging rejected with frequency at most $0.06$. With
the cap $1000$ and $32$ signals of mean $1$, for example, the rejection frequencies were $0.63$
for the potential test, $0.49$ for Simes' test with the joint correction, $0.03$ for the grid
harmonic merger and $0.01$ for Simes' test with Hommel's correction. The level test, which
uses the specified cap, rejected at least as often as the mixture in every scenario with a cap, and
Simes' test without correction, which is valid in this design
(Proposition~\ref{prop:one-at-a-time}), rejected about as often as the level test.

\paragraph{Coordinated bets}
In the third design Bonferroni's test rejected with frequency $0.050$; the other frequencies
are given in Section~\ref{sec:simulation}.

\subsection{Code}\label{app:code}

The simulations are written in Python with NumPy. The folder \texttt{simulations} that
accompanies this paper contains the code of the tests and of the three designs,
\texttt{report.py}, which produces the table and the figure of this section from the stored
results, and \texttt{exact\_check.py}, which repeats the integer recursion of
Section~\ref{app:fixed-rate}. The random seeds are fixed in the scripts, so all numbers can be reproduced.

\end{appendix}

\bibliographystyle{\paperbibstyle}
\bibliography{refs}

\end{document}